\documentclass[11pt]{article}

\usepackage[T1]{fontenc}
\usepackage{lmodern}
\ifdefined\pdfglyphtounicode
  \pdfglyphtounicode{parenleftbig}{0028}
  \pdfglyphtounicode{parenrightbig}{0029}
  \pdfglyphtounicode{parenleftBig}{0028}
  \pdfglyphtounicode{parenrightBig}{0029}
  \pdfglyphtounicode{parenleftbigg}{0028}
  \pdfglyphtounicode{parenrightbigg}{0029}
  \pdfglyphtounicode{bracketleftbig}{005B}
  \pdfglyphtounicode{bracketrightbig}{005D}
  \pdfglyphtounicode{vextendsingle}{007C}
  \pdfglyphtounicode{slashbig}{002F}
\fi
\usepackage[a4paper,textwidth=15.6cm,textheight=23.4cm,centering,headheight=14pt]{geometry}
\usepackage{amsmath,amssymb,amsthm,mathtools,mathrsfs,enumitem,microtype}
\usepackage{esint}
\usepackage{tikz}
\usetikzlibrary{arrows.meta}
\usepackage[hidelinks,bookmarksnumbered,linktoc=all]{hyperref}
\usepackage{bookmark}
\usepackage{fancyhdr}
\renewcommand{\subsectionmark}[1]{}

\setlist[enumerate]{leftmargin=*,itemsep=3pt,topsep=5pt}
\numberwithin{equation}{section}
\newtheorem{theorem}{Theorem}[section]
\newtheorem{corollary}[theorem]{Corollary}
\newtheorem{lemma}[theorem]{Lemma}
\newtheorem{proposition}[theorem]{Proposition}
\theoremstyle{definition}

\makeatletter
\renewenvironment{proof}[1][\proofname]{\par\pushQED{\qed}\normalfont
 \topsep6\p@\@plus3\p@\relax
 \trivlist\item[\hskip\labelsep\bfseries #1\@addpunct{.}]\ignorespaces
}{\popQED\endtrivlist\@endpefalse}
\renewcommand*\l@section{\@dottedtocline{1}{0em}{2.15em}}
\makeatother
\newcommand{\R}{\mathbb R}
\newcommand{\Z}{\mathbb Z}
\newcommand{\Q}{\mathbb Q}

\newcommand{\id}{\mathrm{id}}
\DeclareMathOperator{\Ric}{Ric}
\DeclareMathOperator{\Hess}{Hess}
\DeclareMathOperator{\vol}{vol}
\DeclareMathOperator{\diam}{diam}
\DeclareMathOperator{\tr}{tr}
\DeclareMathOperator{\diver}{div}
\DeclareMathOperator{\supp}{supp}
\DeclareMathOperator{\dist}{dist}

\DeclareMathOperator{\RCD}{RCD}
\DeclareMathOperator{\CD}{CD}
\DeclareMathOperator{\BE}{BE}
\DeclareMathOperator{\Lip}{Lip}
\newtheorem{example}[theorem]{Example}
\newcommand{\step}[1]{\par{\setlength{\smallskipamount}{0.2cm}\smallskip}%
\noindent\textbf{Step~#1.}\nobreakspace\ignorespaces}
\title{Non-negative second intermediate Ricci curvature and the\\smooth topology of open manifolds}
\author{Hongyu Chen \qquad Li Ma}
\date{}
\begin{document}
\maketitle

\begin{abstract}
We prove that every complete contractible Riemannian four-manifold
with nonnegative second intermediate Ricci curvature is diffeomorphic
to the standard $\R^4$. We allow equality on some triples at every
point and impose no volume growth condition.

On a complete open $n$-manifold with the same curvature bound,
$n\ge3$, a single compact set that cannot be enclosed by zero-
and one-handles forces volume growth of order at most $R^{n-2}$.
We show that the manifold is diffeomorphic to $\R^n$ if
$\frac{\vol B_R(p)}{R^{n-1}}$ is unbounded at infinity.
This answers a question of Reiser and Zarei.

In dimension four the comparison leaves only the case of at most
quadratic growth. In this range, under nonnegative Ricci curvature
alone, we prove that the spherical Busemann function is asymptotic
to distance from its base point. A comparison of heat kernels
at two times shows that either some blow-down is one-dimensional
or all blow-downs are flat two-dimensional cones.
Returning to the contractible four-manifold, we use these
limits to recognize the boundaries of large contractible domains
as $S^3$. A weighted area argument detects pairs of parallel
normal Jacobi fields along calibrated rays and leads to smooth
embeddings of the same domains in $S^4$.
\end{abstract}



\tableofcontents

\section{Introduction}\label{intro:start}

The soul theorem of Cheeger and Gromoll \cite{CGsoul,Poor} implies
that a complete contractible open manifold of nonnegative sectional
curvature is diffeomorphic to Euclidean space. Indeed, a compact
boundaryless soul homotopy equivalent to a point must itself be a
point. How much of the curvature assumption is needed for this
smooth conclusion?

For an orthonormal triple $(v,e_1,e_2)$ we write as in in \cite{Wu87}
$$
              K_2(v;e_1,e_2)=K(v,e_1)+K(v,e_2),
$$
where $K$ is sectional curvature. We write $K_2\ge0$ if this sum is
nonnegative for every triple at every point, and $K_2>0$ for strict
positivity on all triples. This allows a negative sectional curvature
in one of the two planes. Summing over the pairs in an orthonormal
basis of $v^\perp$ gives $(n-2)\Ric(v,v)\ge0$ when $K_2\ge0$.

Our ambient manifolds are smooth, connected and without boundary.
By open we mean noncompact. We give $\R^n$ and $S^n$ their standard smooth
structures.

\begin{theorem}\label{intro:main}
Every complete contractible Riemannian four-manifold with $K_2\ge0$
is diffeomorphic to the standard $\R^4$.
\end{theorem}

In dimension four even a homeomorphism with $\R^4$ leaves the smooth
structure undetermined \cite{Gompf}. An and Yoon
\cite[Theorems~1.1 and~1.2]{AY} obtained a homeomorphism for complete
contractible four-manifolds under nonnegative Ricci curvature and
Euclidean volume growth. Theorem~\ref{intro:main} uses the stronger
curvature inequality $K_2\ge0$ and allows arbitrary volume growth.
In particular, it applies when some triples realize equality at
every point.

It suffices to put each compact set in a single smooth ball
chart (Proposition~\ref{prop:tubes}). In the difficult case we
enclose the given set in the interior of a compact contractible
domain $B$. We use the geometry at infinity to prove
$\partial B\cong S^3$ and the equality case of a two-plane
comparison to embed $B$ smoothly in $S^4$. Adapting Gompf's
alternating gluing \cite[proof of Proposition~2.2]{Gompf}, we
obtain $\operatorname{int}B\cong\R^4$ without having to identify
$B$ with a standard closed ball.

\subsection{Two sharp volume thresholds}

In arbitrary dimension a lower bound on volume growth can
take the place of contractibility. Fix $p\in M$ and write $V(R)=\vol B_R(p)$.
Reiser and Zarei \cite[Question~1.4]{RZ} asked whether every complete
open manifold with $K_2\ge0$ and positive asymptotic volume ratio
is contractible. We obtain a smooth classification under a weaker
growth condition.

\begin{theorem}\label{thm:main}
Let $M^n$ be complete and noncompact, $n\ge3$, with $K_2\ge0$.
If
$$
                \limsup_{R\to\infty}\frac{V(R)}{R^{n-1}}=\infty,
$$
then $M$ is diffeomorphic to $\R^n$.
\end{theorem}

Indeed, Bishop--Gromov comparison gives
$\frac{V(R)}{\omega_n R^n}\downarrow\alpha_M$, where $\omega_n$
is the volume of the Euclidean unit ball. Thus $\alpha_M>0$ implies
$\frac{V(R)}{R^{n-1}}\ge\omega_n\alpha_M R$.

In dimension three $K_2$ is Ricci curvature. Zhu \cite[Theorem~2]{Zhu}
proved contractibility in this case under Euclidean volume growth.
For the smooth conclusion we use Liu's classification
\cite[Theorem~2]{Liu}. For general $n$, under $K_2\ge0$ and
$\alpha_M>0$, Reiser and Zarei \cite[Theorem~C]{RZ} proved that
$H_i(M;\Z)=0$ for $i\ge3$. Assuming in addition that
$K_2>0$ outside a compact set, Shen \cite[Theorem~3.2]{ShenLarge}
obtained the homotopy type of a CW complex of dimension at most one.

Lowering the growth exponent by one gives a conclusion on the
universal cover.

\begin{theorem}\label{thm:cover}
Let $M^n$ be complete and noncompact, $n\ge3$, with $K_2\ge0$.
Suppose that
$$
                \limsup_{R\to\infty}\frac{V(R)}{R^{n-2}}=\infty.
$$
Then the universal cover of $M$ is diffeomorphic to $\R^n$ and
$\pi_1(M)$ is isomorphic to a subgroup of $(\Q,+)$.
If $\pi_1(M)$ is nontrivial and finitely generated, $M$ is diffeomorphic
to the total space of a real vector bundle of rank $n-1$ over $S^1$.
If $\displaystyle\limsup_{R\to\infty}\frac{V(R)}{R^{n-1}}>0$,
then $\pi_1(M)$ is cyclic.
\end{theorem}

The exponents for recognizing $M$ and its universal cover are sharp.
On $S^1\times\R^{n-1}$ the ratio $\frac{V(R)}{R^{n-1}}$ tends to a
finite positive limit and the fundamental group is infinite cyclic.
On $S^2\times\R^{n-2}$ the ratio $\frac{V(R)}{R^{n-2}}$ tends to
a finite positive limit and the simply connected manifold has
nonzero second homology.

Both theorems rely on the same comparison. A
\emph{$1$-handlebody} is a compact domain built from finitely
many zero- and one-handles. We allow
disconnected and nonorientable domains. If every compact subset
of a simply connected open manifold of dimension at least four
lies in the interior of such a domain, that manifold is diffeomorphic
to Euclidean space (Proposition~\ref{prop:tubes}).

\begin{theorem}\label{thm:comparison}
Let $M^n$ be complete and noncompact, $n\ge3$, with $K_2\ge0$.
Fix $p\in M$ and $\rho>0$. Suppose that $\overline B_\rho(p)$ contains a compact
set which lies in the interior of no $1$-handlebody in $M$. Then
$$
       \frac{V(R)}{R^{n-2}}\le C(n)\frac{V(\rho)}{\rho^{n-2}}
                     \qquad\text{for every }R\ge\rho .
$$
\end{theorem}

Where does the exponent $n-2$ come from? A compact set as in
Theorem~\ref{thm:comparison} need not have a tangent plane. Among
all sets with the same obstruction we choose a minimizer of a
distance integral. At almost every nearest point for the projected
measure, topology supplies two orthogonal limiting secants. Varying
both endpoints of minimizing segments in these directions removes
two terms from the Laplacian comparison.
For $K_0=S^2\times\{0\}\subset S^2\times\R^{n-2}$ the secants
span the sphere directions and $\Delta(\frac{1}{2}d_{K_0}^2)=n-2$
(Example~\ref{ex:product}).

Lifting minimizing segments shows that the growth hypothesis in
Theorem~\ref{thm:cover} holds on the universal cover as well.
The obstruction thus disappears on both spaces. Enclosing loops
and their relations in $1$-handlebodies rules out torsion. The
powers of any nontrivial deck transformation then give at least
linearly many distinct translates at scale $R$, accounting for
the remaining power in Theorem~\ref{thm:main}.

\subsection{Quadratic growth and the equality case}

Suppose that Theorem~\ref{intro:main} fails. By
Proposition~\ref{prop:tubes} there is a compact set $K$ in the
interior of no $1$-handlebody. Theorem~\ref{thm:comparison} then
forces $V(R)=O(R^2)$. We use this upper bound twice. It locates
large domains by a proper function and restricts the geometry of
the annuli containing their boundaries. In the diagram $B$ is
the innermost of three such domains, all containing $K$ in their
interiors.

\begin{center}
\begin{tikzpicture}[x=1mm,y=1mm,>=Stealth,
  every node/.style={font=\small,align=center,inner sep=1pt},
  reason/.style={font=\footnotesize,inner sep=1.4pt},
  arrow/.style={->,line width=.45pt,shorten >=1pt,shorten <=1pt}]
\node (vol) at (0,0) {$V(R)=O(R^2)$};
\node (exh) at (-37,-14) {Spherical Busemann exhaustion};
\node (lim) at (37,-14) {A one-dimensional limit or a flat sector};
\node (dom) at (-37,-30) {Nested contractible domains\\with handles of index at most two};
\node (emb) at (-37,-48) {$B$ embeds smoothly in $S^4$};
\node (group) at (37,-30) {$\pi_1(\partial B)$ virtually solvable};
\node (bdy) at (37,-48) {$\partial B\cong S^3$};
\node (int) at (0,-62) {$K\subset\operatorname{int} B\cong\R^4$};
\draw[arrow] (vol.west) -| (exh) node[reason,pos=.75,right]{Theorem~\ref{intro:spherical}};
\draw[arrow] (vol.east) -| (lim) node[reason,pos=.75,right]{Sections~\ref{en:start}--\ref{en:scales}};
\draw[arrow] (exh) -- (dom) node[reason,midway,right]{Section~\ref{co:start}};
\draw[arrow] (dom) -- (emb) node[reason,midway,right]{Theorem~\ref{intro:embed}\textup{(ii)}};
\draw[arrow] (lim) -- (group) node[reason,midway,right]{Section~\ref{co:groups}};
\draw[arrow] (dom.east) -- (group.west);
\draw[arrow] (group) -- (bdy) node[reason,midway,right]{Section~\ref{co:groups}};
\draw[arrow] (emb) |- (int.west);
\draw[arrow] (bdy) |- (int.east);
\node[reason] at (0,-55) {Alternating gluing};
\end{tikzpicture}
\end{center}

The spherical Busemann function is defined by
$$
       \widehat b_p(x)=\lim_{R\to\infty}
                       \big(R-d(x,\partial B_R(p))\big).
$$
Under the quadratic bound $\widehat b_p(x)$ is asymptotic to
$d(p,x)$. A smooth function with positive Hessian trace on every
two-plane is called strictly two-convex. If we could obtain such
a function $f$ on a large closed ball with
$\max_K f<\min_{\partial B_R(p)} f$, Morse theory would enclose
$K$ using only zero- and one-handles. The issue is the possible
loss of strictness on a two-plane. We test for this
degeneracy by asking whether a ray carries two independent
parallel normal Jacobi fields.

A ray is a unit speed geodesic $\alpha\colon[0,\infty)\to M$
minimizing on every compact interval. A $1$-Lipschitz function $b$
\emph{calibrates} $\alpha$ if $b(\alpha(t))=b(\alpha(0))+t$ for
all $t\ge0$. A parallel normal field $J$ along $\alpha$ is Jacobi
precisely when $R(J,\dot\alpha)\dot\alpha=0$ along the ray.
We first give the result when we can choose rays avoiding this
degeneracy.

\begin{theorem}\label{intro:rank}
Let $(M^4,g)$ be complete with $K_2\ge0$. Suppose there exists
a $1$-Lipschitz function $b:M\to\R$ such that from every point there is
a ray calibrated by $b$ on which the space of parallel normal Jacobi
fields has dimension at most one. Then the universal cover of $M$
is diffeomorphic to $\R^4$ and $\pi_1(M)$ is isomorphic to a
subgroup of $(\Q,+)$.
\end{theorem}

We call the hypothesis on $b$ and the rays the \emph{calibrated ray
condition}. One function $b$ must work at every point. We require
neither compact sublevels of $b$ nor a continuous choice of rays.

When the volume growth is at most quadratic, $\widehat b_p$
separates the compact set from the outer boundary and the
calibrating function $b$ supplies strict two-convexity after
smoothing on the given ball.

On each of two copies of $\R^2$ take the cigar
metric $dr^2+\tanh^2 r\,d\theta^2$. Its Gaussian curvature is
$\frac{2}{\cosh^2 r}$, and the disk of radius $R$ about the origin
has area $2\pi\log\cosh R$. In the product take the pair of
origins as base point. Writing $r_1=Ru$, $r_2=Rv$ and using
dominated convergence gives
$$
 \frac{V(R)}{R^2}
   =4\pi^2\int_{\{u,v\ge0,\ u^2+v^2<1\}}\tanh(Ru)\tanh(Rv)\,du\,dv
   \longrightarrow\pi^3 .
$$
Thus Theorem~\ref{thm:cover} does not apply.
The function $b=\frac{r_1+r_2}{\sqrt{2}}$ is $1$-Lipschitz and
calibrates products of outward radial rays run at speed
$\frac{1}{\sqrt{2}}$ in each factor. Along these rays the
normal curvature operator has eigenvalues $\frac{1}{\cosh^2 r_1}$,
$\frac{1}{\cosh^2 r_2}$ and zero. A ray in a single factor
admits two independent parallel normal Jacobi fields. Thus $K_2$
vanishes on some triples at every point of this product.

If $K_2>0$ outside a compact set, the condition on Jacobi fields
holds along every ray.
\begin{corollary}\label{intro:outside}
Let $(M^4,g)$ be complete and noncompact with $K_2\ge0$ and
$K_2>0$ outside a compact set. Then the universal cover is
diffeomorphic to $\R^4$ and $\pi_1(M)$ embeds in $(\Q,+)$.
In particular, if every element of $\pi_1(M)$ has finite order,
then $M$ is diffeomorphic to $\R^4$.
\end{corollary}

\begin{proof}[Proof of Corollary~\ref{intro:outside}]
Fix a ray $\gamma$. The limit
$$
              b(x)=\lim_{s\to\infty}\big(s-d(x,\gamma(s))\big)
$$
exists by monotonicity and the triangle inequality, and is $1$-Lipschitz.
From each $x$ take a limit of minimizing segments to $\gamma(s)$.
Local uniform convergence in the definition of $b$ shows that the
limiting ray is calibrated. Each ray leaves every compact set, and
two independent parallel normal Jacobi fields would give an orthonormal
pair with zero curvature sum outside the compact set. Theorem~\ref{intro:rank}
therefore applies. A torsion subgroup of $(\Q,+)$ is trivial.
\end{proof}

Without the calibrated ray condition, we allow two-handles in
$B$. We must therefore carry out both parts of the ball chart
argument. We start with the geometry at infinity.

\subsection{Volume growth and limits at infinity}

Here we assume only $\Ric\ge0$ on a complete open manifold.
Fix $o\in M$ and put $V(r)=\vol B_r(o)$. A \emph{blow-down} at $o$
is a pointed measured Gromov--Hausdorff limit of
$$
          \left(M,\frac{d_g}{R_i},\frac{dV_g}{V(R_i)},o\right),
                    \qquad R_i\to\infty .
$$

Its \emph{essential dimension} is the dimension of the Euclidean
tangent space at almost every point (Lemma~\ref{pre:analysis}).

Ye \cite[Problem~1.1]{Ye} asked how the volume growth order compares
with the dimension of an asymptotic cone. Our estimate applies along
each sequence defining a measured limit and controls all smaller
radii simultaneously.

\begin{theorem}\label{en:dim}
Let $M^n$ be complete and noncompact, $n\ge3$, with $\Ric\ge0$.
Suppose that $R_i\to\infty$ defines a blow-down at $o$ of essential
dimension $k$. There exists $c>0$, possibly depending on the limiting
space, such that for all sufficiently large $i$,
$$
             \frac{V(R_i)}{V(r)}\ge c\left(\frac{R_i}{r}\right)^k
                       \qquad (0<r\le R_i).
$$
\end{theorem}

Taking $r=1$ gives $k\le\liminf_i\frac{\log V(R_i)}{\log R_i}$.
The same choice excludes $k\ge2$ whenever $V(R_i)=o(R_i^2)$.
In this case the limit is one-dimensional since it contains a ray.
For the exponent $\alpha=1$ in his notation, Ye
\cite[Theorem~B]{Ye} obtained this conclusion under an additional
lower bound on the volumes of unit balls centered on $\partial B_{R_i}(o)$.

Navarro, Pan and Zhu \cite[Question~1.3]{NPZ} asked about the diameter
growth of distance spheres when the relative volume growth
$$
       \mathrm{RV}(s)=\limsup_{r\to\infty}\frac{V(sr)}{V(r)}
                  \qquad(s>1)
$$
is $o(s^2)$ as $s\to\infty$. Theorem~\ref{en:dim} gives
$\mathrm{RV}(s)\ge s^k$. If $\mathrm{RV}(s)<s^2$ for some $s>1$,
or if $V(R)=o(R^2)$, then Corollary~\ref{en:diameter} gives
$$
                      \diam(\partial B_R(o))=o(R)
$$
in the ambient distance unless $M$ is isometric to $\R\times N$
with $N$ compact.

The quadratic upper bound leaves only dimensions one and two.
In the absence of one-dimensional limits we can also identify the
metric and the measure.

\begin{theorem}\label{en:cones}
Let $M^n$ be complete and noncompact, $n\ge3$, with $\Ric\ge0$.
Suppose that $V(R)=O(R^2)$ and that no blow-down at $o$ has essential
dimension one. Then there are constants $0<c\le C<\infty$ such that
$cR^2\le V(R)\le CR^2$ for all sufficiently large $R$. Every blow-down
at $o$ is a flat two-dimensional cone based at its vertex, with measure
proportional to area. Its link
is a closed interval of length at most $\pi$ or a circle of length at
most $2\pi$, with a common positive lower bound for the lengths.
In particular, for every fixed $\lambda>0$,
$$
                     \lim_{R\to\infty}\frac{V(\lambda R)}{V(R)}
                     =\lambda^2 .
$$
\end{theorem}

In a counterexample to Theorem~\ref{intro:main} with no
one-dimensional blow-down, a single circular link would force all
links to be circular, by connectedness and the uniform lower length
bound. The resulting nonzero class in first cohomology at infinity
would contradict duality. Thus in this case large annuli are
approximated by annuli in flat sectors. Either a one-dimensional
limit or a sector will allow us to control the image of a boundary
group in a larger annulus.

To see why this suffices, consider the three domains in the diagram.
We compare their boundary groups in the region between the inner
and outer boundaries. By the cellular Gerstenhaber--Rothaus
theorem of An and Yoon \cite[Theorem~6.8]{AY} and residual
finiteness, the fundamental group of the inner boundary injects
into that of this region. Its image lies in the image of the
middle boundary group.
In a one-dimensional limit the connected middle boundary shrinks
to a point, so its image group is virtually nilpotent by
Kapovitch and Wilking \cite[Theorem~1]{KW}. In a sector this
image lies in the group generated by the two wall groups along
a circular arc. The interior group is virtually nilpotent by the
same lemma and even virtually abelian by Naber and Zhang
\cite[Theorem~2.27]{NZ}. Nonbranching in limits of local covers
bounds its index in each wall group by two. Modulo the interior
group the wall groups generate a quotient of the infinite
dihedral group. In both cases $\pi_1(\partial B)$ is
virtually solvable. The homology sphere condition and a spin filling
of signature zero then identify $\partial B$ as $S^3$.

\subsection{Smooth embeddings and the spherical Busemann function}

We now turn to the other half of the smooth argument. The
embedding criterion makes no assumption on the boundary. It
uses the ambient geometry and, in the second case, the handles
of the domain.

\begin{theorem}\label{intro:embed}
Let $M^4$ be complete and noncompact with $K_2\ge0$, and let
$B\subset M$ be a compact, connected, simply connected smooth
domain. Then $B$ embeds smoothly in the standard $S^4$ in each
of the following cases.
\begin{enumerate}[label=\textup{(\roman*)}]
\item $M$ satisfies the calibrated ray condition of
Theorem~\ref{intro:rank}.
\item $M$ is not diffeomorphic to the total space of a real plane
bundle over a closed surface, and $B$ admits a handle decomposition
with handles of index at most two.
\end{enumerate}
\end{theorem}

Part \textup{(i)} follows by lifting to the universal cover.
We use part \textup{(ii)} in the proof of Theorem~\ref{intro:main}.
Contractibility excludes the exceptional bundles, since the zero
section would give nonzero second homology modulo two. The proof explains the exception geometrically. Suppose
a $1$-Lipschitz function is constant on a closed totally geodesic
surface and every unit normal starts a ray calibrated by this
function. The normal exponential map is then a diffeomorphism.

The exception is necessary. The unit disk bundle of the
tautological line over $\mathbb{CP}^1$ satisfies all the other
hypotheses of \textup{(ii)} for a suitable ambient metric.
It even has boundary $S^3$, but the self-intersection of the zero
section prevents an embedding in $S^4$ (Example~\ref{ex:bundle}).

The construction of the domains and the proof of their embeddability
both use compact sublevel sets of $\widehat b_p$. Shen
\cite[Section~2.1 and Theorem~7]{Shen} showed, in particular,
that a complete open four-manifold with $K_2\ge0$ and $K_2>0$
outside a compact set has the homotopy type of a graph if these
sublevel sets are compact. Pan and Wei \cite[Theorem~A]{PW} constructed examples
with positive Ricci curvature and nonproper spherical Busemann
function. Even $K_2>0$ does not suffice. Xue
\cite[Theorems~1.4 and~3.1]{Xue} constructed complete metrics on
$\R^n$, $n\ge3$, with $2$-positive curvature operator for which
$\widehat b_p$ is nonproper for every $p$. They have $K_2>0$
since $v\wedge e_1$ and $v\wedge e_2$ are orthonormal bivectors.

For us the upper volume bound forced by the compact obstruction
supplies the missing compactness.
The next theorem uses the distance to the entire sphere in the
definition of $\widehat b_p$. This function dominates the supremum
of the Busemann functions of rays from $p$.

\begin{theorem}\label{intro:spherical}
Let $M^n$ be complete and noncompact with $\Ric\ge0$.
Fix $p\in M$ and write $V(R)=\vol B_R(p)$.
If $R_i\to\infty$ and $V(R_i)\le C R_i^2$, then
$$
    \lim_{i\to\infty}\ \min_{x\in\partial B_{R_i}(p)}
                         \frac{\widehat b_p(x)}{R_i}=1 .
$$
In particular, if $V(R)=O(R^2)$ then $\widehat b_p$ has compact
sublevel sets and $\frac{\widehat b_p(x)}{d(p,x)}\to1$ at infinity.
\end{theorem}

\subsection{How the arguments fit together}

\emph{Two comparisons for distance.}
For Theorem~\ref{thm:comparison} we minimize a weighted integral
of a decreasing function of the distance to a compact set.
Disintegration over nearest points gives a balance of initial
velocities. It cancels the first-order terms when the initial
point moves along either of the two secants. The averaged second
variation then gives a radial heat inequality in dimension $n-2$.

For Theorem~\ref{intro:spherical} we use two distant points at very
different radii. Let $s$ and $t$ be the sum and difference of the
two negative distance functions, each normalized at $p$. Almost
everywhere
$$
          \langle ds,dt\rangle=0,\qquad |ds|^2+|dt|^2=4.
$$
The first identity allows us to test the Laplacian of $s$ in a thin
band of $t$ with no cost from differentiating the band cutoff. A
deficit in the spherical function would give such a band containing
a fixed ball about $p$ and avoiding both poles. The quadratic volume
bound would force both gradient energies on that ball to be small,
contradicting the second identity.

\emph{Two applications of the same area estimate.}
On a fixed compact region we approximate an exponential of
$\widehat b_p$ by smooth functions whose Hessians have almost
nonnegative trace on every two-plane. We minimize weighted area
among ambient deformations, with a weight tending to infinity
at a high level of the approximation. Two first variation tests
give a stationary limit above the fixed boundary data. They force
its support there into the set of \emph{balanced points}. At such
a point some convex combination of initial directions of calibrated
rays vanishes. Along each of these rays, parallel translation of
the same two-plane gives normal Jacobi fields.

For the embedding problem we start with a spine of dimension
at most two. In fact, under the hypotheses on $M$ in
Theorem~\ref{intro:embed}\textup{(ii)},
each compact connected countably two-rectifiable set of finite
area has a neighborhood admitting one connected cover in which
all compact sets have neighborhoods smoothly embeddable in $S^4$
(Theorem~\ref{ob:general}).
A maximum principle propagates independent pairs of calibrated
directions along their common orthogonal planes. This gives totally
geodesic surfaces. We treat isolated surfaces by their normal bundles
and use a short transverse flow on a double cover near the remaining
compact set. To transfer this conclusion back from the support of a
weak limit, we move the cores of the dual handles. A compact set
carrying an obstruction outside the limiting support would have to
meet every such perturbation and hence have a definite area there.

For the domain problem we start with a loop in an open sublevel
and a disk spanning it in $M$. On the balanced set the oscillation
of the spherical function at scale $r$ is $o(r^2)$ locally uniformly.
A nonempty slice of the limiting support above the loop has
an $r$-neighborhood of volume at least $cr^2$. A packing argument
places these heights in a closed null set (Lemma~\ref{height:null}).
We can thus cut the deformed disks in a band of vanishing area
and cap the short curves in the sublevel. Each component of the
sublevel therefore injects on fundamental groups into $M$ and is
simply connected when $M$ is contractible. In that case we use
one Morse function with critical indices at most two overall and
at most one near the chosen heights to obtain nested smooth
contractible domains.

\emph{From the heat kernel to the cone.}
In the proofs of Theorems~\ref{en:dim} and~\ref{en:cones} we
compare heat kernels at times $t$ and $\lambda\sqrt t$.
When the growth is at most quadratic and all limits have
dimension two, varying $\lambda$ gives $tI(t)\to1$ for the
Fisher information $I(t)$ of the heat kernel. Testing the dissipation on
squared differences of functions identifies two directions that
account for the entire Hessian energy. This yields the sharp heat
gradient estimate with dimension two on the limit. The volume
ratio identity can now be used with the same dimension in the
volume cone theorem of De Philippis and Gigli \cite{DPGvolume}.

\emph{A comparison for split limits.}
If a pointed Gromov--Hausdorff limit of complete $n$-manifolds
with $K_2\ge0$, $n\ge4$, splits off a line, the other factor has
nonnegative Alexandrov curvature
(Proposition~\ref{sp:cbb}). We pair a transverse direction with
the line direction, keeping track of the flux on both sides of
the cut locus. It also follows that the Hausdorff and essential dimensions of
the factor agree. This comparison is independent of the proof of
Theorem~\ref{intro:main}.

\emph{Organization.}
In Sections~\ref{sec:compact} and~\ref{sec:group} we prove the volume
comparison and smooth classification in arbitrary dimension.
In Section~\ref{pre:start} we prove Theorem~\ref{intro:spherical} and
prepare the limit arguments of Sections~\ref{en:start}
and~\ref{en:scales}. Section~\ref{ray:start} treats the ray
condition. In Sections~\ref{pair:start} and~\ref{ob:start} we establish
the embedding criterion. In Section~\ref{co:start} we construct the
domains and in Section~\ref{co:groups} we complete the proof of
Theorem~\ref{intro:main}. Section~\ref{sp:start} concerns split
limits.

\section{A volume comparison for compact sets}\label{sec:compact}

In this section and the next, $M^n$ is complete and noncompact,
$n\ge3$ and $K_2\ge0$. Write $V(R)=\vol B_R(p)$.

\subsection{Compact sets and one-handles}

Let $\mathcal K$ denote the family of nonempty compact subsets of $M$
which are contained in the interior of no $1$-handlebody in $M$.
Our aim is to prove the volume bound in Theorem~\ref{thm:comparison}
when this family has a member in $\overline B_\rho(p)$.
In this subsection we need only the smooth structure of $M$ and $n\ge3$.

The family $\mathcal K$ is invariant under ambient diffeomorphisms.
It is closed under Hausdorff convergence in a compact region, since
containment in an open set persists under a sufficiently small perturbation
of a compact set. We will use the following observation twice.

\begin{lemma}\label{lem:arc}
Suppose that a compact set $A$ lies in the interior of a $1$-handlebody.
The same holds for $A$ together with a point, or for $A$ together with
a smooth embedded arc with both endpoints in $A$.
\end{lemma}

\begin{proof}
Move the boundary of the handlebody slightly, keeping $A$ in the interior,
so that it misses the point or is transverse to the arc. For a point
outside, add a disjoint small ball. In the other case there are only
finitely many crossings. Attach disjoint thin one-handles along the
portions of the arc in the exterior, with their feet on the boundary.
The crossings then lie in the interior. We can round the corners away
from $A$ and the arc.

To see that the enlarged domain still has only zero- and one-handles,
one may move the new attaching disks into the unused parts of the
boundaries of the zero-handles. Each boundary component contains such a
part. Shrink the disks and move them one at a time along paths avoiding
the other disks, using $n-1\ge2$. An isotopy of the boundary extends over
a collar. This changes the handle presentation by a diffeomorphism.
\end{proof}

Call $K\in\mathcal K$ minimal under inclusion if no proper compact subset
belongs to $\mathcal K$. The following restriction on the directions of
the secants of $K$ will supply two directions for the curvature estimate.

\begin{lemma}\label{lem:projection}
A set $K\in\mathcal K$ minimal under inclusion has no isolated points.
There are at most countably many $x\in K$ for which, in some smooth
coordinates, a linear functional $a$ of norm one and a constant $c>0$
satisfy
\begin{equation}\label{eq:projection}
        |a(z-x)|\ge c|z-x|
        \qquad\text{for all $z\in K$ sufficiently close to $x$.}
\end{equation}
\end{lemma}

\begin{proof}
A singleton lies in a ball. If $x$ were isolated, we could apply
Lemma~\ref{lem:arc} to $K\setminus\{x\}$ and put $x$ back.
For the second assertion, fix a countable atlas. The first order
expansion of a change of coordinates shows that \eqref{eq:projection}
is preserved with a possibly different functional and a smaller constant.
We may thus work in one chart, take $a$ in a countable dense set, and
fix a rational $0<c\le1$ and a rational radius on which the inequality
holds. We identify points with their coordinates.

Cover the chart by countably many patches small enough that the closed
cylinder below stays in the chart and within the prescribed radius of
both ends whenever the ends lie in the same patch. This is possible
since its diameter is at most a fixed multiple of the patch diameter
divided by $c$. Suppose three distinct points in one patch satisfy the
inequality with these data. Order them by $a$ and denote the extreme
points by $x,y$. Put $L=a(y-x)>0$. In the coordinates
$$
        z=x+\frac{t}{L}(y-x)+u,\qquad u\in\ker a,
$$
take the open cylinder $0<t<L$, $|u|<\frac{10L}{c}$. For $z\in K$ in
its closure or in the patch with $0\le t\le L$, the estimates at $x,y$
give
$$
 |u|\le |z-x|+\frac{t}{L}|y-x|\le\frac{2t}{c},
 \qquad |u|\le\frac{2(L-t)}{c}.
$$
In particular the middle point is in the cylinder, the lateral wall
misses $K$, and the bases meet $K$ only at $x,y$.

The compact set left after removing the open cylinder is a proper
subset of $K$. By minimality and Lemma~\ref{lem:arc}, this remainder
together with $[x,y]$ lies in the interior of a $1$-handlebody.
That interior contains all points with $0\le t\le L$ and $|u|<\eta$
for some $\eta>0$. Choose $0<\delta<\frac{L}{2}$ with
$\frac{2\delta}{c}<\eta$. In the cylinder use the vector field
$$
             (0,-\alpha(t)\beta(|u|^2)u),
$$
where the smooth cutoffs take values in $[0,1]$, vanish near the
respective ends and wall, and equal one on $[\delta,L-\delta]$
and on $|u|\le\frac{5L}{c}$, respectively. Extend it by zero.
The end strips of $K$ stay in $|u|<\eta$. In the middle strip the
transverse coordinates of points of $K$ shrink exponentially, so one
finite time suffices to move all of $K$ into the interior. Pulling back
the handlebody contradicts $K\in\mathcal K$.
There are thus at most two of the specified points in each patch.
\end{proof}

\subsection{Averaging over minimizing segments}\label{sec:trace}

For a nonempty compact set $K\subset M$ write $d_K(y)=\dist(y,K)$.
We use $dV$ for Riemannian volume and $\Delta=\operatorname{div}\nabla$.
The subscript $\mathrm{ac}$ denotes the density of the absolutely
continuous part of a measure with respect to $dV$.

\subsubsection{Distance functions}

The function $d_K^2$ is locally semiconcave, including on $K$.
Indeed, take a minimizing segment from $K$ to $y$, parametrized on
$[0,1]$. Vary the endpoint to $\exp_y\xi$ by exponentiating along
the segment the parallel translate of $\xi$ multiplied by the
parameter. The energy of the resulting curve is a smooth upper
support for $d_K^2$ at $y$. For $y$ in a compact set the segments
and their velocities stay in a compact part of the tangent bundle.
Locally the supports thus have a common upper bound on their coordinate
second derivatives. Taking second differences gives the assertion.
Off $K$ the same holds for $d_K$.

A locally semiconcave function has a second order expansion almost
everywhere. In a chart subtract a quadratic polynomial to obtain
a concave function and apply Alexandrov's theorem
\cite[Corollary~4.8]{Rockafellar} to its negative, extended by
$+\infty$ outside a smaller closed ball. The distributional Hessian
of the semiconcave function is a matrix of locally finite measures
with nonpositive singular part, by testing concavity after the
subtraction in constant directions. Its absolutely continuous density
is the Hessian in the expansion. In fact, at a Lebesgue point of
the density where the singular part has zero density, subtract the
affine term and rescale quadratically. The rescaled functions converge
locally uniformly to the quadratic term, and their distributional
second derivatives converge to the constant density. Passing to
covariant derivatives changes only the absolutely continuous part.

Throughout, take a full measure Borel set on which the expansion
and the Hessian density agree.
Put $u_K=\frac{1}{2}d_K^2$. At a differentiability point $y$ the
minimizing segment $\gamma_y:[0,1]\to M$ from $K$ to $y$ is unique.
Indeed the first variation of the upper support obtained by varying
the endpoint gives $\dot\gamma_y(1)=\nabla u_K(y)$. Use the constant
segment on $K$. The initial point $\pi(y)$ and initial velocity $v_y$
depend continuously on $y$ on this Borel set by compactness. Write
$P_s$ for parallel transport along the segment and set
$$
 \mathcal R_s(e)=
 \langle R(P_s e,\dot\gamma_y(s))\dot\gamma_y(s),P_s e\rangle .
$$
At a point of second order expansion, varying the endpoint in the
direction $P_1e$ using the field $sP_s e$ gives
\begin{equation}\label{eq:fixed}
 \Hess_{\mathrm{ac}}u_K(P_1e,P_1e)
       \le |e|^2-\int_0^1 s^2\mathcal R_s(e)\,ds .
\end{equation}
Here we use the second variation of $\frac{1}{2}\int_0^1|\dot\gamma|^2\,ds$ with geodesic
endpoint curves. The test works also at conjugate endpoints.
Taking the trace and including the singular part gives
\begin{equation}\label{eq:square}
 \Delta u_K\le n\,dV,\qquad
 |\nabla u_K|^2=2u_K\quad\text{almost everywhere}.
\end{equation}

\subsubsection{A finite family of minimizing segments}

Let $k$ be smooth, nonnegative and compactly supported on $[0,\infty)$,
with $k(0)>0$ and $k'<0$ wherever $k>0$. Let $w$ be a positive
continuous function on $M$. Suppose $K\in\mathcal K$ minimizes
\begin{equation}\label{eq:cost}
                 \int_M w(y)k(u_K(y))\,dV(y)
\end{equation}
over $\mathcal K$. We prove existence for the kernels of interest
in Subsection~\ref{sec:volume}. Disintegrate the finite measure
$d\Lambda=-wk'(u_K)\,dV$ with respect to $\pi$. Write
$\sigma=\pi_\#\Lambda$ and let $\Lambda_x$ be the conditional
probability on $\pi^{-1}(x)$, so that
$$
 \int h\,d\Lambda=\int_K\left(\int h\,d\Lambda_x\right)d\sigma(x).
$$

\begin{proposition}\label{prop:average}
For $\sigma$-almost every $x$ we have
\begin{equation}\label{eq:average}
       \int\Delta_{\mathrm{ac}}u_K(y)\,d\Lambda_x(y)\le n-2 .
\end{equation}
\end{proposition}

\begin{proof}
The minimizer is minimal under inclusion. Removing any part of $K$
while leaving a nonempty compact set decreases the integrand weakly
everywhere and strictly near any removed point, by the assumptions
on $k$. Thus Lemma~\ref{lem:projection} applies.

Let $\Phi_\tau$ be the flow of a compactly supported smooth field
$Y$. At a point of uniqueness,
$$
 \left.\frac{d}{d\tau}\right|_{\tau=0}u_{\Phi_\tau(K)}(y)
       =-\langle v_y,Y(\pi(y))\rangle .
$$
Varying the initial point of $\gamma_y$ gives the upper estimate.
For the reverse estimate, move the starting point of a minimizing
segment for $\Phi_\tau(K)$ back by $\Phi_{-\tau}$. These segments
converge to $\gamma_y$ and the second derivatives of the trial
energies stay bounded. The same calculation covers $v_y=0$.
The integrands have common compact support for small $\tau$, and
distance changes by at most $|\tau|\sup|Y|$. Differentiation under
the integral and minimality give
$$
 0=\int\langle v_y,Y(\pi(y))\rangle\,d\Lambda(y),\qquad
 \int v_y\,d\Lambda_x(y)=0\quad\text{for $\sigma$-almost every }x.
$$
The second assertion follows by testing in local frames.

Fix such an $x$ where the conditional measure is concentrated on
points of second order expansion and $\Delta_{\mathrm{ac}}u_K$ is
conditionally integrable. This holds almost everywhere since
$\Lambda$ has bounded density and compact support. There are
finitely many such points $y_j$ over $x$ and positive weights
$a_j$ summing to one with
$$
 \sum_j a_j v_{y_j}=0,\qquad
 \sum_j a_j\Delta_{\mathrm{ac}}u_K(y_j)
      =\int\Delta_{\mathrm{ac}}u_K\,d\Lambda_x .
$$
Indeed the mean of an integrable finite-dimensional vector belongs
to the convex hull of its values on any full measure set. It lies
in the closed convex hull by separation. At a relative boundary
point a supporting hyperplane contains the vector almost surely,
so we can reduce the affine dimension. In the relative interior
one can enclose the mean in a simplex with vertices in the convex
hull by approximation.

For $\xi\in T_xM$ with $\exp_x\xi\in K$, vary both endpoints of
$\gamma_y$ by the parallel field $P_s\xi$, using the exponential
map. Only the displaced curve used for the comparison has to start
in $K$. The intervening curves in the variation are unrestricted.
The first variation of the energy
vanishes, so the expansion of $u_K$ at $y$ gives
\begin{equation}\label{eq:moving}
 \langle v_y,\xi\rangle+
 \frac{1}{2}\left(\Hess_{\mathrm{ac}}u_K(P_1\xi,P_1\xi)
                      +\int_0^1\mathcal R_s(\xi)\,ds\right)
                 \le o_y(|\xi|^2).
\end{equation}
Every limiting unit secant $e$ of $K$ at $x$ therefore satisfies
$\langle v_y,e\rangle\le0$ for $\Lambda_x$-almost every $y$.
Balance forces equality, and the same argument gives equality for
each of the finitely many $y_j$. At least one such $e$ exists
since $x$ is not isolated. Thus $\sigma$ has no atoms. In fact, at an atom the preceding
conclusions apply to the conditional probability at that point.
For one such $e$ we would have $y=\exp_x(v_y)\in\exp_x(e^\perp)$
for $\Lambda_x$-almost every $y$. This image is a countable union
of smooth images of bounded subsets of an $(n-1)$-plane. Its
volume is zero, whereas its $\Lambda$-measure would be positive.

We can now exclude the countable exceptional set of
Lemma~\ref{lem:projection}. Choose any limiting unit secant $e_1$.
Failure of \eqref{eq:projection} for $\langle e_1,\cdot\rangle$
in normal coordinates gives another limiting unit secant $e_2$
orthogonal to $e_1$. Put $S=\operatorname{span}(e_1,e_2)$.
Sum \eqref{eq:moving} over the finite family with weights $a_j$.
The linear terms cancel exactly. Divide by $|\xi|^2$ and pass to
the limit along secants tending first to $e_1$ and then, in a
separate inequality, to $e_2$. In the remaining $n-2$ directions
use \eqref{eq:fixed}. Writing $\mathcal R_{j,s}$ for the form along
$\gamma_{y_j}$, we obtain
\begin{align*}
 \sum_j a_j\Delta_{\mathrm{ac}}u_K(y_j)
 &\le n-2-\sum_j a_j\int_0^1
  \left((1-s^2)\tr_S\mathcal R_{j,s}+s^2\tr\mathcal R_{j,s}\right)ds .
\end{align*}
Both traces are nonnegative by $S\perp v_{y_j}$, $K_2\ge0$ and
$\Ric\ge0$. This proves \eqref{eq:average}.
\end{proof}
\begin{example}\label{ex:product}
On $S^2\times\R^{n-2}$ with the product metric, the set
$K_0=S^2\times\{0\}$ belongs to $\mathcal K$ by its nonzero class
in second homology. Every $K\in\mathcal K$ projects onto $S^2$,
since the complement of a fiber is diffeomorphic to $\R^n$.
For any $\theta\in S^2$ choose $(\theta,u)\in K$. Then
$$
 \int_{\R^{n-2}} k(u_K(\theta,v))\,dv
 \ge\int_{\R^{n-2}}k\left(\frac{|v-u|^2}{2}\right)dv
 =\int_{\R^{n-2}}k\left(\frac{|v|^2}{2}\right)dv .
$$
Integrating in $\theta$ shows that $K_0$ minimizes \eqref{eq:cost}
for $w=1$. We have $u_{K_0}(\theta,v)=\frac{1}{2}|v|^2$ and
$\Delta u_{K_0}=n-2$, giving equality in \eqref{eq:average}.
\end{example}

\subsection{Volume comparison}\label{sec:volume}

\begin{proof}[Proof of Theorem~\ref{thm:comparison}]
Take $K_*\in\mathcal K$ in $\overline B_\rho(p)$. We may assume
$R>\rho$. Throughout this proof put $m=n-2$, $T=R^2$ and
$\rho^2\le t\le T$. Constants $c,C>0$ in the final comparison
depend only on $n$ and may change from line to line.

\par\smallskip
\noindent\textbf{Step 1.} Use the variable $u=\frac{1}{2}\ell^2$ for
a radial distance $\ell$. In this variable the radial heat operator
in dimension $m$ has first derivative coefficient $m$, as in
\eqref{eq:average}. Set
$$
 H(t,u)=t^{-\frac{m}{2}}\exp\left(-\frac{u}{2t}\right),
 \qquad k(t,u)=T^{-\frac{m}{2}}\psi\big(T^{\frac{m}{2}}H(t,u)\big).
$$
Here $\psi$ is a fixed smooth convex function vanishing on
$(-\infty,\frac{1}{4}]$, with $0<\psi'\le1$ on
$(\frac{1}{4},\infty)$ and $\psi'=1$ on $[\frac{1}{2},\infty)$.
One obtains it by integrating a smooth nondecreasing cutoff.
For each $t$ the kernel $k(t,\cdot)$ satisfies the hypotheses of
Subsection~\ref{sec:trace}. Its support lies in a common bounded interval
for $\rho^2\le t\le T$. We have $0\le k\le H$ and
\begin{equation}\label{eq:lower}
 k(t,u)\ge T^{-\frac{m}{2}}\psi(e^{-\frac{1}{4}})
                \quad\text{if }2u\le t.
\end{equation}
Primes denote derivatives in $u$. Since
$\partial_t H=2uH''+mH'$, we have
\begin{equation}\label{eq:heat}
 2uk''+mk'-\partial_t k
       =2uT^{\frac{m}{2}}\psi''\big(T^{\frac{m}{2}}H\big)(H')^2\ge0.
\end{equation}
In particular the truncation preserves the required sign.

The weight will keep the minimizing sets in a compact region. Put
$r(y)=d(p,y)$ and
$$
 q(t,y)=1+\frac{r(y)^2+(6n-4)(T-t)}{T},
 \qquad w(t,y)=q(t,y)^n .
$$
By \eqref{eq:square} for the singleton $\{p\}$,
\begin{align}
 \partial_t w\,dV+\Delta w
 &=nq^{n-1}(\partial_t q\,dV+\Delta q)
                +n(n-1)q^{n-2}|\nabla q|^2\,dV\notag\\
 &\le\frac{4n(n-1)}{T}q^{n-2}\left(\frac{r^2}{T}-q\right)dV
 \le0 .\label{eq:weight}
\end{align}
For the measure chain rule test the Laplacian of $q$ with $nq^{n-1}$
times the test function. Compactly supported Lipschitz tests are
admissible by smooth approximation with common compact support,
uniformly and in $W^{1,2}$.

\step{2} We prove existence of minimizers for
$$
 J(t)=\inf_{K\in\mathcal K}
           \int_M w(t,y)k(t,u_K(y))\,dV(y).
$$
The cost of $K_*$ is uniformly bounded over the fixed time interval.
Conversely, for $x\in K$ the kernel is bounded below on
$B_{\frac{\rho}{2}}(x)$ by \eqref{eq:lower}. On this ball the weight
is at least $c_1(1+r(x))^{2n}$ by the triangle inequality.
Also, Bishop--Gromov comparison gives
$$
 \vol B_{\frac{\rho}{2}}(x)\ge
 \left(\frac{\rho}{2+2r(x)+\rho}\right)^n V(1),
$$
by comparison with $B_{1+r(x)+\frac{\rho}{2}}(x)\supset B_1(p)$.
Thus the cost is at least $c_2(1+r(x))^n$. Here $c_1,c_2>0$ may
depend on the fixed radii and on $(M,p)$.

It follows that all sets of cost at most one above the uniform upper
bound lie in one compact ball. The nonempty compact subsets of this
ball form a compact space for the Hausdorff metric, and $\mathcal K$
is closed there. Hausdorff convergence gives uniform convergence of
distance functions. The integrands are supported in a common compact
tube and the costs are continuous, so the infimum is attained.
The time derivatives of these costs are uniformly bounded on the
fixed interval, which also proves that $J$ is Lipschitz.

\step{3} We show that $J$ is nonincreasing. At an interior time
of differentiability choose any minimizer $K$ at that time.
Its cost as a function of time touches $J$ from above, so their
derivatives agree. Write $u=u_K(y)$ and $F(y)=k(t,u_K(y))$.
The function $F$ is locally semiconvex since $k$ is smooth and
nonincreasing in $u$ and $u_K$ is locally Lipschitz and semiconcave.
Thus the singular part of $\Delta F$ is nonnegative. By
\eqref{eq:square} its absolutely continuous density is
$2uk''+k'\Delta_{\mathrm{ac}}u_K$. With $d\Lambda=-wk'\,dV$,
\eqref{eq:heat} yields
\begin{align*}
 \int_M w\,\partial_t k(t,u_K)\,dV
 &\le \int_M w\,\Delta F
   +\int_M\left(\Delta_{\mathrm{ac}}u_K-m\right)d\Lambda\\
 &\le \int_M F\,\Delta w .
\end{align*}
The second integral on the right of the first line is nonpositive
by Proposition~\ref{prop:average} and disintegration. The identity
$\int w\,\Delta F=\int F\,\Delta w$ follows by testing both
Laplacians as in Step~1, with a cutoff equal to one on a neighborhood
of the support of $F$. Both expressions equal
$-\int\langle\nabla w,\nabla F\rangle\,dV$.
Together with \eqref{eq:weight} this gives
$$
           J'(t)\le\int_M F(\partial_t w\,dV+\Delta w)\le0 .
$$
Since $J$ is Lipschitz, $J(T)\le J(\rho^2)$.

\step{4} We compare the endpoint values. At time $\rho^2$ use $K_*$
and the bounds $d_{K_*}\ge(r-\rho)_+$ and
$w(\rho^2,\cdot)\le C(1+\frac{r}{\rho})^{2n}$.
Summing over $j\rho\le r<(j+1)\rho$ and using Bishop--Gromov gives
$$
 J(\rho^2)\le C\frac{V(\rho)}{\rho^m}
       \sum_{j=0}^\infty(j+2)^{3n}
          \exp\left(-\frac{(j-1)_+^2}{4}\right)
 \le C\frac{V(\rho)}{\rho^m}.
$$
At time $T$ take any $K\in\mathcal K$ and $x\in K$. On $B_R(x)$
the kernel is at least $cR^{-m}$ by \eqref{eq:lower}, and
$w(T,\cdot)\ge c(1+\frac{r(x)}{R})^{2n}$. Also,
$$
 \vol B_R(x)\ge\left(1+\frac{r(x)}{R}\right)^{-n}V(R)
$$
by comparison with $B_{R+r(x)}(x)$. This gives
$J(T)\ge c\frac{V(R)}{R^m}$ uniformly over all competitors.
Combining the two bounds proves the theorem.
\end{proof}

\section{Covering groups and smooth recognition}\label{sec:group}

We separate the group argument from the growth assumption. Its
geometric input is that every compact set in $M$ lies in the interior
of a $1$-handlebody. We will use two ways of obtaining this input.
By Theorem~\ref{thm:comparison} it holds whenever
\begin{equation}\label{eq:weaker}
             \limsup_{R\to\infty}\frac{V(R)}{R^{n-2}}=\infty .
\end{equation}
In dimension four we will also obtain it from calibrated rays
in Section~\ref{ray:start}.

Let $\Pi:X\to M$ be the universal Riemannian cover,
$x\in\Pi^{-1}(p)$ and $\Gamma$ the deck group. The metric on $X$
is complete and has $K_2\ge0$. Lifting minimizing segments from $p$
shows that $\Pi(B_R(x))=B_R(p)$, so $\vol_X B_R(x)\ge V(R)$.
In particular \eqref{eq:weaker} passes to $X$.

Count the elements of $\Gamma$ by
$N(R)=\#\{g\in\Gamma:d(x,gx)\le R\}$. We have
\begin{equation}\label{eq:count}
        N(R)V(R)\le\vol_X B_{2R}(x)\le\omega_n(2R)^n .
\end{equation}
In fact, lifting the radial minimizing segments off the cut locus of
$p$ gives a section over a full measure subset of $B_R(p)$ with image
in $B_R(x)$. Its image has volume $V(R)$, and its distinct deck
translates are disjoint. The translates counted by $N(R)$ lie in
$B_{2R}(x)$. The upper bound follows from Bishop--Gromov.

\begin{proposition}\label{prop:group}
If every compact set in $M$ lies in the interior of a $1$-handlebody,
then $\Gamma$ embeds in $(\Q,+)$. It is cyclic if in addition
$\limsup_{R\to\infty}\frac{V(R)}{R^{n-1}}>0$, and trivial if this
upper limit is infinite.
\end{proposition}

\begin{proof}
Each component of a $1$-handlebody has the homotopy type of a finite
graph. If a positive power of a loop is null-homotopic, enclose the loop and
a null-homotopy of that power in a single such component. Since its
fundamental group is free, the loop itself is null-homotopic there.
Thus $\Gamma$ is torsion-free. The same enclosure for the image of a
map from $S^k$ gives $\pi_k(M)=0$ for $k\ge2$.

Here we also need the orbit count from $\Ric\ge0$.
Take $a,b\in\Gamma$ and put $D=\max\{1,d(x,ax),d(x,bx)\}$.
By \eqref{eq:count}, words of length at most $j$ represent at most
$N(jD)=O(j^n)$ elements. There are $4\cdot 3^{j-1}$ reduced words of
length $j\ge1$ in two formal generators, so some nonempty reduced
word in $a,b$ is trivial. Enclose based loops for both elements and a null-homotopy
of this word in a single component of a $1$-handlebody. The subgroup
they generate there is free, by taking the corresponding cover of
the graph, and satisfies the same relation.

A free group of rank two admits no relation in a generating pair.
Indeed, each nonempty reduced word in a basis survives in a finite
permutation group. Trace the word along a path of distinct vertices
and extend the two resulting partial permutations of the vertices.
For a surjective endomorphism, precomposition acts injectively and
hence bijectively on the finite set of homomorphisms to this
permutation group. Thus the word cannot lie in the kernel of the
endomorphism. Applying this to the map from a basis to a generating
pair proves the assertion. The subgroup in the handlebody is therefore
trivial or cyclic, and so is its image in $\Gamma$.

Induction gives the same conclusion for every finitely generated
subgroup of $\Gamma$. We may now assume $\Gamma$ is nontrivial.
Fix $a\ne1$ and
send $b$ to $\frac{i}{j}$ whenever $b^j=a^i$ with $j\ne0$.
Within any cyclic subgroup containing $a$ and $b$, this value is
the ratio of their exponents, with the exponent of $a$ in the
denominator. Working in a cyclic subgroup containing $a$ and any
two given elements proves that the map is a well-defined injective
homomorphism.

Finally, a positive upper limit for the ratio with exponent $n-1$
gives $N(R_i)\le C R_i$ on a sequence tending to infinity.
For any finite collection of distinct left cosets $g_l\langle a\rangle$
and $R_i\ge 2\max_l d(x,g_l x)$, each coset contributes all elements
$$
              g_l a^j,\qquad 0\le j\le\frac{R_i}{2d(x,ax)} .
$$
Thus the number of cosets has a bound independent of the collection.
It follows that $\Gamma$ is finitely generated and hence cyclic.
If the upper limit is infinite, along a sequence we even have
$N(R_i)=o(R_i)$. This contradicts the count in the single coset
$\langle a\rangle$.
\end{proof}

\subsection{Smooth recognition}\label{sec:smooth}

\begin{lemma}\label{lem:engulf}
Let $W$ be a connected smooth manifold without boundary of dimension
$n\ge4$, and let $U\subset W$ be open and connected with
$\pi_1(U)\to\pi_1(W)$ surjective. If a compact set $A$ lies in the
interior of a $1$-handlebody in $W$, some compactly supported ambient
isotopy carries $A$ into $U$.
\end{lemma}

\begin{proof}
We first construct a field $Y$ compressing a $1$-handlebody $B$
containing $A$ in its interior to a finite graph. We give the local
model since we will also use it with two-handles in
Section~\ref{ob:start}.

On each zero-handle use the radial field $-u$. On a one-handle
$[-1,1]\times D^{n-1}$ take
$$
             Y=f_1(x)\partial_x-g_1(x)z\cdot\partial_z .
$$
Near the middle use $f_1=x$, $g_1=1$. Require $xf_1(x)>0$ for
$x\ne0$, with $g_1\ge0$ everywhere and $g_1>0$ off short end
collars. Take $f_1=\pm1$, $g_1=0$ near the two feet.
Use the inward flow time on the zero-handles as a collar coordinate.
The fields match in this coordinate for any attaching maps.

Round so that the field points strictly inward. More explicitly,
in the coordinates given by the axial variable increasing towards
the attachment and the transverse radius, start the rounding on
the straight side where the transverse contraction is still positive.
Choose the rounding arc $(a,r)$ with $a',r'>0$ in its interior
and ending tangent to the preceding boundary. For the field
$(F,-gr)$ in these coordinates the inward condition is $Fr'+gr a'>0$.
It holds along the arc, including the two ends by $g>0$ at the
start and $F>0$ at the finish. This includes the entire portion of the side where
the transverse component would vanish. One can work in slightly
enlarged collars and transport the rounded model to $B$.

Extend $Y$ to a compactly supported field on $W$ with flow $\Psi_t$.
The set $P=\bigcap_{t\ge0}\Psi_t(B)$ consists of the zero-handle
centers, the one-handle axes and their radial continuations into
the zero-handles. Indeed a trajectory remaining in $B$ for all
backward time must either stay at a center or eventually lie in a
one-handle. There $x$ tends to zero in backward time and any nonzero
transverse coordinate would grow exponentially. Conversely these
centers and continued axes have entire backward trajectories in $B$.
The images of $B$ are nested compact sets, hence eventually lie in
any prescribed neighborhood of $P$.

Move the vertices of this graph into $U$ by a compactly supported
ambient isotopy. We use smooth isotopy extension in the interior
\cite[Chapter~8, Section~1]{Hirsch}. Choose disjoint small balls
there about the vertices so that the edges meet them only in radial
end segments in the transported coordinates. Removing the interiors
of the balls from $U$ and $W$ preserves connectedness and fundamental
groups by van Kampen. Each remaining arc is
therefore homotopic, relative to short end segments, to an arc in
$U$ with interior outside the balls. Indeed, join the inner ends
of the fixed segments by any path in the complement in $U$, then
correct the path by a loop there representing the difference of
the two path classes in $W$. Collars allow all moving interiors to
avoid the boundary spheres.

These homotopies can be made simultaneous isotopies relative to
shorter end segments. First choose disjoint embedded final arcs by
general position. Smooth the homotopies relative to the ends and
short time intervals at the initial and final arcs. For two distinct
source points at a common time, coincidence has codimension $n$
in a parameter space of dimension three. Vanishing of the spatial
derivative has codimension $n$ with two parameters. Relative
transversality thus excludes both events. For the first assertion,
apply transversality on a countable exhaustion away from the diagonal
of the source points. A perturbation near either moving point varies
its image freely, and pairs of fixed points are already disjoint.
The resulting family of arcs $c_t$ has embedded space-time trace
$(s,t)\mapsto(c_t(s),t)$. The velocities $\partial_t c_t(s)$
extend from these traces to a compactly
supported time-dependent field away from the balls, since they vanish
near the ends. Let $F$ be the final ambient diffeomorphism, fixing
the balls and carrying the arcs into $U$. The combined isotopy
carries $P$ into $U$. First applying $\Psi_t$ for a sufficiently large
fixed time therefore gives the assertion for all of $B$.
\end{proof}

\begin{proposition}\label{prop:tubes}
Let $W$ be a connected open smooth $n$-manifold, $n\ge4$, in which
every compact set lies in the interior of a $1$-handlebody.
If $\pi_1(W)$ is trivial, then $W$ is diffeomorphic to $\R^n$.
If $\pi_1(W)$ is infinite cyclic, then $W$ is diffeomorphic to the
total space of a real vector bundle of rank $n-1$ over $S^1$.
\end{proposition}

\begin{proof}
In the simply connected case let $U$ be a coordinate ball with
parametrized closure. In the cyclic case choose a smooth embedded
circle representing a fixed generator, possible by general position,
and take $U$ to be the interior of a closed tubular disk bundle.
In both cases write the closed model as a unit disk bundle of a
Euclidean vector bundle $E$, over a point or over $S^1$, respectively.
Use parametrizations extending over slightly larger disks.

By Lemma~\ref{lem:engulf}, every compact set lies in the interior of
a pullback of this closed model by an ambient isotopy. Enclose
successively the preceding domain and the next member of a compact
exhaustion. This gives nested domains with parametrizations
$h_j:D_j(E)\to W$, where $D_j(E)$ is the closed radius $j$ disk bundle.
In the circle case each core represents the fixed generator and the
inclusion of each domain in $W$ induces an isomorphism on fundamental
groups.

We adjust the parametrizations inductively. In the outer coordinates
consider $h=h_{j+1}^{-1}h_j$ with image in $\operatorname{int}D_{j+1}(E)$.
Its parametrized core is homotopic there to the zero section by the
choice of generator, or by connectedness for a point. The dimension
count of Lemma~\ref{lem:engulf} makes the homotopy an isotopy.
Extend it in the interior of the outer bundle. We may now write
$h(x,v)=(f(x,v),g(x,v))$, with $h(x,0)=(x,0)$ and
$g(x,v)\in E_{f(x,v)}$.

Shrink the source fibers by a factor $\lambda>0$. For sufficiently
small $\lambda$, continue the isotopy by
\begin{equation}\label{eq:linear}
 (x,v)\longmapsto
 \left(f(x,s\lambda v),\frac{g(x,s\lambda v)}{s}\right),
 \qquad 0<s\le1,
\end{equation}
running $s$ down to zero. The division is in the target fiber.
In local trivializations Taylor's formula with integral remainder
extends \eqref{eq:linear} smoothly to $(x,\lambda A_xv)$ at $s=0$,
where $A_x=D_vg(x,0)$ is invertible since $h$ is an embedding
fixing the zero section. The estimate
$|g(x,s\lambda v)|\le Cs\lambda |v|$ gives a single choice of
$\lambda$ for which all images stay in the outer interior.
For $s>0$ the maps are embeddings by fiber dilation, and at zero
by invertibility of $A$.

Write $\lambda A=OP$ by fiberwise polar decomposition.
Choose $\lambda$ above so that $\|P\|\le1$ and interpolate $P$ to
the identity through positive definite contractions. This ends at
the restriction of the orthogonal bundle automorphism $O$.
Extending the full isotopy gives a diffeomorphism $G$ of the outer
disk bundle, fixed near its boundary, with $G h=O|_{D_j(E)}$ for
the original inner embedding $h$. Replace $h_{j+1}$ by
$h_{j+1}G^{-1}O$. It now agrees with $h_j$ on $D_j(E)$.
The compatible maps exhaust $W$ and give a diffeomorphism $E\to W$.
\end{proof}

\begin{proof}[Proof of Theorems~\ref{thm:main} and~\ref{thm:cover}]
Assume \eqref{eq:weaker}. This holds also on $X$, so by
Theorem~\ref{thm:comparison} all compact sets in $M$ and in $X$
lie in interiors of $1$-handlebodies.
Proposition~\ref{prop:group} gives the group assertions. For $n\ge4$,
Proposition~\ref{prop:tubes} applies to $X$, and also to $M$ if its
fundamental group is finitely generated, since the latter group
is then trivial or infinite cyclic.

When $n=3$, $K_2\ge0$ is precisely $\Ric\ge0$. By Liu
\cite[Theorem~2]{Liu}, either $M$ is diffeomorphic to $\R^3$ or
$X$ splits isometrically as the product of a complete surface of
nonnegative curvature and a line. In the latter case $M$ has
nonnegative sectional curvature. By the soul theorem \cite{CGsoul} in its smooth form
\cite[Theorem~A]{Poor}, $M$ is diffeomorphic to the normal
bundle of a compact boundaryless soul $S$. The inclusion $S\to M$
is a homotopy equivalence and factors through a $1$-handlebody.
Thus $H_i(S;\mathbb F_2)=0$ for $i\ge2$, so $S$ is a point or a
circle by mod two top homology. In the circle case the bundle pulls
back to a trivial bundle over the line. This proves the assertions
about $X$ and the bundle in all dimensions.

Finally, the growth assumption in Theorem~\ref{thm:main} implies
\eqref{eq:weaker} and forces $\Gamma=1$ by Proposition~\ref{prop:group}.
Thus $M=X$ is diffeomorphic to standard $\R^n$.
\end{proof}

\section{The spherical Busemann function and local covers}\label{pre:start}

Theorem~\ref{thm:comparison} bounds volume from above when
enclosure fails. In dimension four this bound is quadratic. We
first show how even a sequence of quadratic upper bounds controls
the location of the levels of $\widehat b_p$. Here we work in any
dimension and assume only $\Ric\ge0$.
\subsection{The spherical Busemann function}

\begin{proof}[Proof of Theorem~\ref{intro:spherical}]
For $T>d(p,x)$ the functions $T-d(x,\partial B_T(p))$ decrease
as $T$ increases, since a path to a larger sphere must cross the
smaller one. They lie between $-d(p,x)$ and $d(p,x)$. Thus
$\widehat b_p$ is well defined and $1$-Lipschitz, and convergence is
uniform on compact sets. A shortest segment from $x$ to
$\partial B_T(p)$ is calibrated, up to its endpoint, by
$T-d(\cdot,\partial B_T(p))$. Its length is at least $T-d(p,x)$.
A subsequential limit therefore gives a ray from $x$ calibrated by
$\widehat b_p$.

Suppose the assertion fails. After passing to a subsequence there are
$0<\eta<\frac{1}{2}$ and $q_i\in\partial B_{R_i}(p)$ such that
$\widehat b_p(q_i)\le(1-2\eta)R_i$.
The functions $h_i=R_i-d(q_i,\cdot)$ vanish at $p$ and have Lipschitz
constant one. Pass to a subsequence converging uniformly on
$\overline B_1(p)$. For each $i$ choose $j>i$ so large that
$$
         T=R_j\ge10R_i,\qquad h_j(q_i)\le(1-\eta)R_i .
$$
Indeed $h_j(q_i)\le R_j-d(q_i,\partial B_{R_j}(p))$, whose right
hand side decreases to $\widehat b_p(q_i)$ for fixed $i$. Since the
subsequence converges on $\overline B_1(p)$, we also have
$\|h_j-h_i\|_{L^\infty(B_1(p))}\to0$ for every such choice of $j=j(i)$.
Write $R=R_i$, $h=h_i$, $b=h_j$, $s=b+h$ and $t=b-h$.
Almost everywhere we have
\begin{equation}\label{thinband:orth}
 \langle\nabla s,\nabla t\rangle=0,\qquad
                 |ds|^2+|dt|^2=4 .
\end{equation}

Fix $0<\delta<1$. Since $s\le R+b(q_i)\le(2-\eta)R$, the set
$D=\{s\ge-4,\ |t|\le2\delta\}$ satisfies
$$
       -3\le h\le (1-\frac{\eta}{2})R+1 .
$$
Thus for large $i$ it lies in $B_{3R}(p)$ at distance at least
$\frac{\eta R}{3}$ from $q_i$. On
$U=B_{4R}(p)\cap\{d(q_i,\cdot)>\frac{\eta R}{4}\}$, Laplacian comparison
gives
$$
                  \Delta h,\ \Delta b\ge-\frac{C_1}{R}
$$
as measures, with $C_1$ depending only on $n,\eta$.
Indeed in polar coordinates from the respective centers the density
$J$ has $J'\le\frac{n-1}{r}J$ up to the cut time. Integrating the
radial derivative of a nonnegative test against $J$ gives a
nonnegative endpoint term there. Compactly supported Lipschitz tests
are allowed by local smoothing, with uniform convergence and bounded
gradients converging almost everywhere.

Take a Lipschitz cutoff $0\le\psi\le1$ equal to one on $D$,
supported compactly in $U$ with $|d\psi|\le\frac{C}{R}$, using the
two distance bounds. In what follows $C$ is independent of $\delta,i$.
For either Laplacian its total variation is at most the measure itself
plus $\frac{2C_1}{R}\,dV_g$. By Bishop--Gromov,
$V(4R)\le4^nV(R)\le CR^2$ at the chosen radius $R=R_i$. Thus
$$
 \int\psi\,d|\Delta t|
 \le2\int |d\psi|\,dV_g+\frac{4C_1}{R}V(4R)\le CR .
$$
Choose a smooth bounded nondecreasing $L$ with $L'=1$ on $[-2,2]$.
Testing $\Delta t$ with $\psi\delta L(\frac{t}{\delta})$ gives
$$
 \int_D |dt|^2\,dV_g\le
 \delta\|L\|_\infty\left(\int\psi\,d|\Delta t|+
                  2\int |d\psi|\,dV_g\right)\le C\delta R .
$$
The same two tests with a fixed cutoff in $B_2(p)$ equal to one on
$B_1(p)$ give $\int_{B_1(p)} |dt|^2\,dV_g\le C\delta$, since
$|t|\le\delta$ there for large $i$.

Take $0\le\chi\le1$ smooth, supported in $(-2,2)$ and one on $[-1,1]$.
Take $0\le\beta\le1$ smooth nondecreasing, zero below $-4$ with
$\beta'\ge c_0>0$ on $[-2,2]$. Test $\Delta s\ge-\frac{2C_1}{R}$
with $\chi(\frac{t}{\delta})\beta(s)e^{\frac{C_1s}{R}}$, supported in $D$.
By \eqref{thinband:orth} the derivative of $\chi$ contributes zero.
We obtain
$$
 \int \chi e^{\frac{C_1s}{R}}\beta'|ds|^2\,dV_g
 \le\frac{C_1}{R}\int\chi e^{\frac{C_1s}{R}}\beta(2-|ds|^2)\,dV_g
 \le\frac{C_1 e^{2C_1}}{R}\int_D |dt|^2\,dV_g\le C\delta .
$$
On $B_1(p)$ we have $|s|\le2$ and eventually $\chi=1$.
Thus $\int_{B_1(p)}|ds|^2\,dV_g\le C\delta$. Adding the estimate
for $t$ gives $4V(1)\le C\delta$, impossible as $\delta\downarrow0$.
\end{proof}

\subsection{The four-dimensional contradiction hypothesis}

We turn to Theorem~\ref{intro:main}. The obstruction excluded by
fast volume growth in Section~\ref{sec:group} will now force a
quadratic upper bound.

We will refer to the following assumptions together as the
\emph{contradiction hypothesis}. The manifold $M$ is a complete
contractible four-manifold with $K_2\ge0$, and $M$ is not
diffeomorphic to $\R^4$. It is noncompact by top homology with
$\Z/2\Z$ coefficients.

We use integral
homology unless coefficients are displayed. The manifold is orientable and has
one end, by $H^1_c(M)=H_3(M)=0$ and the exact sequence for cohomology at
infinity. For a unit vector $v$, write $\mathcal R_v w=R(w,v)v$.
Each of the three eigenvalues of $\mathcal R_v$ on $v^\perp$ is bounded in
absolute value by $\Ric(v,v)$. Indeed, every pair has nonnegative sum.
In particular $\Ric\ge0$.

\subsection{The compact obstruction}

A ball chart is an open subset diffeomorphic to an open ball.
We record how the smooth obstruction in dimension four gives the
volume bound needed below.

\begin{lemma}\label{pre:graph}
Some compact subset of $M$ lies in no ball chart. There is a
compact subset which lies in the interior of no $1$-handlebody.
\end{lemma}

\begin{proof}
By Proposition~\ref{prop:tubes}, since $\pi_1(M)=1$, there is a
compact subset contained in the interior of no $1$-handlebody.
The same subset lies in no ball chart, since in such a chart it
would lie in the interior of a parametrized closed ball.
\end{proof}

\begin{lemma}\label{weak:balls}
Let $W$ be a connected smooth $n$-manifold, $n\ge2$. Two ordered
finite families of the same size, each consisting of disjoint
parametrized closed $n$-balls in its interior, are related by a compactly supported ambient
isotopy there if the centers can be joined in pairs by paths along
which the parametrizations induce the same orientation.
\end{lemma}

\begin{proof}
Use relative general position to keep the center paths distinct at
equal times, since the time parameter has dimension one and
coincidences have codimension $n$. Transport frames along the paths
and adjust them to the prescribed final frames within the given
orientation classes. Shrink both families in their parametrizations.
In charts about their centers, linearize the small embeddings by the
point case of \eqref{eq:linear}. After rescaling the source they
are $C^1$ close to their linear parts. The path of frames realizes
an isotopy between the linear models by using exponential charts
of uniformly small radius along the paths. The radii can be chosen
simultaneously since the centers stay apart at equal times. Undo
the linearization and shrinking of the target family. All operations
can include slightly larger collars. Isotopy extension gives the
assertion.
\end{proof}

\begin{lemma}\label{pre:max}
Consider finitely many smooth functions on possibly different open sets.
On a compact region covered by these sets suppose that each function
near its domain boundary lies below another by a fixed positive margin.
There is a smooth approximation from above to their maximum with
arbitrarily small uniform error. Its gradient is a convex combination
of the gradients of the entries and its Hessian dominates the same
combination of their Hessians. More precisely, for entries $a_j$
and sufficiently small individual tolerances $r_j>0$, the smoothed
function $L$ and weights $p_j$ can be chosen with
\begin{gather}
 \max_j a_j\le L<\max_j(a_j+r_j),\qquad
 p_j=0\ \text{if }a_j+r_j\le L,\notag\\
 dL=\sum_j p_j\,da_j,\qquad
 \Hess L\ge\sum_j p_j\left(\Hess a_j+
     \frac{1}{r_j}(da_j-dL)^{\otimes 2}\right).\label{flow:cov}
\end{gather}
\end{lemma}

\begin{proof}
Put $\psi(z)=\exp(4-\frac{4}{1+z})$ for $z>-1$, extended by zero.
Define $L$ implicitly by
$$
        \sum_j\psi(z_j)=1,\qquad z_j=\frac{a_j-L}{r_j}.
$$
Since $\psi(0)=1$ and $\psi$ increases strictly above $-1$, there
is a unique solution in the stated range. Entries below the cutoff
give zero, so the definitions agree across chart boundaries. Set
$D=\sum_j\frac{\psi'(z_j)}{r_j}>0$.
Implicit differentiation gives $p_j=\frac{\psi'(z_j)}{r_j D}$ and
$$
 \Hess L=\sum_j p_j\Hess a_j+
       \frac{1}{D}\sum_j\frac{\psi''(z_j)}{r_j^2}(da_j-dL)^{\otimes 2}.
$$
All $z_j\le0$ and $\psi''\ge\psi'$ there. This proves the estimate.
\end{proof}

\subsection{Analytic conventions}

Fix $o\in M$. We use open metric balls $B_r(x)$, open metric
neighborhoods $N_r(E)$ and $d_E=\dist(\,\cdot\,,E)$, writing $d_x$ for
$d_{\{x\}}$. Define
$$
 V(R)=|B_R(o)|,\qquad \Theta(R)=\frac{V(R)}{R^2},\qquad
 m_R=\frac{dV_g}{V(R)}.
$$
A length unit $R$ means the metric $R^{-2}g$. A blow-down is a pointed
measured Gromov--Hausdorff limit, abbreviated pmGH limit, at $o$ in units
$R_i\to\infty$ with measures $m_{R_i}$. Elsewhere the measure $m$ is
usually a positive constant multiple of volume, normalized on a specified
ball. We write $\fint$ for averages and use $\Delta=\diver\nabla$,
$P_t=e^{t\Delta}$, with kernel $p_t$ relative to $m$.
We assume full support. For the Riemannian curvature-dimension
condition $\RCD(K,N)$ we use the reduced formulation. The two
formulations agree at $K=0$ and, for $1<N<\infty$, also for
locally finite measures at general $K$ by \cite[Corollary~1.2]{Li}.

By Theorem~\ref{thm:comparison} and Lemma~\ref{pre:graph}, there
exists $\rho_0$ such that
\begin{equation}\label{ga:growth}
 \Theta(R)\le C\Theta(\rho)\qquad (R\ge\rho\ge\rho_0).
\end{equation}

In particular $V(R)=O(R^2)$. We will also use the following
facts about convergence.

\begin{lemma}\label{pre:analysis}
For pmGH convergence with a common finite dimensional Ricci lower bound
in the $\RCD$ sense and locally nondegenerate measure normalization, the
following hold.
\begin{enumerate}[label=\textup{(\roman*)}]
\item The limit has the same bound. Almost everywhere there is a unique
Euclidean tangent with a fixed dimension $k$, called the essential
dimension, and
$\theta_k(x)=\lim_{r\downarrow0}\frac{m(B_r(x))}{\omega_k r^k}$
is finite and positive. Here $\omega_k$ denotes unit Euclidean ball volume.
\item Positive-time kernels converge locally uniformly, also with moving
centers and times. With lower bound zero, for each $0<\epsilon<1$ one has
\begin{align*}
 \frac{c_\epsilon\exp(-\frac{d^2(x,y)}{(4-\epsilon)t})}{m(B_{\sqrt t}(x))}
 &\le p_t(x,y),\\
 p_t(x,y)+\sqrt t|\nabla_x p_t(x,y)|
 &\le\frac{C_\epsilon\exp(-\frac{d^2(x,y)}{(4+\epsilon)t})}
              {m(B_{\sqrt t}(x))}.
\end{align*}
The gradient estimate holds almost everywhere, and pointwise in
smooth regions. For a fixed negative lower bound the estimates on
bounded time intervals hold with constants depending also on the
lower bound and the interval.
\item Strong $L^2$ convergence of data gives strong $L^2$ convergence
of the resolvents $(1-\Delta)^{-1}$ and of their Laplacians.
Local $H^{1,2}$ bounds, local $L^2$ bounds on the Laplacians and
local strong $L^2$ convergence of functions give strong $H^{1,2}$
convergence on smaller balls. Inner products of two such gradients
converge strongly in $L^1$ there.
\item On smooth unweighted regions with $\Ric\ge0$ converging to balls
in a metric measure product with an $\R^j$ factor, the Euclidean
coordinates can be approximated on smaller balls by harmonic functions
$u_i$ with locally uniform convergence, bounded gradients and
$$
 \fint \big(|G_i-I|+|\Hess u_i|^2\big)\,dm_i\to0,\qquad
 (G_i)_{ab}=\langle\nabla u_i^a,\nabla u_i^b\rangle .
$$
The averages here are on fixed interior balls. The measure on each
smooth region can be a constant multiple of volume.
\end{enumerate}
\end{lemma}

\begin{proof}
For stability, including convergence of the parameters, see
\cite[Theorem~1.113]{Semola}. For rectifiability, density and the
constancy of dimension see \cite[Theorems~3.7 and~4.1]{AHT} and
\cite[Theorem~0.1]{BS}. The point case uses $k=0$.
The kernel assertions follow from \cite[(3.2), (3.3) and Theorem~3.3]{AHT},
by scaling to time one for the bounds. Local uniform convergence follows
from convergence along all converging sequences.

For clarity, on noncompact spaces apply Mosco convergence of the Cheeger
energies \cite[Theorem~6.8]{GMS}, which applies since pmGH convergence
gives pointed measured convergence in the sense of that theorem.
For $b_i\to b$ strongly in $L^2$, the resolvent $q_i$ minimizes
$$
 \mathrm{Ch}_i(v)+\frac{1}{2}\|v\|_2^2-\langle b_i,v\rangle .
$$
Comparison with zero bounds both positive terms. At any weak limit the
linear term converges, and the weak lower bound and a strong recovery
sequence for the limit minimizer give equality of the limiting minima
and identify the weak limit. The two lower semicontinuous terms must
therefore converge separately. This gives strong convergence, also for
$\Delta_iq_i=q_i-b_i$. If in addition $\sup_i\|b_i\|_\infty<\infty$, we obtain a
uniform Lipschitz bound for $q_i$ by
integrating the heat gradient estimate in the resolvent formula (use
the semigroup property after time one). Thus in this case the convergence
is also locally uniform. For the local statements use
\cite[Corollary~4.3 and Theorems~4.4 and~4.6]{AH} and polarization.

For (iv) use \cite[Corollary~4.12]{AH} on a larger ball. Local mean value
and interior harmonic gradient bounds give uniform bounds on smaller balls.
Alternatively, truncate the approximants beyond the range of the limit
coordinate, which preserves strong energy convergence by lower
semicontinuity. Take harmonic replacements on an intermediate radius
where the two zero boundary Sobolev spaces agree, as allowed by the
same corollary. The maximum principle gives the value bounds, and
Bochner applied locally to a cutoff times $|\nabla u_i^a|^2$ plus a large
multiple of $|u_i^a|^2$ gives the gradient bounds.
Part (iii) gives convergence of the Gram matrices. For a nonnegative
interior cutoff $\zeta$ with bounded Laplacian, Bochner gives
$$
 2\int\zeta |\Hess u_i^a|^2\,dm_i
 \le\int\Delta\zeta\,(|\nabla u_i^a|^2-1)\,dm_i=o(1).
$$
This proves (iv).
\end{proof}

Here and below smooth cutoffs between regions separated by $l$ in a
complete smooth manifold with $\Ric\ge0$ may be taken with gradient
bounded by $\frac{C}{l}$ and Laplacian bounded by $\frac{C}{l^2}$. Indeed smooth a
Lipschitz cutoff by averaging its heat evolution over $[\tau,2\tau]$,
$\tau=c l^2$. The heat flow preserves constants, and Laplacian comparison
gives $P_t d_x^2(x)\le 2nt$ in dimension $n$. Both facts also follow by
Dirichlet exhaustion, comparing with $d_x^2+2nt$ and
$1-\frac{d_x^2+2nt}{R^2}$ on domains containing $B_R(x)$.
The uniform error is $O(\sqrt c)$, the Laplacian is a time difference
quotient and the gradient bound follows from (ii). Compose with a smooth
scalar cutoff. In interior regions of covers use lifts and, for cutoffs
in individual balls, the same argument after the completion below, at
scales on which the rescaled lower bound is uniform. There the moment
bound at small times also follows by integration of the Gaussian upper
bound with the local Bishop--Gromov estimates.

\subsection{Lifting paths and transporting small loops}\label{pre:paths}

\begin{lemma}\label{pre:covers}
Consider a sequence of complete smooth four-manifolds with $\Ric\ge0$.
Take Riemannian covers of open subsets and use the intrinsic
lifted distance upstairs. Downstairs all paths and extensions stay
at distance at least $L$ from the complement of the corresponding
open set, with $L$ bounded away from zero.
For each index take two paths in the same open set with lifts to
the same cover. Suppose the paths converge downstairs to the same
minimizing segment, their lengths converge to its length and the
lifted starting points approach one another. If the segment extends minimally a positive distance backwards
inside the allowed region, the lifted endpoints approach one another.
Here the paths have bounded length and all distances are in the
current units.

In particular suppose a sequence of change-of-base-point paths
converges to such a segment with convergence of lengths. The classes
of loops of vanishing diameter at the initial points can be represented
after transport by loops of vanishing diameter at the final points.
Here classes are taken in the quotient of the fundamental group
defining the normal cover. For the universal cover this gives a
based homotopy after change of base point in the chosen open set.
On balls with
buffer tending to infinity the limiting projection of covers is onto
each closed ball about the image of its center. It preserves any Euclidean
projection downstairs as a Euclidean projection upstairs.
\end{lemma}

\begin{proof}
Use a cutoff $0\le\rho\le1$ equal to one on a slightly enlarged working
region and supported inside the open set, with
$L|d\rho|+L^2|\Delta\rho|\le C$ for a buffer of size $L$.
On a component of $\{\rho>0\}$ and its cover put
$\phi=-\log\rho$, $\hat g=e^{2\phi}g$, $d\hat m=e^{2\phi}dV_g$.
Completeness follows from $\hat g\ge g$ and
$|d\phi|_{\hat g}=|d\rho|_g$, and is preserved under covering.
The potential relative to $dV_{\hat g}$ is $2\phi$. In dimension
$4+\beta$, $\beta>0$, the Bakry--\'Emery tensor is
$$
 \Ric_g-(\Delta_g\phi)g-
 \left(2+\frac{4}{\beta}\right)d\phi\otimes d\phi
 \ \ge -C(1+\beta^{-1})L^{-2}\hat g .
$$
Indeed the Hessian terms cancel and
$\rho^2\Delta\phi=-\rho\Delta\rho+|d\rho|^2$.
Normalize on a unit ball. With fixed buffer use $\beta=1$.
With $L\to\infty$ use $\beta=\frac{1}{L}$ and the stability in
Lemma~\ref{pre:analysis} to obtain an $\RCD(0,4)$ limit.
The latter completion changes neither metric nor volume on any fixed
inner ball, apart from normalization.

In the fixed buffer case, all lifts under comparison are in the
same component over $\{\rho>0\}$ for large indices. Indeed a short
path between the initial lifts projects into $\{\rho=1\}$, as do
the paths we are lifting. Hence the short connecting path has
unchanged length. For the same reason any new connections of length
$o(1)$ in the completed cover are valid in the original cover.

Lift an approximating reverse extension from one of the starting points. Such an extension is obtained by short chords on a
fine subdivision. After taking limits it gives a common initial piece
when traversed toward the given paths. The concatenations are minimizing,
since projection to the original metric gives the full length as a
lower bound. Nonbranching \cite[Theorem~1.3]{Deng} identifies their ends.

For loops, approximate each in its own small ball by a piecewise smooth
loop in the same based class. Subdivide into edges of vanishing length
and insert short common spokes from the base point and their inverses.
Each factor lifts with vanishing displacement, uniformly even if their
number tends to infinity, by taking a violating subsequence otherwise.
Transport the lift and its translate along the given path. The endpoint
comparison makes the new displacements uniformly small. Join to the
translated endpoints by short paths and project these paths in order.
The fixed buffer keeps the short connections in the region where
$\rho=1$.
Each projection is a loop at the same final base point. Their
product represents the transported class and lies in the ball of
radius the largest of the connecting lengths. The number of factors
therefore does not enter the diameter estimate. This works successively on any fixed finite chain with the
required backward extensions.

In the second case lift minimizing segments from arbitrary lifts of
their initial points. Passing to limits proves the closed ball assertion.
A Euclidean component downstairs pulls back to a $1$-Lipschitz function
whose values $\pm T$ can be realized at distance $T$ from a given
point of level zero. Let $T\to\infty$ to obtain a line through that
point on which the function is arclength with sign. Apply
\cite[Theorems~6.8 and~7.4]{Gigli} along this line. The two Lipschitz bounds
from its points at parameters $\pm T$, as $T\to\infty$, identify
the function with the first coordinate in the splitting. The other
components are constant along that coordinate by the joint Lipschitz
bound. For any target in the complementary factor at fixed first
coordinate, a lift realizing the target distance must have that same
first coordinate. Thus the map of the complementary factors is again
onto each closed ball about the image of its center and we can
iterate.
\end{proof}

We often describe regions using coordinates or subsets of a limit.
All such choices are made with a positive margin before taking the
approximating index large. Continuous Euclidean labels are obtained by
interpolating labels of a fine net by a partition of unity. For circle or
manifold targets do this in an embedding followed by a tubular retraction.
Compact sets in an interior region of the limit and fixed short paths
can be placed in the required open components by finite nets and short
connections. Statements uniform over moving centers in a compact
region follow by taking a violating sequence of centers.

\section{A heat entropy at two scales}\label{en:start}

The level sets obtained from \eqref{ga:growth} locate large
domains, but we still have to control the fundamental groups of
their boundaries. For this we need the shape of large annuli.
We start by relating volume ratios to the dimension of a limit.
Until the last subsection of Section~\ref{en:scales} we work on
arbitrary complete open manifolds of dimension $n\ge3$ with
$\Ric\ge0$.
The density correction in the entropy of Ren
\cite[Sections~1 and~3]{Ren} suggests accounting for the local
volume at the pole of a second heat kernel. We place this pole at
time $t-s$ along the long heat evolution. The scalar gradient
estimate over the last time interval then controls the interaction
of the two kernels.

\subsection{Heat kernels and Fisher information}

The smooth estimates hold on any complete connected $n$-manifold without boundary satisfying $\Ric\ge0$.
We allow any positive constant multiple $m$ of its volume.
We take heat kernels relative to $m$.
If the length unit becomes $l$ and $m$ is replaced by $\frac{m}{q}$, the new kernel at time $t$ is $q p_{l^2t}$.
Let $\mathcal M$ denote the centered maximal operator.
The constants $c,C$ in these estimates may change from line to line and are dimensional unless other parameters are indicated.

We use the Gaussian bounds and convergence results of Lemma~\ref{pre:analysis}.
For $0<\epsilon<1$ the heat kernel at time $s$ is bounded above by
$$
 \frac{C_\epsilon}{m(B_{\sqrt s}(x))}
 \exp\left(-\frac{d(x,y)^2}{(4+\epsilon)s}\right).
$$
The corresponding lower bound has $4-\epsilon$ in the denominator of the exponent.
In the upper bound we may take one spatial derivative at a cost $C_\epsilon s^{-\frac{1}{2}}$.
One time derivative costs $C_\epsilon s^{-1}$, by writing $\partial_s p_s$ as the negative integral of the inner product of two half-time gradients in the intermediate variable.
Here and below, changing centers costs at most a polynomial in $\frac{d(x,y)}{\sqrt s}$ by Bishop--Gromov comparison.
In the convolution one starts with a smaller $\epsilon$, uses
$d(x,z)^2+d(z,y)^2\ge \frac{1}{2}d(x,y)^2$ and integrates the remaining Gaussian.
The estimates at all times follow by scaling.

For integrations by parts on the complete manifold we use the smooth
cutoffs of Section~\ref{pre:start}, equal to one on $B_l(z)$, supported
in $B_{3l}(z)$ and with gradient and Laplacian bounded by $\frac{C}{l}$
and $\frac{C}{l^2}$.

Fix a pole $o$ and put
$$
 p=p_t(o,\cdot),\qquad u=-\log p,\qquad
 E(t)=\int p\log p\,dm,\qquad I(t)=\int p|du|^2\,dm .
$$
For a variable pole $x$ write $a_r(x,y)=p_r(x,y)$ and denote
the corresponding entropy and Fisher
information by $e_r(x),i_r(x)$. Thus $E(t)=e_t(o)$ and $I(t)=i_t(o)$.
The Gaussian estimates give
\begin{equation}\label{en:entropy}
 tI(t)\le C,\qquad |E(t)+\log m(B_{\sqrt t}(o))|\le C
\end{equation}
uniformly in the pole. Indeed one may use the exponent coefficients
$\frac{2}{5}$ for the squared gradient and $\frac{1}{3}$ for the
reciprocal kernel. Also
$|\log(p\,m(B_{\sqrt t}(o)))|\le C(1+\frac{d_o^2}{t})$.
Writing $D=\Hess u$, we have
\begin{equation}\label{en:fisher}
 E'=-I,\qquad I'=-2\int p\big(|D|^2+\Ric(\nabla u,\nabla u)\big)\,dm,
 \qquad \int p\Delta u\,dm=I .
\end{equation}
Both functions are locally absolutely continuous at positive times
and the formulas hold almost everywhere. In fact applying
$\partial_t-\Delta$ to $p\log p$ and $p|du|^2$ gives respectively
$-p|du|^2$ and $-2p(|D|^2+\Ric(\nabla u,\nabla u))$.
Integrate first with the preceding cutoffs at radius
$l\to\infty$. The cutoff errors vanish by the preceding bounds on any
compact positive time interval. Fatou's lemma first gives spacetime
integrability of the nonnegative dissipation. Dominated convergence
then gives the identities. Integration by parts gives the last equality.

\subsection{A scalar heat kernel inequality}

Write $\Gamma(f,g)=\langle df,dg\rangle$. For a family $f_x(y)$ keep
$x$ fixed while applying the heat operator in $y$. Put
$$
 Q_s f(x)=d_y(P_s f_x)(y)|_{y=x},\qquad
 R_s(f,g)(x)=P_s\Gamma(f_x,g_x)(x)-\langle Q_s f(x),Q_s g(x)\rangle .
$$
For a single function $f$ we have $Q_s f=dP_s f$. The Bochner formula
and $\Ric\ge0$ give
\begin{equation}\label{en:scalar}
 R_s(f,f)(x)\ge\frac{2s}{n}\big(P_s\Delta f_x(x)\big)^2 .
\end{equation}
We give the interpolation argument in a form that will also be
used in Section~\ref{en:scales}. Let $\nu$ be a point mass or a
compactly supported probability measure with bounded density, and
write $h_r\,dm=P_r^*\nu$. Take $f$ smooth of compact support or
$f=P_\epsilon b$ with $\epsilon>0$ and $b$ bounded of compact support.
Set $v_r=P_{s-r}f$. Then
\begin{equation}\label{en:interp}
 2\int_0^s\!\!\int h_r\big(|\Hess v_r|^2+
             \Ric(\nabla v_r,\nabla v_r)\big)\,dm\,dr
 \le\int \big(P_s|df|^2-|dP_s f|^2\big)\,d\nu .
\end{equation}
In fact, insert a smooth cutoff $\chi_l$ at radius $l$ as above.
By Bochner, the derivative of $\int\chi_l h_r|dv_r|^2\,dm$ equals
the integrand in time on the left with the same cutoff, plus
$$
       -\int (h_r\Delta\chi_l+2\Gamma(h_r,\chi_l))|dv_r|^2\,dm .
$$
The Gaussian bounds give $\int|dh_r|\,dm\le Cr^{-\frac{1}{2}}$ and
$\sup |dv_r|\le C\sup|df|$, the latter by subtracting the pole
value of $f$ under the differentiated heat integral. Hence the
integrated error tends to zero as $l\to\infty$. For fixed cutoff
the endpoints follow by local smooth convergence of $v_r$ and weak
convergence of the heat measures. Now use Fatou to obtain
\eqref{en:interp}. Taking $\nu=\delta_x$ and $f=f_x$ of compact
support gives \eqref{en:scalar} by the trace inequality, Jensen's
inequality and $P_r\Delta P_{s-r}f=P_s\Delta f$.

We also use \eqref{en:scalar} for $u$ and $\ell_x=\log a_s(x,\cdot)$.
For fixed poles and positive times the two functions, their gradients
and their Laplacians grow at most as $C_\epsilon\exp(\epsilon d_o^2)$
for every $\epsilon>0$. Thus the kernel bounds allow us to cut off the
data and pass to the limit in both sides of \eqref{en:scalar}.
Differentiation at the pole and integration by parts give
\begin{equation}\label{en:short}
 Q_s\ell=de_s,\qquad P_s\Delta\ell_x(x)=-i_s(x),\qquad
 P_s\Gamma(f,\ell_x)(x)=-P_s\Delta f(x).
\end{equation}
For the first identity, differentiating $a_s\log a_s$ gives the factor
$1+\log a_s$ and the constant integrates to zero.
In particular $|de_s|^2\le i_s\le \frac{C}{s}$.

\begin{lemma}\label{en:osc}
For $w=e_s$ and every ball $B$,
\begin{equation}\label{en:oscillation}
 \fint_B|w-w_B|^2\,dm\le C,\qquad w_B=\fint_B w\,dm ,
\end{equation}
uniformly in $s$ and the normalization of $m$.
\end{lemma}

\begin{proof}
For $f\in C_c^\infty(M)$, Cauchy--Schwarz for $R_s$ gives
$$
 |\Gamma(P_s f,w)+P_s\Delta f|^2\le i_s R_s(f,f).
$$
By the spectral theorem,
$\int R_s(f,f)\,dm=\|df\|_2^2-\|dP_s f\|_2^2\le 2s\|\Delta f\|_2^2$
and $\|d(f-P_s f)\|_2\le\sqrt s\,\|\Delta f\|_2$. It follows that
\begin{equation}\label{en:dual}
             \|\Gamma(f,w)\|_2\le C\|\Delta f\|_2 .
\end{equation}
Let $B$ have radius $l$ and put $U=8B$. For $f$ supported in $U$,
$|\int w\Delta f\,dm|\le C m(U)^{\frac{1}{2}}\|\Delta f\|_2$
by integration by parts. Representation on the closure of the range of
these Laplacians gives $w=v+H$ on $U$ with $H$ harmonic and
$\|v\|_{L^2(U)}\le C m(U)^{\frac{1}{2}}$.

On a ball $D$ of radius $r$ with $8D\Subset U$, take a cutoff $\chi$
equal to one on $D$, supported in $2D$, with $|d\chi|\le\frac{C}{r}$.
Apply \eqref{en:dual} to $H-H_{4D}$ multiplied by a second cutoff
equal to one on $2D$ and supported in $4D$. The gradient and Laplacian
bounds for this cutoff and Poincar\'e on $4D$ give
$$
 \|\Gamma(H,w)\|_{L^2(2D)}\le \frac{C}{r}\|dH\|_{L^2(8D)} .
$$
Integrate $\chi^2\Gamma(H,w-v)$ and integrate the $v$ term by parts.
Since $\Delta H=0$,
$$
 \int_D |dH|^2\,dm\le
 \frac{C}{r}\left(m(2D)^{\frac{1}{2}}+\|v\|_{L^2(2D)}\right)\|dH\|_{L^2(8D)} .
$$
For $2l\le a<b\le4l$ cover the concentric ball of radius $a$ by such
balls of radius $r=\frac{b-a}{10}$ centered at a maximal $r$-separated set.
Their eightfold enlargements have bounded overlap by doubling. Summing
and applying Cauchy--Schwarz gives, with $L(a)=\int_{B_a}|dH|^2\,dm$,
$$
 L(a)\le\frac{C\sqrt{m(U)L(b)}}{b-a}
 \le\frac{1}{8} L(b)+\frac{C m(U)}{(b-a)^2}.
$$
Iterating along radii $4l-2^{1-j}l$, $j\ge0$, gives
$L(2l)\le\frac{Cm(U)}{l^2}$. Now use Poincar\'e on $B$ and the bound on $v$.
\end{proof}

\subsection{The entropy and its dissipation}

Fix $\lambda>0$, let $s=\lambda\sqrt t$, $\alpha=\frac{s}{t}\le\frac{1}{2}$,
$h=p_{t-s}(o,\cdot)$ and $u_-=-\log h$. Compare gradients at the two
ends of the time interval $[t-s,t]$. Put
$$
 F_x=u+\alpha\ell_x,\qquad
 \bar I=\frac{1}{s}\int_{t-s}^t I(v)\,dv,\qquad
 \mathcal W_\lambda(t)=(t+s)\bar I-E(t)+2\int h e_s\,dm .
$$
The factor $t+s$ compensates for the motion of the lower endpoint.
Define
$$
 \mathscr D_\lambda(t)=\frac{1}{\alpha}\int h
       \left(R_s(F,F)+|Q_sF-du_-|^2\right)dm .
$$

\begin{lemma}\label{en:diss}
For $s\le\frac{t}{2}$ the entropy is locally absolutely continuous
and satisfies almost everywhere
\begin{align}
 \mathcal W_\lambda'(t)&\le -\mathscr D_\lambda(t)
                         +\frac{C}{t}\sqrt{\frac{s}{t}},\label{en:diff}\\
 \left|tI(t)-s\int h i_s\,dm\right|^2
          &\le \frac{nt}{2}\mathscr D_\lambda(t).\label{en:trace}
\end{align}
The constants are independent of $\lambda$.
\end{lemma}

\begin{proof}
Set $A=\int h\Gamma(u_-,e_s)\,dm$, $J=\int h i_s\,dm$ and
$I_-=I(t-s)$. By the semigroup law and \eqref{en:fisher},
$$
 \int h\Gamma(u_-,P_su)\,dm=\int hP_s\Delta u\,dm=I(t).
$$
For the commutation with $P_s$, first use $u_l=\chi_l u$.
The Gaussian bounds give $du_l\to du$ in $L^2(p\,dm)$ and
$\Delta u_l\to\Delta u$ in $L^1(p\,dm)$. On the left use
$\int h|dP_s(u_l-u)|^2\,dm\le\int p|d(u_l-u)|^2\,dm$
by \eqref{en:scalar} and the semigroup law, then Cauchy--Schwarz. When the squares in $\alpha\mathscr D_\lambda$
are expanded the terms in $|Q_s F|^2$ cancel. By \eqref{en:short},
\begin{align*}
 \alpha\mathscr D_\lambda
   &=\big(I(t)-2\alpha I(t)+\alpha^2J\big)
      -2\big(I(t)+\alpha A\big)+I_-\\
   &=I_--I(t)-2\alpha(I(t)+A)+\alpha^2J .
\end{align*}
Also $\int h(x) P_s\Delta F_x(x)\,dm(x)=I(t)-\alpha J$.
Thus \eqref{en:trace} follows from \eqref{en:scalar} and Jensen's
inequality.

As $s'=\frac{\alpha}{2}$ and $\partial_s e_s=-i_s$,
$$
 \frac{d}{dt}\int h e_s\,dm=(1-s')A-s'J .
$$
The time derivative bounds for the kernels and \eqref{en:entropy}
justify differentiation on compact positive time intervals.
Integration by parts in the derivative of $h$ uses the bound for $de_s$.
Differentiating the integral of $I$ at its two endpoints gives
\begin{align*}
 \mathcal W_\lambda'
 &=\frac{\bar I}{2}
 +\left(1+\frac{1}{\alpha}\right)
 \left(I(t)-\left(1-\frac{\alpha}{2}\right)I_-\right)
 +I(t)+(2-\alpha)A-\alpha J\\
 &=-\mathscr D_\lambda+\frac{\bar I-I_-}{2}
                   +\frac{\alpha}{2} I_- -\alpha A .
\end{align*}
Now $\bar I\le I_-\le\frac{2C}{t}$ and
$|A|\le\sqrt{I_-J}\le\frac{C}{\sqrt{ts}}$. This proves \eqref{en:diff}.
\end{proof}
\section{Quadratic growth and flat cones at infinity}\label{en:scales}

We first use the entropy inequality of Lemma~\ref{en:diss} to
prove Theorem~\ref{en:dim}. Under the hypotheses of
Theorem~\ref{en:cones} this gives two-sided quadratic volume bounds.
Varying the shorter heat time then determines the Fisher information
at infinity. Equality in the limiting Bochner estimate will identify
the two directions that carry the Hessian energy.

Until the last subsection, $M^n$ is complete and noncompact, $n\ge3$,
and $\Ric\ge0$. Write $V(R)=|B_R(o)|$ and
$\Theta(R)=\frac{V(R)}{R^2}$. Each blow-down is normalized to give
its unit ball mass one.

\subsection{Small balls near a regular point}

All inverse images in a coordinate patch are taken inside the patch,
with all components included.

\begin{lemma}\label{en:push}
Let $U=(U^1,\ldots,U^k)$ be a smooth map on a relatively compact open region of a smooth $n$-manifold, $1\le k\le n$, with $|dU|\le C$.
Let $Q\subset\R^k$ be a bounded ball or cube such that the inverse image of each compact subset of $Q$ is compact in the region.
Put $m=c_0\,dV$, $G_{\alpha\gamma}=\langle\nabla U^\alpha,\nabla U^\gamma\rangle$, $J^2=\det G$, $J\ge0$.
Then
\begin{align*}
 U_\#(J^2m)|_Q&=F\,dz,\qquad
 F(z)=c_0\int_{U^{-1}(z)}J\,d\mathcal H^{n-k},\\
 |DF|&\le C' U_\#(|\Hess U|m)|_Q .
\end{align*}
Here $C'$ depends only on $n$ and the gradient bound.

For a sequence with $\int_{U^{-1}(Q)}(|\Hess U|+|J^2-1|)\,dm\to0$ and
$m(U^{-1}(Q))\to a|Q|$, the densities $F$ tend to $a$ in $L^1(Q)$.
\end{lemma}

\begin{proof}
The coarea formula gives the density.
The smooth fields
$$
 X_\alpha=\sum_\gamma(\operatorname{adj}G)_{\alpha\gamma}\nabla U^\gamma
 \quad\text{satisfy}\quad
 dU^\gamma(X_\alpha)=J^2\delta_{\alpha\gamma}.
$$
The coefficients are polynomials in the entries of $G$, so
$|\diver X_\alpha|\le C'|\Hess U|$ even at critical points.
For $\psi\in C_c^\infty(Q)$,
$$
 \int_Q\partial_\alpha\psi\,F\,dz
 =\int X_\alpha(\psi\circ U)\,dm
 =-\int\psi(U)\diver X_\alpha\,dm .
$$
This proves the variation bound.
The mean of $F$ tends to $a$, so the $BV$ Poincar\'e inequality gives its $L^1$ convergence.
\end{proof}

Consider smooth balls centered at $x$ with unit ball mass one and with a harmonic $k$-tuple $U$, $U(x)=0$, on $B_{20\sqrt n}(x)$.
Assume a fixed gradient bound and a sufficiently close approximation there to the Euclidean ball with measure $a\,dz$, $a=\omega_k^{-1}$.
We require that $U$ approximates the Euclidean coordinates uniformly and that the averages of $|G-\id|$ and $|\Hess U|^2$ are sufficiently small.
At a $k$-regular point of a limit, the required accuracy holds at
a sufficiently small fixed radius for every sufficiently late space
in the sequence. Indeed, fix the accuracy first. If there were
arbitrarily late failures at every small radius, choose such radii
$\gamma_j\downarrow0$. At each radius choose a failing index so late
that, in units $\gamma_j$ with unit ball mass one, the pointed
measured spaces approximate the rescaled limit to within
$\frac{1}{j}$ in a metric for pmGH convergence. This is possible
since $\gamma_j$ is fixed when we select the index. The diagonal
sequence then converges to the Euclidean tangent. Lemma~\ref{pre:analysis}\textup{(iv)} contradicts
failure on the smaller balls.
Take $Q=(-4,4)^k$ for $k\le n$, using inverse images in $B_{15\sqrt n}(x)$.
The coordinate approximation keeps these inverse images away from the boundary.
Since $\partial Q$ is Lebesgue null, Lemma~\ref{en:push} gives $\|F-a\|_{L^1(Q)}$ arbitrarily small as the approximation improves.

There is a subset of $B_1(x)$ of mass at least $\frac{1}{2}$ on which every center $y$ satisfies
\begin{equation}\label{en:fraction}
 m(B_t(y))\le Ct^k\qquad (0<t\le r_*)
\end{equation}
for fixed $C,r_*>0$.
First remove the points where $\mathcal M(\mathbf{1}_{B_{15\sqrt n}(x)}|1-J^2|)>\frac{1}{2}$.
Also remove the inverse image of the set $E$ where the Euclidean maximal function of $F$, extended by zero, exceeds a large constant $A$.
Then $|E|\le \frac{C}{A}$ and
$$
 m(U^{-1}(E\cap Q))
 \le a|E|+\|F-a\|_{L^1(Q)}+
        \int_{B_{15\sqrt n}(x)}|1-J^2|\,dm .
$$
Choosing $A$ large and the approximation sufficiently close leaves at least half the mass of $B_1(x)$.
On these points, for small fixed $r_*$ and $0<t\le r_*$,
$$
 m(B_t(y))\le 2\int_{B_t(y)}J^2\,dm
 \le2\int_{B_{Ct}(U(y))}F\,dz\le C A t^k .
$$
This proves \eqref{en:fraction}.

\subsection{A lower volume bound along a defining sequence}

\begin{proof}[Proof of Theorem~\ref{en:dim}]
Use unnormalized volume and let $R_i$ be the sequence defining the
blow-down of essential dimension $k$. Fix $R=R_i$, let $0<\lambda\le c_0R$
and use the short time $s=\lambda\sqrt{t}$ in \eqref{en:diff}.
Start the integration at $t_0=(\frac{\lambda}{c_0})^2$, so that
$\frac{s}{t}\le c_0$ up to $t=R^2$. We fix $c_0>0$ below the threshold
in Lemma~\ref{en:diss}. The error integral satisfies
$$
    \int_{t_0}^{R^2}\sqrt{\frac{s}{t}}\frac{dt}{t}
                 \le4\sqrt{c_0}.
$$
At $t=t_0$ the two heat lengths are in fixed ratio. By
\eqref{en:entropy}, doubling and the Gaussian bounds,
$$
 \mathcal W_\lambda(R^2)\le\mathcal W_\lambda(t_0)+C
                     \le -\log V(\lambda)+C .
$$
Indeed $\log m(B_{\sqrt s}(x))$ at that initial time differs from
$\log V(\lambda)$ by at most $C+C\log(1+\frac{d(o,x)}{\sqrt{t_0}})$,
whose mean against the long kernel is bounded.

Choose a fixed small radius $\gamma<1$ about a $k$-regular point
of the limit as in \eqref{en:fraction}, and let $x_i$ be the
approximating centers, with $d(o,x_i)\le L_0 R$. By inclusion
and Bishop--Gromov,
$$
 \left(\frac{\gamma}{1+L_0}\right)^n V(R)
 \le m(B_{\gamma R}(x_i))\le (1+L_0)^n V(R).
$$
Choose $c_0\le\gamma^2 r_*^2$ in the preceding integration.
For $s=\lambda R$ we have $\frac{\sqrt{s}}{\gamma R}\le r_*$
simultaneously for $0<\lambda\le c_0 R$. Returning to unnormalized
volume gives a single set $E\subset B_{LR}(o)$, $L=1+L_0$, with
$$
 m(E)\ge c V(R),\qquad
 m(B_{\sqrt s}(y))\le C V(R)\left(\frac{\sqrt s}{R}\right)^k
 \quad (y\in E).
$$
The constants are independent of $i$ and $\lambda$.

Put $w=e_s$, $B=B_R(o)$ and $B'=B_{LR}(o)$. For a measurable
$A\subset B'$ of positive mass, write $w_A$ for the mean of $w$ on $A$. By
Cauchy--Schwarz and \eqref{en:oscillation},
$$
 |w_A-w_{B'}|\le
 \left(\frac{m(B')}{m(A)}\fint_{B'} |w-w_{B'}|^2\,dm\right)^{\frac{1}{2}} .
$$
Taking $A=E$ and $A=B$ and using doubling gives $|w_E-w_B|\le C$.
The same argument on successive concentric balls gives
$|w_{2^jB}-w_B|\le Cj$. Thus the Gaussian bound and doubling give
$$
 \int p_{R^2-s}(o,y)|w(y)-w_B|\,dm(y)
 \le C\sum_{j\ge0}(1+j)2^{nj}e^{-c4^j}\le C
$$
by integration over $B$ and the successive annuli, since
$R^2-s\ge\frac{R^2}{2}$. On $E$ use
$e_s(y)=-\log m(B_{\sqrt s}(y))+O(1)$ to obtain
$$
 \int p_{R^2-s}(o,y)e_s(y)\,dm(y)\ge
             -\log V(R)+\frac{k}{2}\log\frac{R}{\lambda}-C .
$$
Consequently $\mathcal W_\lambda(R^2)\ge
-\log V(R)+k\log\frac{R}{\lambda}-C$ by
\eqref{en:entropy} and $\bar I\ge0$. Comparing with the upper bound
gives the claim for $r=\lambda$. For $c_0R\le r\le R$ use monotonicity
of $V$.
\end{proof}

Recall that $\mathrm{RV}(s)=\limsup_{r\to\infty}\frac{V(sr)}{V(r)}$ for
$s>1$. The next corollary relates this quantity to the dimension of
a blow-down and the diameters of distance spheres.

\begin{corollary}\label{en:diameter}
In the setting of Theorem~\ref{en:dim},
$$
 k\le\liminf_i\frac{\log V(R_i)}{\log R_i},
 \qquad \mathrm{RV}(s)\ge s^k\quad(s>1).
$$
If $V(R)=o(R^2)$, or if $\mathrm{RV}(s)<s^2$ for some $s>1$, then
either $M$ splits isometrically as $\R\times N$ with $N$ compact,
or $\diam(\partial B_R(o))=o(R)$ in the ambient distance.
\end{corollary}

\begin{proof}
For the first assertion take $r=1$. For the second take
$r=\frac{R_i}{s^j}$ with a fixed positive integer $j$. Letting
$i\to\infty$ and factoring the volume ratio into $j$ terms gives
$$
         cs^{jk}\le\mathrm{RV}(s^j)\le\mathrm{RV}(s)^j.
$$
Take $j$-th roots and let $j\to\infty$.

Under either growth hypothesis Theorem~\ref{en:dim} now
excludes every limit of essential dimension at least two. Every
blow-down contains a ray, so by \cite[Theorem~1.1]{KL} it is a
line or a half-line. We recall the argument of
\cite[Claim~3.16 in the preprint]{Ye} for the position of the base point.
If a limit contains a segment with the base point in its interior,
choose minimizing segments between approximations to its endpoints.
Their distances $d_i$ from $o$ satisfy $d_i=o(R_i)$. If a subsequence
of $d_i$ tends to infinity, rescale by $d_i$. The segments give
a line at distance one from the new base point, impossible in a
one-dimensional limit. Otherwise a subsequence gives a line on
$M$ itself, so $M$ splits by \cite{CGsplit}. The other factor must
be compact, since a ray in it would give an isometric half-plane in
a blow-down. In the absence of such a segment every limit is a
half-line based at its endpoint. Its unit sphere is a single point,
giving the asserted diameter estimate by compactness.
\end{proof}

The product alternative is necessary. On $\R\times N$ with $N$ compact,
$V(R)\sim2R\vol(N)$ and $\mathrm{RV}(s)=s$, whereas the two points
at signed distances $\pm R$ along the line through $o$ realize the
diameter $2R$ of $\partial B_R(o)$.

\subsection{The Fisher information at infinity}

We now work with the original Riemannian volume on the manifold in
Theorem~\ref{en:cones}. Put $R=\sqrt t$, $s=\lambda R$ and
$$
       J_\lambda(t)=\int h(e_s+\log s)\,dm,\qquad h=p_{t-s}(o,\cdot).
$$
By \eqref{en:entropy} and $(t+s)\bar I\le C$ for $s\le\frac{t}{2}$,
\begin{equation}\label{en:two}
 \mathcal W_\lambda(t)
   =\log\Theta(R)-2\log\lambda+2J_\lambda(t)+O(1)
\end{equation}
throughout this range. The bounded error is uniform in $\lambda$.

By Theorem~\ref{en:dim} with $r=1$, the quadratic upper bound
excludes any blow-down of essential dimension greater than two.
Every blow-down contains a ray obtained by passing to a limit of a
ray from $o$, so its essential dimension is positive. Our hypothesis
excludes dimension one. If $\Theta(R_i)\to0$ along some sequence
$R_i\to\infty$, pass to a subsequence defining a blow-down. Its
essential dimension is two, so Theorem~\ref{en:dim} gives
$\Theta(R_i)\ge cV(1)>0$ along this subsequence for all sufficiently
large $i$, a contradiction.

The short entropy estimate on the regular ball in the proof of
Theorem~\ref{en:dim} holds before fixing $\lambda$. For $k=2$ its
lower bound, after adding $\log s$, is
$-\log V(R)+\log\frac{R}{\lambda}+\log(\lambda R)-C
=-\log\Theta(R)-C$. Thus
\begin{equation}\label{en:low}
 \liminf_{R\to\infty,\ \frac{s}{t}\to0}
       \big(J_\lambda(t)+\log\Theta(R)\big)>-\infty.
\end{equation}
Indeed any sequence along which the expression tends to $-\infty$
would have a subsequence defining a blow-down. On that subsequence
the estimate for $k=2$ gives a fixed finite lower bound, since
$\frac{s}{t}=\frac{\lambda}{R}\to0$.

For $\lambda=1$, \eqref{en:diff} bounds $\mathcal W_1$ above at large
times, since the positive error is integrable. Thus $J_1$ is bounded
above as well by \eqref{en:two}.
For each fixed $\lambda>0$ we have obtained
\begin{equation}\label{en:finite}
 \liminf_{t\to\infty}J_\lambda(t)\ge-C,\qquad
 \int_{T_\lambda}^\infty\mathscr D_\lambda(t)\,dt<\infty .
\end{equation}
The first constant is independent of $\lambda$ by \eqref{en:low}
and the upper bound on $\Theta$.
For the second assertion, \eqref{en:two} bounds $\mathcal W_\lambda$
from below for large times, so we may integrate \eqref{en:diff}.

\begin{lemma}\label{en:unit}
Under the hypotheses of Theorem~\ref{en:cones},
$\lim_{t\to\infty} t I(t)=1$.
\end{lemma}

\begin{proof}
Fix $0<a<b<\infty$. By \eqref{en:trace} and \eqref{en:finite},
for each fixed $\lambda$,
$$
 \int_{aT}^{bT}
 \left|tI(t)-s\int h\, i_s\,dm\right|\frac{dt}{t}\longrightarrow0 .
$$
Indeed the integral is at most
$\left(\frac{n}{2}\log\frac{b}{a}\int_{aT}^{bT}\mathscr D_\lambda(t)\,dt\right)^{\frac{1}{2}}$.
At fixed $t$, differentiating both $e_s$ and $h$ gives
$$
 \frac{d}{d\log\lambda}J_\lambda(t)
   =1-s\int h\, i_s\,dm-s\int h\Gamma(-\log h,e_s)\,dm .
$$
The last term is $O(\sqrt{\frac{s}{t}})$ by Cauchy--Schwarz
and \eqref{en:short}. The derivative is uniformly bounded by
\eqref{en:entropy} for $s\le\frac{t}{2}$.
Integrating in $\log\lambda$ and applying dominated convergence on
the fixed interval between $0$ and $\log\lambda$ therefore gives
$$
 \int_{aT}^{bT}(J_\lambda-J_1)\frac{dt}{t}
   =\log\lambda\int_{aT}^{bT}(1-tI(t))\frac{dt}{t}+o(1).
$$
The lower limit of the left hand side is bounded below independently
of $\lambda$, by \eqref{en:finite} and the bound for $J_1$.
For any subsequential limit of the last integral this yields a
lower bound on its product with every real number $\log\lambda$.
The limit must be zero. Thus
$$
       \lim_{T\to\infty}\int_{aT}^{bT} I(t)\,dt=\log\frac{b}{a}.
$$
Since $I$ is nonincreasing by \eqref{en:fisher}, the averages on
$[T,(1+\delta)T]$ and $[(1-\delta)T,T]$ bound $I(T)$ from below
and above. Letting $\delta\downarrow0$ proves the lemma.
\end{proof}

\subsection{Testing the dissipation on functions}

Let $R_i\to\infty$ realize a measured blow-down $(X,o,m_X)$.
Use the metrics $g_i=R_i^{-2}g$ and measures $m_i=\frac{m}{m(B_{R_i}(o))}$.
In these units put
$$
 \tau=\frac{t}{R_i^2},\qquad \sigma=\frac{\sqrt t}{R_i^2}
       =\frac{\sqrt\tau}{R_i},\qquad
 p_i=p^i_\tau(o_i,\cdot),\qquad u_i=-\log p_i,\qquad D_i=\Hess u_i .
$$
We use $[a,b]\subset (0,\infty)$ for an arbitrary fixed time interval.
Lemma~\ref{en:unit} gives $I_i(\tau)=R_i^2 I(R_i^2\tau)\to\frac{1}{\tau}$
uniformly on this interval. By \eqref{en:fisher},
\begin{equation}\label{en:budget}
 \limsup_i\int_a^b\!\!\int p_i |D_i|^2\,dm_i\,d\tau
 \le \frac{1}{2}\left(\frac{1}{a}-\frac{1}{b}\right).
\end{equation}
Set $S_i=D_i-\frac{\id}{2\tau}$. In the current units put
$h_i=p^i_{\tau-\sigma}(o_i,\cdot)$ and
$F_x=u_i+\frac{\sigma}{\tau}\log p^i_\sigma(x,\cdot)$. Then
\begin{equation}\label{en:Ws}
 \int_a^b\frac{1}{\sigma}\int h_i R_\sigma(F,F)\,dm_i\,d\tau\to0 .
\end{equation}
Indeed, with $t=R_i^2\tau$ and $s=\sqrt t$, the ratio
$\frac{s}{t}=\frac{\sigma}{\tau}$ is invariant. Normalizing the measure
adds spatial constants to the logarithms and the squared gradients
gain a factor $R_i^2$. Thus the integral is bounded by
$\frac{1}{a}\int_{aR_i^2}^{bR_i^2}\mathscr D_1(t)\,dt$,
which tends to zero by \eqref{en:finite}.

\begin{lemma}\label{en:tests}
Let $v_i$ be smooth on balls of fixed radius about points at bounded
distance from $o_i$. Suppose that $|dv_i|$ is bounded uniformly and
$\Delta v_i$ is bounded in $L^2(m_i)$ there. Let $\zeta_i$ be uniformly
bounded Lipschitz functions with uniformly bounded Lipschitz constants,
supported on strictly smaller concentric balls with a fixed positive
margin. The functions may depend measurably on $\tau$, with uniform
bounds. Then
\begin{equation}\label{en:localtest}
 \int_a^b\left|\int\zeta_i S_i(\nabla v_i,\nabla v_i)\,dm_i\right|
                  d\tau\longrightarrow0 .
\end{equation}
\end{lemma}

\begin{proof}
Subtract the value of $v_i$ at the center and multiply by a smooth
cutoff equal to one near $\supp\zeta_i$, with bounded gradient and
Laplacian. For arbitrary fixed margins one uses the same heat
construction with the smoothing time small compared with the square
of the margin. This gives compact supports in a fixed bounded region,
preserving the bounds. Suppress $i$ temporarily.

Put $s=\sigma$ and let $g_x(y)=\frac{1}{2}(v(y)-v(x))^2$.
Each $g_x$ is constant outside a compact set. Subtracting this
constant in the $y$ variable leaves $R_s$ unchanged.
We test \eqref{en:Ws} with this family. The gradient bound and
the second moment of the Gaussian give $R_s(g,g)\le Cs$.
On the support of $\zeta$, $h_i$ has a uniform positive lower bound.
Cauchy--Schwarz for $R_s$ and \eqref{en:Ws} therefore give
$$
       \int_a^b\left|\frac{1}{s}\int\zeta R_s(F,g)\,dm_i\right|d\tau\to0 .
$$

We compute the two terms separately. Below the measure is $m_i$.
Write $u=u_i$ and $W=\Gamma(u,v)$. For the term $R_s(u,g)$ we may
multiply $u$ by a cutoff equal to one on a fixed neighborhood of the
supports of $v$ and $\zeta$. This leaves $\Gamma(u,g_x)$ unchanged
and changes $Q_su$ on the support of $\zeta$ by $O(e^{-\frac{c}{s}})$,
by the Gaussian gradient bound and the quadratic growth bound on $u$.
After this localization both $u$ and $v$ have bounded gradients
and bounded $L^2$ Laplacians, uniformly in $i,\tau$. Integrated
Bochner then bounds the $L^2$ norms of both Hessians, hence of
$dW$ and $d|dv|^2$.

We need the estimates
\begin{equation}\label{en:probe}
 B_s(x)=P_s g_x(x),\qquad
 \left\|\frac{B_s}{s}-|dv|^2\right\|_2\le C\sqrt s,\qquad
 \|Q_sg\|_2\le Cs .
\end{equation}
Indeed, for $z\in L^2$ the gradient bound on $v$ gives
$$
 \|P_r(vz)-vP_rz\|_2+\sqrt r\,\|dP_r(vz)-v\,dP_rz\|_2
              \le C\sqrt r\,\|z\|_2 .
$$
Both kernels have absolute integrals bounded by $C\sqrt r$ in each
variable, by the Gaussian estimates. To prove \eqref{en:probe}, use
$$
 \Delta g_x=|dv|^2+(v-v(x))\Delta v
$$
in $P_s g_x=g_x+\int_0^s P_r\Delta g_x\,dr$ and its differential,
evaluating at $x$ afterwards. The undifferentiated term
$P_r|dv|^2$ differs from $|dv|^2$ by $O(\sqrt r)$ in $L^2$, while
$\|dP_r|dv|^2\|_2\le C$ by the spectral theorem.
The same estimates give $P_s\Delta g_x(x)=|dv|^2+O_{L^2}(\sqrt s)$.
As $|Q_s\ell|\le C s^{-\frac{1}{2}}$, \eqref{en:short} yields
$$
       \int\zeta R_s(\ell,g)\,dm_i
       =-\int\zeta |dv|^2\,dm_i+O(\sqrt s).
$$

For the long time term, $Q_s g=dB_s+(P_s v-v)\,dv$ by the chain
rule. Replace $Q_s u$ by $du$ at a cost $O(s^{\frac{3}{2}})$ in the
pairing, using \eqref{en:probe} and
$\|dP_su-du\|_2\le\sqrt s\,\|\Delta u\|_2$. Integration by parts gives
\begin{align*}
 \int\zeta R_s(u,g)\,dm_i
 &=\int\zeta\big(P_s(vW)-vP_sW-W(P_s v-v)\big)\,dm_i\\
 &\quad+\int B_s\diver(\zeta\nabla u)\,dm_i+O(s^{\frac{3}{2}}).
\end{align*}
The parentheses differ from $P_s(vW)-P_s v\,P_s W$ by
$(P_s v-v)(P_sW-W)$, whose $L^1$ norm is $O(s^{\frac{3}{2}})$
since $\|P_s v-v\|_2\le s\|\Delta v\|_2$.
Differentiating $P_r(P_{s-r}v\,P_{s-r}W)$ gives
$$
 P_s(vW)-P_s v\,P_s W
     =2\int_0^s P_r\Gamma(P_{s-r}v,P_{s-r}W)\,dr .
$$
When tested against $\zeta$, the integrand differs from
$\int\zeta\Gamma(v,W)\,dm_i$ by $O(\sqrt s)$. Indeed,
$\|P_r\zeta-\zeta\|_\infty\le C\sqrt r$ and
$\|dP_{s-r}v-dv\|_2\le C\sqrt s$. For the last factor integrate by
parts against $\zeta\nabla v$, whose divergence is bounded in $L^2$,
and use $\|P_{s-r}W-W\|_2\le C\sqrt s$.

Using \eqref{en:probe} again, we obtain
\begin{align*}
 \frac{1}{s}\int\zeta R_s(u,g)\,dm_i
 &=\int\zeta\big(2\Gamma(v,W)-\Gamma(u,|dv|^2)\big)\,dm_i+O(\sqrt s)\\
 &=2\int\zeta\Hess u(\nabla v,\nabla v)\,dm_i+O(\sqrt s).
\end{align*}
Since $F_x=u+\frac{s}{\tau}\ell_x$, combining the two terms proves
\eqref{en:localtest}.
\end{proof}

\subsection{Equality in the Hessian estimate}

Choose a measurable orthogonal projection $\Pi_i(\tau,x)$ of rank
two maximizing $D_i:\Pi_i$ pointwise, where the colon denotes the
metric inner product of tensors. One can use the largest two
eigenvalues and choose bases in each eigenspace by projecting a
local frame and applying Gram--Schmidt in order on a Borel partition.

\begin{lemma}\label{en:planes}
With this choice,
\begin{equation}\label{en:vanish}
 \int_a^b\!\!\int p_i\left|D_i-\frac{\Pi_i}{2\tau}\right|^2\,dm_i\,d\tau
       \longrightarrow0 .
\end{equation}
For every family $v_i$ as in Lemma~\ref{en:tests} and on any smaller
concentric balls $U_i$ with a fixed positive margin,
\begin{equation}\label{en:capture}
 \int_a^b\!\!\int_{U_i}|(\id-\Pi_i)\nabla v_i|^2\,dm_i\,d\tau
       \longrightarrow0 .
\end{equation}
\end{lemma}

\begin{proof}
Fix $\epsilon>0$. On the limit, cover almost all of a large ball by
disjoint balls centered at two-dimensional regular points, with
harmonic coordinate approximations on larger balls in the smooth
sequence. We describe the choices more precisely. First the Gaussian
tail outside the large ball has mass less than $\epsilon$ uniformly
on $[a,b]$. At almost every point of this ball, arbitrarily small
radii give harmonic pairs $v^1_i,v^2_i$ with uniformly bounded
gradients on the doubled balls and arbitrarily small mean squared
error of their Gram matrices from $\id$, for all sufficiently large
$i$. This follows from Lemma~\ref{pre:analysis} and regularity of the
center in the limit. Use Vitali covering for the doubling measure,
retain finitely many balls losing arbitrarily little mass, then
shrink the retained balls slightly so that their closures are
separated. Spheres have zero measure by volume comparison.
Using Lipschitz cutoffs $\chi_{ij}$ between zero and one in these
balls, equal to one on slightly smaller balls, we can therefore arrange
$$
 \int p_i\Big(1-\sum_j\chi_{ij}\Big)\,dm_i\le2\epsilon,\qquad
 \sum_j\int p_i\chi_{ij}\,|G_{ij}-\id|^2\,dm_i\le\epsilon
$$
uniformly in $\tau$ for large $i$. Here $G_{ij}$ is the Gram matrix
of the pair on ball $j$. In choosing its tolerance we use the uniform
upper bound for $p_i$ on the large ball and the volume bound there.

Write $H_{ij}=\sum_{\alpha=1}^2dv_i^\alpha\otimes dv_i^\alpha$
on each ball. Its distance from the set of rank two projections is
$|G_{ij}-\id|$, by the singular value decomposition. Thus
$$
 D_i:\Pi_i\ \ge\ D_i:H_{ij}-|D_i|\,|G_{ij}-\id| .
$$
Test \eqref{en:localtest} on the two functions with
$\zeta_i=\frac{p_i\chi_{ij}}{\tau}$. The hypotheses follow from
harmonicity and the long time kernel estimates. Summing over the
fixed finite collection replaces $D_i:H_{ij}$ under these integrals
by $\frac{\tr G_{ij}}{2\tau}$ up to an error tending to zero.
The Gram matrix errors are at most $C_{a,b}\sqrt\epsilon$ in
the limit by Cauchy--Schwarz and \eqref{en:budget}. For the
uncovered part put $q_i=1-\sum_j\chi_{ij}$ and
$d\mu_i=p_i\,dm_i\,d\tau$ on the time interval $[a,b]$. We
discard only a linear pairing, using
$$
 \left|\int q_i\frac{D_i:\Pi_i}{\tau}\,d\mu_i\right|
 \le \frac{\sqrt{2}}{a}\|D_i\|_{L^2(\mu_i)}
                          \left(\int q_i\,d\mu_i\right)^{\frac{1}{2}} .
$$
This has the same error bound. We obtain
$$
 \liminf_i\int_a^b\!\!\int p_i\frac{D_i:\Pi_i}{\tau}\,dm_i\,d\tau
   \ge \int_a^b\frac{d\tau}{\tau^2}-C_{a,b}\sqrt\epsilon .
$$
Let $\epsilon\downarrow0$. Expanding the square in \eqref{en:vanish}
and using $|\Pi_i|^2=2$ and \eqref{en:budget} gives the first assertion.

Finally in \eqref{en:localtest} take a nonnegative cutoff equal to
one on $U_i$. By \eqref{en:vanish} we may replace $D_i$ by
$\frac{\Pi_i}{2\tau}$ there, since $p_i$ is bounded below on fixed
balls. The remaining quadratic form is
$-\frac{1}{2\tau}|(\id-\Pi_i)\nabla v_i|^2$, proving \eqref{en:capture}.
\end{proof}

\subsection{Identification of the cone}

\begin{proof}[Completion of the proof of Theorem~\ref{en:cones}]
Write $t$ again for the time in rescaled units and $m$ for the limit
measure. By the Gaussian bounds, $p_i$ is bounded below on bounded
balls over every compact positive time interval. Thus
\eqref{en:vanish} in Lemma~\ref{en:planes} gives $\Delta u_i-\frac{1}{t}\to0$ in local spacetime
$L^2$. The functions $u_i$ have locally uniformly bounded gradients
and Laplacians there by the kernel estimates and
$\Delta p_i=\partial_t p_i$. Hence \eqref{en:capture} applies to
$v_i=u_i$. By \eqref{en:vanish}, \eqref{en:capture} and the identity
$$
 \nabla\left(|du_i|^2-\frac{u_i}{t}\right)
 =2\left(\Hess u_i-\frac{\Pi_i(t)}{2t}\right)\nabla u_i
   -\frac{1}{t}\big(\id-\Pi_i(t)\big)\nabla u_i
$$
the left hand side tends to zero in local spacetime $L^2$.
Since
$$
 \partial_t(tu_i)=t\Delta u_i-t\left(|du_i|^2-\frac{u_i}{t}\right),
$$
Poincar\'e's inequality on any fixed ball shows that $\partial_t(tu_i)$ minus its spatial mean tends to zero in the same norm.

The functions $u_i$ converge locally uniformly in space and positive time to $u(t,x)=-\log p_t(o,x)$.
Write $w_i$ for $tu_i$ minus its spatial mean on a fixed ball.
Poincar\'e's inequality in time on $[a,b]$ gives
$$
 \int_a^b\!\!\int_{B_R(o_i)}
 \left|w_i(t,x)-\frac{1}{b-a}\int_a^b w_i(q,x)\,dq\right|^2
 \,dm_i(x)\,dt\longrightarrow0 .
$$
The limiting sphere has measure zero. Passing to the limit using
local uniform convergence, then using continuity and full support,
shows that $tu$ minus its spatial mean is independent of time at
every point.
Taking the difference at $x$ and $o$ and using the Gaussian bounds with $4\pm\epsilon$ as $t\downarrow0$ gives
$$
 t\big(u(t,x)-u(t,o)\big)=\frac{d(o,x)^2}{4}.
$$
Here the common ball mass at the pole cancels and we then let $\epsilon\downarrow0$.

Set
$$
 F_i=\int_1^2 2t\big(u_i(t,\cdot)-u_i(t,o_i)\big)\,dt,
 \qquad F=\frac{d(o,\cdot)^2}{2}.
$$
Then $F_i\to F$ locally uniformly. In local $L^2$ we have
$\Delta F_i\to2$ and $\Hess F_i-\int_1^2\Pi_i(t)\,dt\to0$.
By Lemma~\ref{pre:analysis} the gradients converge strongly
locally. The identification of the limit Laplacian
\cite[Theorem~4.4]{AH} gives $\Delta F=2$ locally.
Also $|dF|^2=2F$ by the distance gradient identity.

We next recover the dimension term in the heat gradient estimate.
On each smooth space write
$$
 \Gamma_2(v,w)=\Hess v:\Hess w+\Ric(\nabla v,\nabla w),
 \qquad \Gamma_2(v)=\Gamma_2(v,v).
$$
The Ricci term for $u_i$ tends to zero in local spacetime $L^1$.
Indeed \eqref{en:vanish} accounts for the entire right hand side of
\eqref{en:budget}, and \eqref{en:fisher} bounds the sum of the two
nonnegative terms by the same quantity in the limit. By convexity,
on every fixed ball
$$
 \Gamma_2(F_i)\le\int_1^2 4t^2\Gamma_2(u_i(t))\,dt
                   =2+o_{L^1}(1).
$$
Take smooth $v_i$ with uniformly bounded gradient and Laplacian on
the ball and smooth $0\le\zeta_i$ with uniformly bounded values and
gradients supported in a smaller ball. The divergence identity for
the Hessian gives
\begin{align*}
 \int\zeta_i\Gamma_2(F_i,v_i)\,dm_i
 &=\int \big(\Delta F_i\,\diver(\zeta_i\nabla v_i)
             -\Hess F_i(\nabla\zeta_i,\nabla v_i)\big)\,dm_i\\
 &=\int\zeta_i\Delta v_i\,dm_i+o(1).
\end{align*}
Indeed the constant $2$ in $\Delta F_i$ integrates against a
divergence, whose $L^2$ norm is uniformly bounded. For the second
term, \eqref{en:capture} and Jensen's inequality give
$$
 \int_{\supp\zeta_i}\left|
     \int_1^2 (\Pi_i(t)-\id)\nabla v_i\,dt\right|^2\,dm_i=o(1).
$$
Together with the approximation to $\Hess F_i$ this reduces that
term to $-\int\Gamma(\zeta_i,v_i)\,dm_i+o(1)$.

Fix $T,\epsilon>0$. Let $b,\phi$ be compactly supported Lipschitz
functions on $X$ with $\phi\ge0$ and $\int\phi\,dm=1$. Approximate
them uniformly by $b_i,\phi_i$ with common bounded support, preserving
nonnegativity and normalization of $\phi_i$. One can extend the
functions to a common metric realization, cut off outside a larger
ball and renormalize. Write $f_i=P_\epsilon^i b_i$, $f=P_\epsilon b$.
For $0<s<T$ take
$$
 v_i=P^i_{T-s} f_i,\qquad h_i=P^i_s\phi_i,\qquad \zeta_i=h_i\chi_R ,
$$
where $0\le\chi_R\le1$ is a smooth cutoff at radius $R$ as above.
The required bounds hold for each fixed $s,R$. By Cauchy--Schwarz
for $\Gamma_2$ and $\int\zeta_i\,dm_i\le1$,
$$
 \left|\int\zeta_i\Delta v_i\,dm_i+o(1)\right|^2
       \le (2+o(1))\int h_i\Gamma_2(v_i)\,dm_i .
$$
Since $T-s+\epsilon\ge\epsilon$, the differentiated kernel bound
gives $\sup_i\|\Delta v_i\|_\infty\le C_\epsilon$ uniformly in $s$.
At each fixed $s$ the Gaussian tail of $h_i$ therefore gives
$\eta_s(R)=\sup_i|\int(1-\chi_R)h_i\Delta v_i\,dm_i|\to0$
as $R\to\infty$. The uncut integral is
$$
 \int\phi_i\Delta P^i_T f_i\,dm_i
 =-\int\Gamma(P^i_{\frac{T}{2}}\phi_i,P^i_{\frac{T}{2}}f_i)\,dm_i
 \longrightarrow \int\phi\Delta P_T f\,dm .
$$
For this convergence use Lemma~\ref{pre:analysis} on fixed balls
and the Gaussian tails outside. The heat evolutions converge locally
uniformly by kernel convergence, and their local Laplacian bounds
follow from the time derivative estimate.

For each fixed $s,R$ it follows that
$$
 \left(\left|\int\phi\Delta P_T f\,dm\right|-\eta_s(R)\right)_+^2
 \le 2\liminf_i\int h_i\Gamma_2(v_i)\,dm_i .
$$
Let $R\to\infty$ before integrating in $s$. This only requires
the local gradient bound for $h_i$ at each fixed $s>0$.
By \eqref{en:interp} with $\nu=\phi_i\,dm_i$,
$$
 2\int_0^T\!\!\int h_i\Gamma_2(v_i)\,dm_i\,ds
 \le\int\phi_i\big(P_T^i|df_i|^2-|dP_T^i f_i|^2\big)\,dm_i .
$$
For the first term on the right use symmetry to write it as
$\int P_T^i\phi_i\,|df_i|^2\,dm_i$. Applying Fatou to the lower
bound in $s$ and using the same gradient convergence at both endpoints gives
$$
 T\left|\int\phi\Delta P_T f\,dm\right|^2
 \le\int\phi\big(P_T|df|^2-|dP_T f|^2\big)\,dm .
$$
At common Lebesgue points of $\Delta P_T f$, $|dP_T f|^2$ and
$P_T|df|^2$, choose $\phi$ by normalizing a Lipschitz cutoff on
a shrinking ball, equal to one on the concentric half-ball.
Doubling and differentiation of averages give
$|dP_T f|^2+T|\Delta P_T f|^2\le P_T|df|^2$ almost everywhere.
The functions $P_\epsilon b$ are dense in $W^{1,2}(X)$ by Lipschitz
density and the spectral theorem. The estimate passes to that space
by $L^1$ convergence of the three terms. This is the Bakry--Ledoux
estimate with dimension two.
The original $\RCD(0,n)$ structure supplies infinitesimal Hilbertianity, full support, the length property and the Sobolev-to-Lipschitz property.
The required Gaussian integrability follows from doubling.
The equivalence theorem of Erbar, Kuwada and Sturm
\cite[Assumption~4.2 and Theorem~7]{EKS} now gives $\RCD(0,2)$.

Finally let $\nu=F_\#m$.
Testing $\Delta F=2$ against $\psi(F)$ for $\psi\in C_c^\infty(0,\infty)$ gives
$$
 \int\big(\psi(v)+v\psi'(v)\big)\,d\nu(v)=0 .
$$
Thus $\nu$ is constant times Lebesgue measure on $(0,\infty)$, since $v\psi(v)$ ranges over all tests there.
There is no atom at zero, by the almost everywhere positive finite two-dimensional density.
The normalization gives $m(B_r(o))=r^2$ at every radius.

Apply the volume cone theorem of De Philippis and Gigli \cite[Theorems~1.1 and~3.38 in the arXiv version]{DPGvolume} with $N=2$ and arbitrarily large outer radius.
The one-dimensional alternatives are excluded by the essential dimension.
The measure preserving isometry on the closed ball of half the outer radius gives a cone there over a compact $\RCD^*(0,1)$ space of diameter at most $\pi$.
All these links are isometric with the same normalized measure.
Indeed at radius one the chordal distance $d$ determines the angular distance $2\arcsin(\frac{d}{2})$, and radial projection of the normalized ball measure determines the angular probability.
After identifying the links, take a common diagonal subsequence
of the isometries and their inverses on compact balls. The limits
are inverse isometries. Testing against continuous functions of
compact support gives preservation of measure.

By \cite[Theorem~1.1 and Corollary~1.2]{KL}, applied also with $1<N<2$, the link is a closed interval or a circle with measure equivalent to length.
We check that its density is constant.
In a short arc let $I$ be an interval centered at $x$ and $y$ a second point.
The image $y+\lambda(I-y)$, $0<\lambda<1$, has mass at least $\lambda$ times that of $I$.
In fact the $\CD(0,N)$ inequality for the normalized restrictions to $I$ and a small interval about $y$ bounds the $N$-th root of the mass of the interpolating interval below by the interpolated $N$-th roots, by H\"older's inequality.
Here all connecting geodesics lie in the arc and the reduced and usual coefficients agree.
Shrink the interval about $y$ to a point and let $N\downarrow1$.
At Lebesgue points $x,x'=y+\lambda(x-y)$ of the density, shrinking $I$ to $x$ gives density at $x'$ at least that at $x$.
For any two nearby interior Lebesgue points we can extend the segment a little at either end and apply this comparison in both directions.
The density is therefore constant almost everywhere.
The diameter bound gives the asserted length bounds, and the cone measure is proportional to area.

A sequence of such links with lengths tending to zero would, by a
diagonal choice of the original rescalings, give a ray as a blow-down.
This proves the lower bound for link lengths. Finally every limit
has $m(B_\lambda(o))=\lambda^2$. By compactness this gives
$\frac{\Theta(\lambda R)}{\Theta(R)}\to1$ along the full family of
radii, as asserted.
\end{proof}

\subsection{Eliminating a circular link}

We return to the four-manifold of Section~\ref{pre:start}.
First suppose no blow-down has essential dimension one. Then
\eqref{ga:growth} gives the remaining growth hypothesis of
Theorem~\ref{en:cones}. A circular link would give a nonzero
first cohomology class at infinity. Excluding it supplies the two
walls used in Section~\ref{co:groups}.

\begin{proposition}\label{end:sector}
Under the contradiction hypothesis of Section~\ref{pre:start},
assume that no blow-down at $o$ has essential dimension one.
For all sufficiently large $R$ one has $c\le\Theta(R)\le C$.
Every pointed measured blow-down at $o$ is a closed flat sector of angle
in $[\theta_0,\pi]$ for some $\theta_0>0$ independent of the limit,
with vertex the base point and measure a constant multiple of area.
\end{proposition}

\begin{proof}
By Theorem~\ref{en:cones} we only have to rule
out circular links. The family of blow-downs is connected, being the
intersection of the nested compact closures of tails of the continuous
rescaling path. The link lengths are bounded away from zero since otherwise
there would be a ray limit. The two types of cones thus form disjoint
closed families, distinguished by the topology of the unit sphere. If one
link is circular, all must be circular.

Write $R_j=2^j$. In units $R_j$ approximate the ball of radius $20$ by
the corresponding ball in one of these circular cones, with errors
$\epsilon_j\to0$. Identify the link at each scale with $\R/\Z$ by
normalized arc length. On $\frac{1}{2}R_j<d_o<4R_j$ the angular label
admits a continuous approximation $f_j$ with error $o(1)$. Indeed the
chord formula and the positive lower bound on link lengths give uniform
angular control on small balls. Average the unit complex labels of a net
of relative mesh $\sqrt{\epsilon_j}+\frac{1}{j}$ by a partition of unity and
normalize.

On $1.2R_j\le d_o\le1.8R_j$ there are isometries $A_j$ of $\R/\Z$
such that $d(f_{j+1},A_j f_j)=o(1)$ uniformly. Otherwise pass to limiting
lengths and take the limit of the joint correspondences, in units $R_j$.
This identifies balls of radius five by a pointed isometry. The isometry
preserves radial segments by uniqueness, and the chord distance $d$ on
the unit sphere recovers the link distance $2\arcsin(\frac{d}{2})$.
Thus the angular labels differ by a rotation or a reflection, a contradiction.
Choose $B_{j_0}=\id$ and set $B_{j+1}=B_j A_j^{-1}$. Then
$B_j f_j$ and $B_{j+1}f_{j+1}$ differ by $o(1)$ on this band,
since $B_j$ is an isometry. Thus no errors accumulate.
Replace $f_j$ by $B_j f_j$.
Interpolate by short arcs on $1.3R_j\le d_o\le1.7R_j$, obtaining a continuous
circle map on a neighborhood of infinity.

At radius $1.1R_j$ lift a fine fixed subdivision of the model circle
point by point and join successive points by minimizing segments,
closing at the initial point. Choose the subdivision so fine that all
segments remain in the uninterpolated band and each angular image stays
within a quarter turn of its initial value. This is possible uniformly by
the two bounds on the link lengths. The successive angular increments
are the short increments. With a fixed number of edges their sum
is within $o(1)$ of one turn up to sign, and is an integer in turns,
so it equals $1$ or $-1$ for large $j$.
The resulting class is therefore nonzero on every smaller neighborhood
of infinity. Yet the exact sequences of $(M,M\setminus K)$, as the compact
set $K$ increases, give
$$
 H^1(M)\longrightarrow\varinjlim_K H^1(M\setminus K)
       \longrightarrow H_c^2(M).
$$
Both outside groups vanish, a contradiction.
\end{proof}

\section{Calibrated rays and equality in the two-plane comparison}\label{ray:start}

We set aside the description of annuli until Section~\ref{co:groups}.
The next task is to build the domains and embed them. We first
determine where the two-plane comparison can lose strictness.
In Sections~\ref{ray:start}--\ref{ob:start} the ambient four-manifold
is complete with $K_2\ge0$. We make no contractibility assumption.

Let $b$ be $1$-Lipschitz and
admit a calibrated ray from every point. For $x\in M$ let $A_x$
be the initial unit vectors of all these rays at $x$, and write
$N_x(a)\subset a^\perp$ for the initial values of the parallel
normal Jacobi fields along $\gamma_a$, the ray with initial vector $a$.
We call a point balanced if some plane belongs to
$$
 \mathscr P_x=\{P\in G_2(T_xM):
      0\in\operatorname{conv}\{a\in A_x:P\subset N_x(a)\}\}.
$$
Denote the set of balanced points by $D$. The graphs of $A$ and
$\mathscr P$ are closed. For the latter use at most five terms in a
convex combination and pass to limits on each bounded time interval.
In particular $D$ is closed.

\subsection{Distance supports}

Fix a compact region, and write $\Pi_P$ for orthogonal projection
onto $P$. For $a\in A_x$ and $l>0$ put
$$
                 q=b(x)+l-d_{\gamma_a(l)} .
$$
This lower support of $b$ is smooth near $x$ since the segment
continues minimizing and is thus unique and nonconjugate.
At contact $\nabla q=a$ and $\Hess q$ annihilates $a$.
For a fixed length, in particular $l=1$, the Taylor remainder
beyond the linear term is uniformly quadratic on compact sets of
contact data by smoothness of distance near these pairs.
On two-planes in $a^\perp$ its trace is at least $-\frac{2}{l}$, by
the index form on parallel fields multiplied by $1-\frac{t}{l}$.
For $l\ge1$, using $(1-t)_+$ instead gives $\Hess q\ge-Cg$ with $C$ depending
only on the curvature on a fixed compact neighborhood.
Projecting a two-plane $P$ onto $a^\perp$ gives squared singular
values $1,1-|\Pi_P a|^2$. Use the smaller one to multiply the
transverse trace estimate and the individual lower bound for
the remainder, completing a plane arbitrarily if necessary. Thus
for $l\ge1$ and a fixed sufficiently large exponent $A$,
\begin{equation}\label{core:pen}
   \tr_P\Hess q\ge-\frac{2}{l}-C|\Pi_P a|^2,\qquad
   \tr_P\Hess e^{Aq}\ge c|\Pi_P a|^2-\frac{C'}{l},\qquad c>0 .
\end{equation}

There is a strict gain in both estimates as $l\to\infty$ and
$(x,a,P)\to(x_*,a_*,P_*)$ if
$P_*\perp a_*$ but $P_*\not\subset N_{x_*}(a_*)$.
Indeed along the ray identify the radial curvature operator by
parallel transport with $R_t$ on $a^\perp$. For orthonormal
$e_1,e_2$ spanning the projected plane use the trial fields
$$
       w(t)e_j+\sigma\chi(t)R_t e_j,\qquad w(t)=1-\frac{t}{l},
$$
where $\chi$ is smooth nonnegative with compact support in $(0,\infty)$.
The lower bound for the transverse trace becomes
$$
 -\frac{2}{l}+\int_0^l w^2 K_2(\dot\gamma_a;e_1,e_2)\,dt
  +2\sigma\int_0^l w\chi\sum_j |R_t e_j|^2\,dt-O_\chi(\sigma^2).
$$
The mixed derivative term vanishes because $w'$ is constant.
Choose $\chi$ on a fixed interval on which the sum for the limiting
plane is positive. The linear gain is uniform for nearby data,
while the quadratic remainder is bounded by smoothness on the same
finite interval. Take $\sigma>0$ small and then $l$ large. This
proves the strict gain, also after projecting back to $P$.
In particular if $\dim N_x(a)\le1$, compactness of the transverse
planes gives strictly positive transverse traces at $x$ for long
supports along this one ray.

If $P\subset N_x(a)$, the radial curvature operator on the
whole ray is positive semidefinite. It vanishes on the translated
$P$ and the remaining transverse eigenvalue is nonnegative by
$K_2\ge0$. Hence $\Hess q\ge-\frac{1}{l}g$ at contact by the linear
trial fields. At $x\in D$ average the supports realizing zero mean
for one $P\in\mathscr P_x$. In compact regions this gives, uniformly
for $y$ near $x$,
\begin{equation}\label{core:flat}
 b(y)\ge b(x)-\frac{d(x,y)^2}{2l}-C_l d(x,y)^3 .
\end{equation}
The preceding compactness of contact data gives the uniform
remainder for fixed $l$. Interchanging the points in
\eqref{core:flat} when both lie in $D$, first
letting their distance decrease to zero and then letting $l$ increase,
we obtain
\begin{equation}\label{core:whitney}
             |b(y)-b(x)|=o(d(x,y)^2)\qquad(x,y\in D)
\end{equation}
locally uniformly.

\begin{lemma}\label{weak:approx}
On any compact region $e^{Ab}$ for sufficiently large fixed $A$
has smooth approximations $f_i$ with
$$
 |f_i-e^{Ab}|\le\epsilon_i,\qquad |df_i|\le C,\qquad
 \tr_P\Hess f_i\ge-\epsilon_i,\qquad\epsilon_i\downarrow0
$$
for all two-planes. They can be chosen so that whenever
$(x_i,P_i)\to(x,P)$, also along subsequences,
\begin{equation}\label{balance:limit}
 |df_i(x_i)|\to0,\quad\limsup_i\tr_{P_i}\Hess f_i(x_i)\le0
                   \quad\Longrightarrow\quad P\in\mathscr P_x .
\end{equation}
If $b$ satisfies the calibrated ray condition in
Theorem~\ref{intro:rank}, there is also a smooth strictly two-convex
function near the compact region.
\end{lemma}

\begin{proof}
Use the supports $e^{Aq}$ with $l\to\infty$. After fixing each length
shrink the charts so that their diameters and the changes in gradients
and Hessians relative to their values at the centers, compared by
parallel transport, tend uniformly to zero. Subtract a small positive
multiple of squared coordinate distance and lift slightly to have
strict excess at the center and strict deficit near the chart boundary,
with both perturbations tending to zero in $C^2$. Choose finite
covers by the excess regions. Apply Lemma~\ref{pre:max} with
radii tending uniformly to zero, small enough to ignore entries
in their boundary collars. The claimed bounds follow from
\eqref{core:pen} and \eqref{flow:cov}.

Under the hypotheses of \eqref{balance:limit}, the weights in
\eqref{flow:cov} give probabilities on the initial directions at
the centers. In smooth local frames any weak limit is supported on
$A_x$ and has mean zero since the individual gradients at the centers
are the corresponding unit vectors multiplied by factors tending
uniformly to $Ae^{Ab(x)}$. By \eqref{core:pen} these limiting
directions are perpendicular to $P$. If a direction in the support
fails the kernel condition, all entries near it have uniformly
positive trace for large $i$ by the strict gain. Their total weight
has positive lower limit, and the remaining negative parts tend
uniformly to zero. This is impossible. The convex hull of a compact
subset in finite dimensions is closed, proving \eqref{balance:limit}.

For the last assertion take at each center just the ray given by
the ray condition. Its long supports have positive transverse traces.
To see strictness also on tilted planes, let $\mu>0$ be the
least transverse trace of $\Hess q$ for the chosen support and
put $\theta=|\Pi_Pa|^2$. The projection argument in
\eqref{core:pen} gives
$$
 \frac{\tr_P\Hess e^{Aq}}{Ae^{Aq}}
 \ge (1-\theta)\mu+(A-C)\theta .
$$
The same $A>C$ works on the compact region, even though $\mu$
and the support length may depend on the center. Preserve strictness
by shrinking each chart before perturbation. A finite smooth maximum
as above is strictly two-convex.
\end{proof}

\subsection{Consequences of the ray condition}

\begin{proof}[Proof of Theorems~\ref{intro:rank} and~\ref{intro:embed}\textup{(i)}]
Fix a base point $p$ and write $V(R)=\vol B_R(p)$. We show that
every compact set $K$ in $M$ lies in the interior of a $1$-handlebody.
Indeed if $\frac{V(R)}{R^2}$ is unbounded at infinity use
Theorem~\ref{thm:comparison}. Otherwise Theorem~\ref{intro:spherical}
gives $\min_{\partial B_R(p)}\widehat b_p>\max_K\widehat b_p$ for a
large ball containing $K$.
Apply Lemma~\ref{weak:approx} on the closed ball twice. The given
$b$ supplies a smooth strictly two-convex function $v$. The spherical
function supplies approximants $f_i$ to its exponential. Thus
$f_i+\sqrt{\epsilon_i}\,v$ is strictly two-convex and still
separates $K$ from the boundary for large $i$. A small Morse
perturbation retains both properties. A regular sublevel between
the two sets is compact in the ball and has handles of index at most
one, since two negative Hessian directions are impossible.

Proposition~\ref{prop:group} now embeds $\pi_1(M)$ in $(\Q,+)$.
The enclosure argument applies afresh to the universal cover, using
its own volume function and, if necessary, its own spherical
Busemann function. Indeed the chosen rays lift to minimizing rays
calibrated by the pullback of $b$, and the dimension of the parallel
Jacobi fields is unchanged by a local isometry.
Proposition~\ref{prop:tubes} gives the standard $\R^4$ upstairs.
The inclusion of any simply connected domain lifts to an embedding
there, since composition with the covering map is the original
embedding. This gives the embedding in $S^4$ as well.
\end{proof}

\section{Propagation of two calibrated directions}\label{pair:start}

Drop the calibrated ray condition but retain $b$ and the sets
$A_x$, $\mathscr P_x$ and $D$ of Section~\ref{ray:start}.
At a balanced point the directions realizing the balance may
lie on a single line. Here we treat the case of two independent
directions. Our argument uses only a maximum principle on a closed
set, so it applies to the possibly singular support that arises in
Section~\ref{ob:start}.

For $m=2,3$ a relatively closed set $Z$ in an open set has the
\emph{$m$-dimensional maximum property}
if every smooth $q$ with a local maximum on $Z$ at $x\in Z$ satisfies
\begin{equation}\label{core:mp}
                     \min_{\dim P=m}\tr_P\Hess q(x)\le0 .
\end{equation}

We mean $m=2$ when the dimension is omitted.

Suppose $\mathcal C\subset D$ is relatively closed and has this property for $m$.
Then $\mathcal C_t=\mathcal C\cap\{b=t\}$ has it for every $t$.
If a test $q$ violates the maximum property on $\mathcal C_t$, make the
maximum strict and retain strict positivity of all $m$-traces on a
small closed ball. Maximize $q-k(b-t)^2$ on $\mathcal C$ in the ball.
The maximizers converge to the original point and are eventually
interior. At each such maximizer $z$, for fixed $k$ the variation of
the penalty on $\mathcal C$ is $o(d_z^2)$ by \eqref{core:whitney}.
Hence $q-\epsilon d_z^2$ has a local maximum there on $\mathcal C$ for every
$\epsilon>0$, a contradiction for small $\epsilon$.

\subsection{A horizontal maximum principle}

For the rest of this section take $\mathcal C\subset D$ closed in
$M$ with the two-dimensional maximum property. Fix $Z=\mathcal C_t$
for the next three results.

\begin{lemma}\label{pair:plane}
Let $\varphi$ be smooth with a local maximum
on $Z$ at $x\in Z$. There is a two-plane $P$ satisfying
$$
           \tr_P\Hess\varphi(x)\le0,\qquad
           P\subset N_x(a)\quad\text{for every }a\in A_x .
$$
In particular $\dim\operatorname{span} A_x\le2$.
\end{lemma}

\begin{proof}
Take a dense sequence in $A_x$, with repetitions if necessary.
For its first $j$ members take distance supports $q_\nu$ at $x$
of length $l_j>j^4+2$. Use the maximum property on
$$
          \varphi+j\sum_{\nu=1}^j(e^{Aq_\nu}-e^{At})
$$
with $A$ fixed as in \eqref{core:pen}. Each added term has a maximum
at $x$ on $Z$. Take a convergent subsequence of the resulting planes.
The sum of the negative parts of the added traces, including the
factor $j$, tends to zero. Thus the limiting plane has nonpositive
trace for $\varphi$. For each fixed direction in the sequence,
\eqref{core:pen} forces orthogonality, and the strict improvement
following it forces membership in the indicated kernel. Continuity
on every finite ray segment gives the same for all directions.
Applying this to a constant function proves the dimension bound.
\end{proof}

Fix $-1<\lambda<1$. In the smooth bundle of ordered pairs of unit
vectors with inner product $\lambda$ consider the closed set
$$
 \mathcal A=\{(x,v_1,v_2):x\in Z,\ v_1,v_2\in A_x\}.
$$
Write $P(v)=(\operatorname{span}\{v_1,v_2\})^\perp$. For functions
on this bundle the horizontal Hessian $H^h$ is evaluated along base
geodesics with both vectors parallel.

\begin{lemma}\label{pair:horizontal}
If $\varphi$ is smooth and has a relative local maximum on $\mathcal A$
at $z=(x,v)$, then
$$
                         \tr_{P(v)} H^h\varphi(z)\le0 .
$$
\end{lemma}

\begin{proof}
Make the maximum strict by subtracting a small fourth power in
coordinates. Take a small closed coordinate neighborhood of $z$. For $s>0$ and a positive integer $k$ maximize
\begin{equation}\label{pair:penalty}
 \varphi(x',v')+k\sum_{j=1}^2
   \frac{e^{A b(\exp_{x'}s v'_j)}-e^{A(t+s)}}{s A e^{At}}
\end{equation}
in this neighborhood with $x'\in Z$, imposing only the bundle
conditions on $v'$. The exponent $A$ is chosen on a slightly larger
compact set as in \eqref{core:pen}. By the Lipschitz bound both quotients in
\eqref{pair:penalty} are nonpositive and vanish at $z$. For $y=\exp_{x'}s v'_j$, test back at $x'$ with
the length-one lower support at $y$ in any calibrated direction $a$.
Writing $\mathcal P$ for parallel transport along the short segment,
we get
\begin{equation}\label{pair:back}
        \frac{b(y)-t}{s}\le\langle a,\mathcal P v'_j\rangle+O(s).
\end{equation}
The error is uniform by compactness. At a maximizer the loss
in each quotient is at most $\frac{\operatorname{osc}\varphi}{k}$.
Since $t-s\le b(y)\le t+s$, the mean value theorem gives
$0\le 1-\frac{b(y)-t}{s}\le\frac{C}{k}$. Thus for every such $a$
at the displaced point,
$$
    |a-\mathcal P v'_j|^2\le C\left(\frac{1}{k}+s\right).
$$
As $s\downarrow0$ and $k\to\infty$ the limit of any convergent
sequence of maximizers belongs to $\mathcal A$ by the closed
graph of the directions. It is necessarily $z$.
In particular, for every sufficiently large fixed $k$, all small
$s$ give interior maxima relative to the base constraint.

At such a maximizer $(x_s,v_s)$, extend the pair by parallel transport
along radial geodesics in normal coordinates centered at $x_s$.
For each $j$ replace $b$ in its quotient by a distance lower support
$q_j$ of length $l>s^{-2}+2$ at $y_{js}=\exp_{x_s}(s v_{js})$.
This gives a smooth function of the base point with a relative
maximum on $Z$ at $x_s$. Choose a two-plane $P_s$ with nonpositive
trace for this function by \eqref{core:mp}.

For each quotient displace along the geodesics of an orthonormal
basis $e_i$ of $P_s$, parallel translating the pair. The velocities
$J_i$ and accelerations $W_i$ after exponentiating the $j$-th vector
satisfy, after parallel translation back,
$$
       J_i=e_i+O(s^2),\qquad
       \sum_i W_i=s S_{P_s}v_{js}+O(s^2),\qquad
       S_P v=\sum_iR(v,e_i)e_i .
$$
Indeed the first radial derivative of $J_i$ at $s=0$ vanishes
by parallel translation. For the acceleration, commuting derivatives
in the variation with base parameter $r$ gives at $s=0$
$
 \nabla_s W_i=\nabla_r\nabla_r v_{js}+R(v_{js},e_i)e_i
                  =R(v_{js},e_i)e_i ,
$
where $R(X,Y)=[\nabla_X,\nabla_Y]-\nabla_{[X,Y]}$.
For the plane
$\widehat P_s$ spanned by the two velocities, the Hessian part of the
numerator has lower bound
$$
  \sum_i\Hess e^{Aq_j}(J_i,J_i)
  \ge (1+O(s^2))\tr_{\widehat P_s}\Hess e^{Aq_j}-O(s^2)
  \ge -O(l^{-1}+s^2).
$$
Use the smaller squared singular value for the trace and the uniform
lower Hessian bound for the other term. The acceleration terms are
$O(s)$ before division. Since the trace for the whole test is
nonpositive, each Hessian part is also bounded above by $O_k(s)$. Indeed,
after multiplication by $\frac{s A e^{At}}{k}$, the horizontal trace
of $\varphi$ costs $O(\frac{s}{k})$, and the other Hessian term
is bounded below by $-Cs^2$. This uses no upper bound for the
individual eigenvalues of the distance Hessians. In particular
the trace on $\widehat P_s$ has nonpositive upper limit, and at
fixed $k$ each Hessian contribution after multiplication by
$\frac{k}{s A e^{At}}$ has nonnegative lower limit.

For fixed $k$ let $s\downarrow0$ along a subsequence on which the
maximizers tend to $z_k$, the planes $P_s$ to $P^k$, and the two
initial directions at the displaced points to $a_j^k$.
By \eqref{core:pen} and its strict improvement,
$P^k\subset N_{x_k}(a_j^k)$ for each $j$, where $x_k$ is the base
point of $z_k$.
Whenever $P\subset N_x(a)$ we have $S_Pa=0$.
The normal projection vanishes since the quadratic form of
$S_P$ on $P^\perp$ is nonnegative and vanishes at $a$.
Rotate $a,e_1$ together, with derivative of $a$ equal to $e_1$.
The first sectional curvature is unchanged and the derivative
of the second is $2\langle S_Pa,e_1\rangle$. It vanishes at the
minimum of $K_2$. Interchanging $e_1,e_2$ proves the assertion.

Thus $S_{P^k}a_j^k=0$. By self-adjointness the limiting contribution
$\langle a_j^k,S_{P^k}v_j^k\rangle$ of each acceleration vanishes
even after division by $s$, where $v_j^k$ is the corresponding
member of the pair at $z_k$. We obtain $\tr_{P^k}H^h\varphi(z_k)\le0$.
Finally \eqref{pair:back} gives $a_j^k\to v_j$ as $k\to\infty$.
Hence $P^k\to P(v)$, proving the assertion. In particular we did
not pass a common kernel condition through the appearance of new
directions at a limit point.
\end{proof}

\begin{corollary}\label{pair:transport}
From a pair in $\mathcal A$, follow a geodesic
initially perpendicular to the pair and parallel translate the pair.
It stays in $\mathcal A$ throughout.
The same holds for a finite succession of such segments.
\end{corollary}

\begin{proof}
In local Euclidean coordinates on the bundle, let an open ball
disjoint from $\mathcal A$ with center $p$ touch it at $z$. Then $z-p$ is orthogonal to the horizontal lift of
$P(v)$ at $z$. Otherwise the test $e^{-k|y-p|^2}$ at $z$ has positive
horizontal trace on that plane for large $k$, since the positive
term of order $k^2$ dominates the terms of order $k$ after division
by the exponential. This contradicts Lemma~\ref{pair:horizontal}.

A smooth path tangent to this smooth rank-two distribution is locally
an integral curve of a time-dependent field $X$ in the distribution,
uniformly Lipschitz in space. Use the coefficients of the velocity
in a local frame as functions of time alone. At a position $y$ of the
path, choose a nearest point $z$ in the closed set, using a smaller
chart for the path so the nearest point is interior. The upper right
derivative of squared distance to the set is at most
$$
         2\langle y-z,X(y)-X(z)\rangle\le C|y-z|^2
$$
by the ball test. Thus the path stays in the set if it starts there.
Apply this along the lifted geodesic, continuing by closedness.
\end{proof}

\subsection{The surfaces with two independent directions}

For $0<\delta\le1$ put
$$
       S_\delta=\{x\in \mathcal C:\exists\,a_1,a_2\in A_x,\
                                         |a_1\wedge a_2|\ge\delta\}.
$$

\begin{proposition}\label{pair:sheet}
Each $S_\delta$ is closed in $M$ and is an embedded totally geodesic
surface without boundary, possibly empty or disconnected. At each of its points the
tangent plane is $(\operatorname{span}A_x)^\perp$. On each component
$b$ is constant and ambient parallel transport along the component
carries the full set of directions at one endpoint onto that at the
other.
\end{proposition}

\begin{proof}
Closedness follows by compactness of the pairs. The indicated plane
$P_x$ is two-dimensional by Lemma~\ref{pair:plane} on $\mathcal C_{b(x)}$.
It varies continuously on $S_\delta$, since the angle bound persists
on taking limits. By Corollary~\ref{pair:transport} applied to this
same level, every geodesic starting in $P_x$ stays in $S_\delta$
at constant height, with its planes $P$ given by parallel transport.
Thus $\exp_x$ maps a small disk of $P_x$ into $S_\delta$.

There is no sequence of other points $y_i$ of $S_\delta$ tending
to $x$ on the normal disk $\exp_x(P_x^\perp)$. Otherwise let their
unit secants tend to $e$ and take a limiting independent pair
$a_1,a_2$ from $y_i$. The length-one supports at $x$ for these
directions and \eqref{core:whitney} give $\langle a_j,e\rangle\le0$.
Testing back from $y_i$ gives the opposite inequalities. This would
give $e\in P_x$. If points of $S_\delta$ outside the original
tangent disk accumulated at $x$, the tangent disks from those
points, of a fixed small radius, would intersect the normal disk
transversely near $x$ by smooth dependence of the exponential and
continuity of $P$. The intersection must be $x$. Reversing each
short geodesic back from $x$ puts those points in the original disk.

This proves the asserted smooth structure and total geodesy.
For any one calibrated direction take a second independent one,
possibly with a smaller angle bound. Corollary~\ref{pair:transport}
preserves the pair along every piecewise geodesic path in the
surface. Approximation and the closed graph give inclusion under
parallel transport along smooth paths, and reversal gives equality.
\end{proof}

\section{Weighted area and smooth embeddings in dimension four}\label{ob:start}

We now produce sets to which the maximum principle of
Section~\ref{pair:start} applies. The same comparison will serve
for a spine of a domain here and for a disk with fixed boundary
in Section~\ref{co:start}. The distinction is important because
in the second application we control only the slices above the
boundary values.

\subsection{Concentration on balanced points}

A finite nonnegative measure $V$ on the bundle of unoriented two-planes
records position $x$ and plane $L$. Under an ambient diffeomorphism
$\Phi$, write $\Phi_\#V$ for the measure obtained by multiplying by
the area Jacobian of $D\Phi|_L$ and mapping $(x,L)$ to
$(\Phi(x),D\Phi(L))$. This operation respects composition.
Examples are the measure of a countably two-rectifiable set of finite
area with its approximate tangent planes, and the area measure of a
smooth parametrized disk counted with multiplicity. For the disk use
its area Jacobian on the parameter domain, so points of rank below
two contribute nothing. In both examples the definition gives the
measure of the deformed object by the area formula.

\begin{lemma}\label{area:balance}
Suppose $b$ as in Section~\ref{ray:start} has compact sublevel sets.
Let $V_0$ be a finite nonnegative measure as above over a compact subset of $M$,
and $E$ a compact set. There exist diffeomorphisms $\Phi_j$ supported
in a common compact set and fixing $E$ pointwise, with
$(\Phi_j)_\#V_0$ converging weakly to a finite measure $V$.
Writing $\mathcal C$ for the projection of its support, for every
$t>\max_E b$ the compact slice $\mathcal C\cap\{b=t\}$ is contained
in $D$ and has the maximum property. If $E=\varnothing$ take $\max_E b=-\infty$.
In this case the whole set $\mathcal C$ has these properties.
\end{lemma}

\begin{proof}
Take a compact set $P$ containing $E$ and the projection of the
support of $V_0$. Choose a relatively compact smooth open neighborhood
$\Omega$ of $P$ with $\min_{\partial\Omega}b>\max_P b$.
Use Lemma~\ref{weak:approx} near $\overline\Omega$ with
$f=e^{Ab}$ and fix $\max_P f<d<\min_{\partial\Omega} f$.
Put $q_i=d-f_i$ and $U_i=\Omega\cap\{q_i>0\}$.
For large $i$ these sets avoid a fixed collar of the boundary
and $q_i$ has a uniform positive lower bound on $P$.

For fixed $i$ minimize $\int q_i^{-4}\,d(\Phi_\#V_0)$ over
diffeomorphisms supported compactly in $U_i$ and fixing $E$.
The identity gives a uniform upper bound. Take a minimizing
sequence and a weak limit $V_i$ of its unweighted measures.
All these measures live over a common compact set and have uniformly
bounded mass since the $q_i$ are uniformly bounded above. By lower
semicontinuity $\int q_i^{-4}\,dV_i\le C$, including zero mass
on the wall $q_i=0$ by extending the weight there by infinity.

Postcompose by the flow of any field compactly supported in
$U_i\setminus E$.
At each fixed time the change of cost passes to the limit by
the area formula, since the change of integrand is continuous
and compactly supported. It is nonnegative in the limit, because each postcomposition is a
competitor for the same infimum. This compares differences of costs
even if the weighted integrals themselves lose mass at the wall.
Differentiating at zero gives, for every smooth field $X$ compactly
supported in $U_i\setminus E$,
$$
 \int\left(q_i^{-4}\diver_L X+4q_i^{-5}df_i(X)\right)dV_i(x,L)=0 ,
$$
where $\diver_L$ denotes the trace of the covariant derivative on $L$.

Put $a=\max_E f$, with value $-\infty$ for $E=\varnothing$.
Fix any $c>a$ and a smooth nondecreasing $0\le\eta\le1$ zero on
a neighborhood of $(-\infty,a]$ and one on a neighborhood of
$[c,\infty)$. For the empty set take $\eta=1$.
Test with $X=\eta(f_i)q_i^2\nabla f_i$, which vanishes near $E$
for large $i$. Multiply also
by a cutoff in $q_i$ vanishing below $r$, one above $2r$ with
derivative bounded by $\frac{C}{r}$. Its differentiated term is
bounded by $Cr\int q_i^{-4}\,dV_i$, since $q_i^2\le4r^2$ on the transition.
All other terms are integrable
for fixed $i$, so let $r\downarrow0$. The term from differentiating $\eta$ is
$q_i^{-2}\eta'(f_i)|\nabla_L f_i|^2\ge0$. Consequently
\begin{align*}
 &\int\eta(f_i)\left[
 q_i^{-2}(\tr_L\Hess f_i+\epsilon_i)+2q_i^{-3}|df_i|^2\right]\,dV_i\\
 &\hspace{12mm}\le\epsilon_i\int q_i^{-2}\,dV_i\le C\epsilon_i .
\end{align*}
Indeed differentiating $q_i^2$ costs only $2q_i^{-3}|\nabla_L f_i|^2$
out of the available $4q_i^{-3}|df_i|^2$.
Next take $X=q_i^4Y$ for a smooth field $Y$ supported compactly
in $\Omega\cap\{f>c\}$, using the same cutoff on $U_i$ and extending by zero.
Its derivative contributes at most $Cr^3\int q_i^{-4}\,dV_i$.
Letting $r\downarrow0$ gives the unweighted identity
$$
 \int\diver_L Y\,dV_i=-4\int q_i^{-1}
              \langle\Pi_{L^\perp}\nabla f_i,Y\rangle\,dV_i .
$$
In fact the derivative of $q_i^4$ cancels the tangential part of
$df_i(Y)$. On $\supp Y$ we have $\eta(f_i)=1$ for large $i$, so
Cauchy--Schwarz bounds the absolute value by
$$
 4\|Y\|_\infty
 \left(\int\eta(f_i)q_i^{-3}|df_i|^2\,dV_i\right)^{\frac{1}{2}}
 \left(\int q_i\,dV_i\right)^{\frac{1}{2}}
 \le C\|Y\|_\infty\sqrt{\epsilon_i}.
$$

Pass to a weak limit $V$ and let $\mathcal C$ be the projection of
its support. This choice of subsequence is independent of $c$. At each $(x,L)$ in the support with $f(x)>c$ choose nearby points
$(x_i,L_i)$ at which the two nonnegative terms in the first estimate
tend to zero. Indeed every fixed open neighborhood has positive
lower limiting mass, so one can shrink the neighborhoods sufficiently
slowly. On these neighborhoods $\eta(f_i)=1$ eventually and
$q_i$ is bounded above. Hence $|df_i(x_i)|\to0$ and
$\tr_{L_i}\Hess f_i(x_i)\to0$. By \eqref{balance:limit} we have
$L\in\mathscr P_x$, in particular $x\in D$.

The identity $\int\diver_L Y\,dV=0$ implies the maximum property
on $\mathcal C$ in this open region. Otherwise make an offending maximum strict by a
small quadratic penalty. For the resulting test function $v$ use
$Y=\chi(v)\nabla v$ with a smooth nonnegative nondecreasing cutoff
active only at high values and positive at the maximum. Cut off in
space where these values are absent on $\mathcal C$. Its divergence
on each plane is nonnegative on the support and strictly positive
near the maximum, a contradiction. Since $c>a$ was arbitrary, the
conclusions hold on $\{f>a\}$. The penalty argument at the start
of Section~\ref{pair:start} gives the maximum property on the
indicated slices. Finally select one diffeomorphism from each
minimizing sequence by diagonalization on the common compact set,
so that the resulting measures converge to $V$.
\end{proof}

\subsection{The embedding theorem}

An obstruction to the covering conclusion below will force
quadratic upper volume growth. We can then apply
Lemma~\ref{area:balance} with $b=\widehat b_p$ and $E=\varnothing$.
The weak limit may lose pieces of vanishing area. Could one of
these pieces carry the obstruction? By moving the cores of dual
handles we will obtain a positive lower bound for the area that
would have to stay away from the limiting support.

\begin{theorem}\label{ob:general}
Let $M^4$ be complete and open with $K_2\ge0$. Suppose $M$ is
not diffeomorphic to the total space of a real plane bundle over a closed surface. Then each connected compact
countably two-rectifiable set of finite area has a connected open
neighborhood admitting a connected cover in which every compact set
has a neighborhood smoothly embeddable in $S^4$.
In particular every compact connected simply connected smooth domain
in $M$ with handles of index at most two embeds smoothly in $S^4$.
\end{theorem}

Call a compact domain \emph{admissible} if each component has a
connected cover on which every compact set has a neighborhood
smoothly embeddable in the standard $S^4$. The cover must work for
all the compact sets. For a manifold with boundary one can
equivalently test only compact sets in its interior. Indeed a lifted
collar allows any compact configuration, including a short extension
across the boundary, to be shifted into the interior by a smooth
embedding. Pull the resulting neighborhood embedding back by this
shift.

A compact set is \emph{good} if it lies in the interior of an
admissible domain, and \emph{bad} otherwise. Having such a cover
on an open set suffices for every compact subset to be good.
Restrict to a smooth compact neighborhood and take one component
over each component. Thus a disjoint finite union of good compact
sets is good, by first shrinking the neighborhoods.

\begin{lemma}\label{ob:tree}
Adding finitely many zero- and one-handles preserves admissibility.
\end{lemma}

\begin{proof}
Use the given covers of the original components and identity covers
of the new zero-handles. For each component of the result start with
one such vertex cover. At each unused lift of a foot attach the
corresponding handle and a fresh copy of the prescribed cover of the
other vertex, even if the two feet are on the same base component.
Continue at all unused lifts. The feet and handles are simply
connected, so the collar charts give a single connected covering
with a tree as incidence graph.

A compact set in this cover meets only finitely many pieces by local
finiteness. Indeed a small lifted chart meets at most the two sides
of a single attaching region, even when the tree has infinite valence.
Take a finite subtree containing them. In each vertex
cover take the compact part in question together with the required
closed feet, slightly enlarged, and short collars. By admissibility
and the collar observation this entire configuration has one
neighborhood embedding, extending across the feet. Every successive
join along the tree connects distinct pieces. In each outward
collar for a foot, with $s$ the collar parameter and $z\in D^3$
the given foot coordinate, use $(s,z)\mapsto(s,\lambda(s)z)$.
Take $\lambda$ positive, equal to one near the attachment and
small and constant near the other end. Thus the attachment
itself is unchanged. Beyond the narrowed ends remove disjoint
small parametrized exterior balls and join the ambient spheres
by necks, using linear reflections in the ball coordinates.
Each join gives a standard $S^4$. Connect the narrowed ends by
a thin product one-handle through the neck. In boundary charts
one straightens the disk parametrizations as in \eqref{eq:linear}
and joins the resulting frames along the core. The orientations
needed for this can be chosen successively along the tree. This embeds a neighborhood of the given compact set.
\end{proof}

\subsection{A spine of dimension at most two}

A compact parameter set of dimension at most $j$ means a compact
subset of a Euclidean space of dimension at most $j$. Its smooth
maps are restrictions from open neighborhoods.

\begin{lemma}\label{return:spine}
A smooth compact domain $B$ with handles of index at most two in a
four-manifold contains a compact set $P\subset\operatorname{int}B$
with the following properties.
\begin{enumerate}[label=\textup{(\roman*)}]
\item An ambient isotopy can carry $B$ into any neighborhood of $P$.
\item The set $P$ is covered by finitely many smooth images of compact
parameter sets of dimension at most two.
\end{enumerate}
\end{lemma}

\begin{proof}
Use the field and graph in the proof of Lemma~\ref{lem:engulf}.
Arrange the handles in order of index, attaching those of each
index simultaneously. For this reordering an attaching sphere of
a later $k$-handle with $k\le j$
can be made disjoint from the belt sphere of an earlier $j$-handle,
since the dimensions in the three-dimensional boundary sum to
$(k-1)+(3-j)\le2$. Shrink the attaching neighborhood and move it
past the handle.

Use the same compression on each two-handle $D^2\times D^2$.
In the radial coordinate of the first disk take the positive half
of the one-handle model. Thus the field near the center is
$(u,-z)$ in disk coordinates and near the attachment it is the
unit outward radial field. Using inward flow time on the preceding
domain identifies the fields for any framing. Round in the two
radial coordinates exactly as for a one-handle, with the field
pointing strictly inward.

Before attaching the two-handles make their attaching circles transverse
to the middle spheres $\{0\}\times S^2$ in the one-handles. Near each
of the finitely many intersections write the attaching arc as
$(x,\theta_j(x))$, where $\theta_j$ takes values in $S^2$.
Extend $Y$ with compact support to the ambient manifold and denote
its flow by $\Psi_t$. Put $P=\bigcap_{t\ge0}\Psi_t(B)$.
An entire backward trajectory in $B$ can change handles only towards
higher index. In its last handle it approaches the axial center in
backward time, so its transverse coordinate must vanish by exponential
expansion there. In a zero-handle it must be the center. It follows
that $P$ consists of the centers, the axes and core disks and their
forward continuations into lower handles. Strict inward pointing
puts $P$ in the interior. The nested compact images give (i).

In a narrow middle band of a one-handle each continued sheet is
parametrized by
$$
               (x,r)\longmapsto(x,r\theta_j(xr)),\qquad 0\le r\le1 .
$$
Indeed the flow from $(xr,\theta_j(xr))$ reaches this point at
time $-\log r$ when $r>0$. The formula extends smoothly to the axis
at $r=0$. At the two ends of the band the resulting compact arcs
flow to small spheres about the adjacent zero-handle centers.
The times are bounded and smooth by transversality. The remaining
compact parts of the attaching circles, away from the middle spheres,
also reach such spheres in bounded time, since every forward orbit
from there enters a zero-handle. Flow to the first section or to the
small sphere is described by finitely many smooth flow boxes.
Inside each small sphere the radial cones over the arriving arcs and
points have smooth parametrizations by an arc parameter and a radius.
Together with the cores these are the required finite charts.
\end{proof}

Consequently the second conclusion of Theorem~\ref{ob:general}
follows from the first, and proves Theorem~\ref{intro:embed}\textup{(ii)}.
The spine of a connected domain is connected
by the nested intersection construction. If the spine is good,
compress the domain into an admissible neighborhood. By simple
connectivity the embedding lifts to the chosen cover, so its compact
image embeds in $S^4$.

\subsection{Compact balanced sets}

\begin{lemma}\label{nc:three}
Every compact connected smooth domain $A$ in a simply connected
smooth three-manifold $W$ without boundary embeds smoothly in $S^3$.
\end{lemma}

\begin{proof}
The ambient manifold is orientable. Induct on the sum of the
squares of the genera of the boundary components. If they are all
spheres, van Kampen applied along these spheres makes $\pi_1(A)$ a
free factor of $\pi_1(W)$, so $A$ is simply connected. Capping the
spheres with balls leaves a closed simply connected three-manifold,
which is spherical by elliptization \cite[Theorem~1.7.3]{AFW}
and hence diffeomorphic to $S^3$. This includes the case of empty boundary.

If a component has positive genus, there is a positive genus component
whose fundamental group fails to inject on at least one side.
Otherwise cutting $W$ along the boundary would give a graph of
groups with injective edge morphisms. The normal forms for amalgamated
products along a maximal tree and then for HNN extensions would inject
a nontrivial surface group into $\pi_1(W)$. On a side with a kernel
take a loop representing a nontrivial element of that kernel and a
null homotopy there. If the side is noncompact first restrict it to
a compact smooth domain containing the homotopy and a collar of the
boundary component. The loop theorem in the smooth category
\cite[Section~1.1 and Theorem~1.3.1]{AFW} gives a properly embedded
compressing disk on that side.

For an exterior disk enlarge $A$ by its thin two-handle. For an
interior disk cut $A$ along it. In both cases one boundary surface
is compressed along an essential curve. A nonseparating compression
decreases the genus by one, and a separating one replaces $g$ by
$g_1,g_2>0$ with $g_1+g_2=g$. Thus the induction quantity decreases.
For the enlargement restrict the embedding given by induction,
using an inward collar of $A$ if necessary when rounding.

After an interior cut we must restore a single $1$-handle. If its feet belong
to the same piece, they must be on the same component of its
boundary. Otherwise the core followed by a joining path through
the interior of the piece is a loop in $W$ meeting one closed
boundary surface transversely once modulo two. This contradicts
simple connectivity. Hence in this case the handle can be drawn
in the exterior collar of that boundary component after embedding.
For feet on different pieces, in each embedding choose a point
just outside the indicated foot as the point at infinity. Place
the two images in disjoint balls, with paths from the feet into
the common exterior, and join them by a tube. In either case
shrink the attaching disks in boundary charts and match the
orientations of the feet. This realizes the original orientable
one-handle and completes the induction.
\end{proof}

\begin{proposition}\label{balance:good}
Under the topological hypothesis of Theorem~\ref{ob:general}, every
compact $\mathcal C\subset D$ having the maximum property is good.
\end{proposition}

\begin{proof}
Let $I$ consist of the points of $\mathcal C$ where $A_x$ spans a two-plane
and zero is in the interior of $\operatorname{conv}A_x$ relative to
that plane. Put $\mathcal C'=\mathcal C\setminus I$. By Proposition~\ref{pair:sheet}
each point of $I$ lies on a whole component $S$ of some $S_\delta$
contained in $I$. Write $b|_S=t$. The component is open and closed
both in $\mathcal C$ and in $\{b=t\}$. Indeed, locally along $S$ the convex
hulls contain normal disks about zero of a fixed positive radius.
At a nearby point $y$ take a nearest point on this local surface and
use the length-one support in a direction maximizing the linear
term. We obtain
$$
                b(y)\ge t+c\,d_S(y)-C_1d_S(y)^2,\qquad c>0 .
$$
This excludes nearby points off $S$ of the same height, and also
points of $\mathcal C$ off $S$ by \eqref{core:whitney}. Thus $I$ is relatively
open in $\mathcal C$ and $\mathcal C'$ is closed.

Each of these surfaces $S$ is compact. The directions cannot fill the
normal circle at one point, since then they would do so everywhere
on $S$. Every normal ray would realize distance from $S$ by calibration.
The normal exponential would be onto by completeness, injective by
continuing minimizing segments past a meeting point to exclude corners,
and nonsingular since there can be no focal point. This would identify $M$ with the total space of the normal plane
bundle of $S$, contrary to hypothesis.

The orthogonal transformations of a normal plane preserving a
nonempty proper closed subset of its unit circle form a finite group.
Indeed an infinite rotation subgroup has dense orbits and there
is at most one more coset. Normal parallel transport agrees with
ambient parallel transport by total geodesy. Its action around loops
is therefore finite by Proposition~\ref{pair:sheet} and depends only
on homotopy classes by continuity along smooth homotopies.
Pass to a connected orientable finite cover of $S$ killing this
action. The lifted normal bundle has a parallel frame. The resulting
cover of a tubular neighborhood embeds in $S^4$, as every orientable
closed surface embeds in $S^3$ with trivial normal line.
Thus each such $S$ is good.

At each point of $\mathcal C'$ there is exactly one antipodal pair in $A_x$.
Indeed $0\in\operatorname{conv}A_x$. If the span has dimension two,
a supporting line through zero must contain the directions of any
positive combination with mean zero. The remaining directions are in
one open half-plane. The antipodal pair therefore defines a continuous
unoriented line $\ell$ on $\mathcal C'$, by the closed graph.

We record a fact about approaching such a point $x$ from outside
its surface when $\dim\operatorname{span}A_x=2$. Write $S$ for the
component given by Proposition~\ref{pair:sheet} through $x$, with
$b|_S=t$. Suppose $y_i\notin S$ tend to $x$ with $y_i\in \mathcal C$. Then every limiting direction from $A_{y_i}$
lies on $\ell_x$. To see this, take local nearest points $x_i$ on
$S$ and let the unit directions from $x_i$ to $y_i$ tend to
$e\in\nu_x S$. By parallel transport along $S$, the length-one
supports at $x_i$ and \eqref{core:whitney} give
$\langle e,a\rangle\le0$ for all $a\in A_x$. Thus $e\perp\ell_x$
and the inequality is strict for every direction off that line.
Testing back from $y_i$ gives $\langle e,a'\rangle\ge0$ for any
limiting direction $a'$, proving the assertion.

Approximate $\ell$ near $\mathcal C'$ by a smooth line field,
using a partition of unity to approximate its orthogonal projections
by symmetric matrices, then taking the simple top eigenline.
On a sufficiently small relative neighborhood $U$ of $\mathcal C'$
in $\mathcal C$, each of the two unit vectors of this field lies within
$\frac{1}{4}$ of some calibrated direction.
Indeed take error less than $\frac{1}{20}$ on $\mathcal C'$.
Along a sequence in $I$ tending to $x\in\mathcal C'$, take
any Hausdorff limit of the direction sets in a local frame. The
preceding observation, or the closed graph property if the span
at $x$ is one-dimensional, places this limit in $\ell_x$. Its
convex hull still contains zero, so it contains both signs. The compact remainder
$\mathcal C\setminus U$ is covered by finitely many of the open and
closed surfaces already treated. Remove these entire surfaces.
It suffices to treat the remaining compact set $K\subset U$.
Here one may stop if $K$ is empty.

Take the orientation double cover of the smooth line on an open
neighborhood of $K$. Cut off the oriented unit field outside a
neighborhood of the compact inverse image $\widehat K$ to obtain a
compactly supported field with flow $\Phi_t$. There is no return
from $\widehat K$ to $\widehat K$ in sufficiently short positive time.
Indeed for $x,y\in K$ close and $a\in A_x$, the length-one lower
support and \eqref{core:whitney} give
$$
              \langle a,\exp_x^{-1}y\rangle\le C d(x,y)^2 .
$$
A short positive trajectory from a lift of $x$ has projected
displacement with component at least half its length along some
$a\in A_x$, uniformly by compactness.

Fix $\delta>0$ so small that there are no such returns up to time
$4\delta$. By compactness the same exclusion for gaps in
$[\delta,4\delta]$ holds on an open neighborhood of $\widehat K$.
Take a smooth nonnegative cutoff $\varphi$ supported there and positive near
$\widehat K$. Near $\widehat K$ form the mean time
$$
 \tau(x)=\frac{\int_{-2\delta}^{2\delta} t\varphi(\Phi_t x)\,dt}
                    {\int_{-2\delta}^{2\delta}\varphi(\Phi_t x)\,dt}.
$$
Use this same formula wherever the denominator is positive.
For $\varphi(x)>0$ we have $|\tau(x)|<\delta$ and
$\tau(\Phi_s x)=\tau(x)-s$ for $|s|<\delta$, since no nonzero
weight enters or leaves the interval. Thus
$x\mapsto(\tau(x),\Phi_{\tau(x)}x)$ embeds $\{\varphi>0\}$ in
$\R\times N$ for the regular part $N$ of the zero level of $\tau$.
Indeed at $s=\tau(x)$ the derivative of $\tau(\Phi_s x)$ is
$-1$, so the indicated zero is regular. The inverse on the image
is $(t,y)\mapsto\Phi_{-t}y$.

Shrink the base neighborhood of $K$ so that its whole inverse
image is in this embedding region, using finiteness of the cover.
For each base component take one connected component upstairs.
Its image is open in $\R\times N$ since the embedding has equal
source and target dimensions. Take one component of the inverse
image of this open set under $\R\times\widetilde N\to\R\times N$,
where $\widetilde N$ is the universal cover of the relevant component
of $N$. This component covers the open set by path lifting.
The composite is a covering of the base. Indeed the intermediate
cover is finite, so one can shrink a base chart to work over every
one of its sheets at once.
Each compact subset projects into the interior of a smooth compact
connected domain of $\widetilde N$, by taking a regular superlevel
of a compactly supported function on a connected compact neighborhood of the projection.
Lemma~\ref{nc:three} embeds that domain in $S^3$.
Use $\R\times S^3\subset S^4$ to conclude.
\end{proof}

\begin{proof}[Proof of Theorem~\ref{ob:general}]
Suppose there is a bad compact countably two-rectifiable set $P$
of finite area. It cannot lie in the interior of a $1$-handlebody
by Lemma~\ref{ob:tree}, starting with zero-handles. Thus
Theorem~\ref{thm:comparison} gives $V(R)=O(R^2)$. By
Theorem~\ref{intro:spherical} we can now use $b=\widehat b_p$ in
Sections~\ref{ray:start} and~\ref{pair:start}.
Apply Lemma~\ref{area:balance} to the measure of $P$ with
$E=\varnothing$. The limiting support projects to a good set
$\mathcal C$ by Proposition~\ref{balance:good}, including the case of
an empty support. Yet the sets $K_j=\Phi_j(P)$ remain bad.
We finish by ruling out the possibility that the obstruction is
carried by pieces of vanishing area away from $\mathcal C$.
Take an admissible $B_0$ containing $\mathcal C$ in its interior and a larger compact
domain $W$ containing $B_0$ and the common compact set of all $K_j$
in its interior. Order the handles
of $W$ relative to $B_0$ by index and let $B_1$ be the result after
the zero- and one-handles, including a collar so that
$B_0\subset\operatorname{int}B_1$. Reverse the remaining cobordism, starting
with a collar of $\partial W$. All its handles have index at most
two. The construction of Lemma~\ref{return:spine} on these handles
gives a closed set $A$ in $W$ away from $B_0$ consisting of the cores
and their forward continuations, including their endpoints on
$\partial W$. On $W\setminus\operatorname{int}B_1$ the field points inward at
$\partial B_1$ and outward at $\partial W$. In the collar of
$\partial W$ use a product field. Only the continuations of
the cores enter $A$ in this collar. The finitely many arriving
arcs and points continue by a product over a bounded interval. Trajectories ending
at zero-handle centers still give the radial cones of the lemma. Thus $A$ is covered by the images of finitely many compact
parameter sets of dimension at most two under smooth maps,
giving a covering number
at most $C b^{-2}$ at radius $b$. Under the opposite flow every
point of the interior outside $A$ reaches the interior of $B_1$,
since a complete backward trajectory in the reversed cobordism
must approach a handle center. Slow the flow to zero in an
inner collar of $B_1$. Entry into $\operatorname{int}B_1$ is
open in the initial point, and points stay there after entry.
A finite subcover therefore gives a common time for a compact
set in the interior missing $A$. Its trajectories stay off
$\partial W$ so the
motion can be extended by cutoff to an ambient isotopy.
Every compact set in the interior missing $A$ is good by finite-time
descent and Lemma~\ref{ob:tree}. Hence every $K_j$ meets every sufficiently
small ambient isotopic image of $A$. Indeed the inverse image of
$K_j$ still lies in the interior of $W$ for uniformly small motions
and remains bad.

Take finitely many compactly supported fields spanning the tangent spaces
near the entire compact set $A$, away from $\mathcal C$. Compose their
flows at independent uniform times in a fixed small interval about zero.
The evaluation maps in the time parameters are uniformly submersive,
so a fixed point has probability at most $Cb^4$ of landing in any given
$b$-ball. Indeed, in finitely many charts covering the product of
$A$ with the closed time box, use four time parameters as image
coordinates with uniformly bounded inverse Jacobian and integrate
in the remaining parameters. The flows are uniformly
Lipschitz. A $b$-net in $A$ thus bounds the probability of the moved
set meeting the ball by $Cb^2$. Covering the part of $K_j$ in a fixed
compact neighborhood of $A$ disjoint from $\mathcal C$ by balls of variable small
radii $b_\alpha$ now gives $1\le C\sum_\alpha b_\alpha^2$, since
the neighborhood can contain all the perturbed sets. This is a
uniform positive lower bound on the area of that part of $K_j$.

Write $H$ for this compact neighborhood and $\pi$ for the plane
bundle projection. By the area formula and weak convergence on the
closed set $\pi^{-1}(H)$,
$$
 0<\limsup_j\mathcal H^2(K_j\cap H)
   =\limsup_j((\Phi_j)_\# V_0)(\pi^{-1}(H))
   \le V(\pi^{-1}(H))=0 ,
$$
a contradiction.
Thus all these sets are good. For a connected set take the
interior of the component of the admissible domain containing it,
with the induced cover. The interior upstairs is connected by the
collar property. This proves the first assertion, and the spine
argument gives the second.
\end{proof}

\begin{example}\label{ex:bundle}
The exception in Theorem~\ref{intro:embed}\textup{(ii)} is
necessary even for a domain with boundary $S^3$. Give $S^3\times\mathbb C$ the product of the
round and flat metrics. Take its quotient by the free isometric
action $\lambda(z,w)=(\lambda z,\lambda^{-1}w)$ of $S^1$.
The function $[z,w]\mapsto\sqrt{1+|w|^2}$ is proper and has
gradient of norm at most one, as seen by lifting to the product.
Hence closed balls are compact. For horizontal lifts $X,Y$ of local orthonormal
fields, O'Neill's formula gives
$$
 K_{\rm quotient}=K_{\rm product}(X,Y)+3|A|^2\ge0,
 \qquad A=\frac{1}{2}[X,Y]^{\rm vert}.
$$
Indeed, horizontal covariant derivatives project to those on
the quotient and $(\nabla_XY)^{\rm vert}=A$ by the Koszul formula.
In $\langle R(X,Y)Y,X\rangle$ the vertical parts of $\nabla_XY$
and $[X,Y]$ contribute $-|A|^2$ and $-2|A|^2$ respectively,
since $[A,Y]$ is vertical.

The map $(z,w)\mapsto(\mathbb C z,wz)$ identifies the quotient with the
tautological line bundle over $\mathbb{CP}^1$. Its unit disk bundle
$B$ retracts onto $S^2$, has boundary $S^3$ via $(\ell,v)\mapsto v$,
and has one zero-handle and one two-handle, obtained by
trivializing over the two hemispheres. The zero section has
self-intersection of absolute value one, since the transition
function has winding number one up to sign. An embedding into
$S^4$ would preserve its normal bundle, whereas $H_2(S^4;\Z)=0$
forces self-intersection zero.
\end{example}

\section{Regular heights and contractible domains}\label{co:start}

Let $M$ be a complete open four-manifold with $K_2\ge0$ and let
$b$ be as in Section~\ref{ray:start}, with compact sublevel sets.
We use Lemma~\ref{area:balance} a second time, now fixing a loop.
For a spine we needed to understand a whole limiting support.
To keep a filling disk in an open sublevel it suffices to find a
single band above the loop which the limiting support misses.

\subsection{Exceptional heights}

Call $t$ exceptional if $D\cap\{b=t\}$ contains a nonempty compact
set with the two-dimensional maximum property of
Section~\ref{pair:start}.

\begin{lemma}\label{height:null}
The set of exceptional heights is closed and has Lebesgue measure zero.
\end{lemma}

\begin{proof}
The maximum property passes to local Hausdorff limits. Indeed, make
a test maximum strict by subtracting a fourth power of coordinate
distance and take nearby maxima on the approximating sets. This
argument also allows smoothly converging metrics. Compactness of
the inverse images of compact intervals now gives closedness.

Let $Z$ be a nonempty compact set with this maximum property.
We first show that $d=d_Z$ satisfies $\Delta d\le\frac{1}{d}$
distributionally off $Z$.
Let $\psi$ touch $d$ from below at $y$, and let a minimizing segment
of length $l$ from $z\in Z$ to $y$ have unit tangent $v$. The fixed
initial point comparison gives $\nabla\psi=v(l)$ and
$\Hess\psi(v,v)\le0$. Vary $z$ by a vector in exponential coordinates
and $y$ by the parallel translate of its component normal to $v$.
For the trial length $L$ use the exponential variation of the parallel
normal component and the linearly decreasing tangential component.
As a function of the initial point, $q=\psi(y')-L$ has maximum zero
on $Z$ locally and gradient $v(0)$. Apply the maximum inequality to
$q+Aq^2$ for arbitrarily large $A$. For each fixed $A$ this
function still has a local maximum at $z$, and its Hessian there
is $\Hess q+2A\,dq\otimes dq$. Thus the squared projection of
$v(0)$ onto the selected plane is $O(A^{-1})$. Passing to a limit
and applying the index form to the parallel variations gives
$$
 \tr_E\Hess\psi+\int_0^l K_2(v;E)\,dt\le0
$$
for one parallel normal two-plane $E$. In the remaining normal
direction use the linear field growing from zero to a unit vector $e$
to get
$$
 \Hess\psi(e,e)\le\frac{1}{l}-\int_0^l\frac{t^2}{l^2}K(v,e)\,dt .
$$
The sum of the two curvature integrands is a convex combination of
$K_2$ and $\Ric(v,v)$. This proves the trace bound. Use the second
order expansion of the locally semiconcave distance with a small
negative quadratic error at almost every point. The singular Hessian
is nonpositive, giving the distributional assertion.

Thus $\diver(d^{-1}\nabla d)\le0$ there. Testing with nonnegative
functions of $d$ compactly supported in $(0,\infty)$ and using
coarea shows that
$\frac{1}{s}\mathcal H^3(\{d=s\})$ has a nonincreasing representative.
Integrating, or changing variables $s=ru$, gives
$$
 \vol\{d<r\}\ge r^2\vol\{d<1\},\qquad 0<r<1,
$$
including the contribution of $Z$ itself. The right side is at
least $cr^2$ uniformly for $Z$ in a fixed compact region, by
taking the unit ball at any point of $Z$.

Restrict the heights to a compact interval. By \eqref{core:whitney},
two balanced points at distance at most $2r$ in this region have
heights differing by at most $\omega(r)r^2$, where $\omega(r)>0$
tends to zero. Choose a maximal family of exceptional heights
separated by more than $\omega(r)r^2$, and one such $Z$ at each
height. The $r$-neighborhoods are disjoint in a fixed compact set.
There are at most $Cr^{-2}$ of them, so the exceptional heights
are covered by intervals of total length at most $2C\omega(r)$.
\end{proof}

\begin{lemma}\label{height:loops}
Each component of $\{b<t\}$ injects on fundamental groups into
$M$, for every $t\in\R$.
\end{lemma}

\begin{proof}
Let $\gamma$ be a smooth loop in this open sublevel bounding a disk
in $M$. Use a smooth parametrized disk by relative approximation.
With $E$ the image of $\gamma$, choose
$\max_E b<c<d<t$ with no exceptional height in $[c,d]$, by
Lemma~\ref{height:null}. Apply Lemma~\ref{area:balance} to the
area measure of the disk with this $E$. For every $s\in[c,d]$,
the projection of the limiting support at height $s$ lies in $D$
and has the two-dimensional maximum property. Thus it is empty.
There are no support points over the closed band $c\le b\le d$.
By weak convergence the deformed disks, all with boundary $\gamma$,
have area tending to zero there.

Fix a closed interval $J$ of positive length inside $(c,d)$.
On the common compact region of the disks choose a single smooth
approximation $h$ of $b$ with uniform error less than the distance
from $J$ to $\{c,d\}$. Thus $h^{-1}(J)$ lies in the band,
$\max_\gamma h<\min J$ and $\{h\le\max J\}\subset\{b<d\}$
on this region.

Write $u_j$ for the deformed maps on the unit disk. Give the disk
the metric $g_j=u_j^*g+\tau_j g_{\rm eucl}$, where $\tau_j>0$ is
chosen separately for each $j$ so that the area over the band
increases from the parametrized area by at most $\frac{1}{j}$.
This is possible by continuity of the area density down to $\tau_j=0$,
including at points of rank loss. Since $u_j$ is $1$-Lipschitz for
this metric, coarea gives
$$
 \int_J \operatorname{length}_{g_j}((h\circ u_j)^{-1}(s))\,ds
 \le \sup|dh|\,\operatorname{area}_{g_j}((h\circ u_j)^{-1}(J))
 \longrightarrow0 .
$$
Choose a regular value in $J$ for each $j$ so that the length of
its level tends to zero. This bounds the total length of the image
curves counted with multiplicity.

Keep the component of the closed lower sublevel in the disk containing
the original boundary. Its other boundary curves form a finite family
of circles. Their images can be capped in small convex balls in
$\{b<t\}$ since the band is compactly contained there. Capping
this planar component gives a disk, hence $\gamma$ is null-homotopic
in the original open sublevel. Smooth loops suffice since every
loop there can be approximated within its homotopy class.
\end{proof}

\subsection{Excluding a three-dimensional obstruction}

For the rest of this section suppose $M$ is contractible and fix $p\in M$.

\begin{lemma}\label{height:three}
No nonempty compact subset of $D$ has the three-dimensional
maximum property.
\end{lemma}

\begin{proof}
Otherwise a nonempty compact slice $Z$ at a single height has
this property by Section~\ref{pair:start}. At $x\in Z$ the
distance supports along calibrated rays of fixed length give
$$
       \langle a,\exp_x^{-1}y\rangle\le C d(x,y)^2
          \quad (a\in A_x,\ y\in Z\text{ near }x)
$$
uniformly by compactness. Take any local Hausdorff blow-up $Z_0$
at $x$ in normal coordinates, passing to a subsequence by local
uniform convergence of distance functions. It contains the origin,
has the Euclidean three-dimensional maximum property and is
contained in all the half-spaces $\langle a,w\rangle\le0$.
Since a positive combination of some of the $a$ vanishes,
$Z_0$ lies in a three-plane $P$.

In fact $Z_0=P$. If $z\in P\setminus Z_0$, test at a nearest
point with
$$
          e^{-k|\Pi_P w-z|^2}+B|\Pi_{P^\perp}w|^2 .
$$
For $r=d(z,Z_0)$ the trace on $P$ is
$(4k^2r^2-6k)e^{-kr^2}>0$ for large $k$. Take $B$ so large
that the normal eigenvalue is largest. This contradicts the
maximum property. It follows from the half-spaces and balance
that $A_x$ consists of exactly the two unit normals to $P$.
Thus every blow-up gives this same plane, and the normal lines
vary continuously by the closed graph property.

For clarity we verify that $Z$ is an embedded $C^1$ hypersurface.
In a small chart centered at $x$ take $P$ horizontal. The
two-sided quadratic estimate at nearby points, transformed to
coordinates with a bounded quadratic error, and continuity of the
normals give a vertical component of any secant at most half its
length. Projection is injective with Lipschitz inverse. The projection
of the part in a small closed ball contains a neighborhood of the
center. Otherwise take a missing point arbitrarily close to the
center and a nearest point of the projection. Its lift is interior
to the ball by the Lipschitz bound. The exterior ball at the nearest
point constrains projected blow-ups to a half-space, whereas the
tangent plane of the lift projects onto the full horizontal space.
This proves the graph assertion. The two-sided estimate bounds the
deviation from the affine graph specified by the normal at each
point by a constant times squared horizontal distance. Hence the
graph is differentiable with continuous derivative.

The normal exponential map on the continuous normal bundle of $Z$
is onto, by nearest points. Both unit normals at every point start
calibrated rays. Since $b$ is constant on $Z$ and $1$-Lipschitz,
each such ray realizes distance to $Z$ for all time. Two different
minimizers to the same endpoint would give a corner on extending
one of them. Thus the normal exponential map is injective and is
proper since the length of the vector is distance to the compact
set $Z$. It is a homeomorphism. Retraction onto $Z$ contradicts
$H_3(M;\mathbb F_2)=0$.
\end{proof}

\subsection{Simultaneous choice of sublevels}

We say that a smooth function is strictly $m$-convex on a set
if its Hessian has positive trace on every $m$-plane there.
Suppose a compact set $K$ contains no nonempty compact subset
with the $m$-dimensional maximum property. Then some global smooth
function is strictly $m$-convex near $K$. Indeed, on the compact
bundle of $m$-planes over $K$, separate the linear space of traces
of smooth functions from the open positive cone if they are disjoint.
Hahn--Banach and the Riesz representation theorem give a nonzero
positive measure annihilating the traces. The projection of its support
has the maximum property. Otherwise make the offending test maximum
strict and retain positivity of all traces on a small ball. Compose
the test with a smooth convex nondecreasing function zero below a
slightly lower value and strictly increasing near the maximum. Cut off
in an outer annulus where the composition vanishes near the projected
support. All traces are now nonnegative on the support and strictly
positive on a nonempty relatively open part, a contradiction.

\begin{proposition}\label{height:domains}
For any finite list of distinct nonexceptional heights $t_j>b(p)$
and sufficiently small $\delta>0$, there are nested compact connected
smooth contractible domains $T_j$ containing $p$ in their interiors,
in order of increasing height. Each lies in $\{b<t_j+\delta\}$
and contains in its interior every connected subset of
$\{b\le t_j-\delta\}$ containing $p$. They admit absolute handle
decompositions and relative ones between any two of them with
indices at most two.
\end{proposition}

\begin{proof}
Take disjoint small closed intervals about the prescribed heights
with no exceptional height, of radii less than $\delta$. Contract
the compact sublevel at the highest endpoint in $M$. Choose a higher
level above the entire image of the contraction, and a compact smooth
region $Q$ containing the sublevel at this higher level in its interior.
Use Lemma~\ref{weak:approx} on $Q$, writing $f=e^{Ab}$ and
transferring the intervals by the exponential to the $f$ coordinate.

By Lemma~\ref{height:three} choose a smooth $v_3$ strictly three-convex
near $D\cap Q$. For each $j$ choose a smooth $v_{2,j}$ strictly
two-convex near the part of $D$ at height $t_j$. By compactness
it has this property on $D$ throughout the corresponding interval
after shrinking. Take smooth cutoffs $0\le\chi_j\le1$ supported in
the interiors of the resulting $f$ intervals and equal to one on
smaller closed intervals about $e^{At_j}$. Put
\begin{align*}
 v(x,s)&=\big(1-\textstyle\sum_j\chi_j(s)\big)v_3(x)
                  +\sum_j\chi_j(s)v_{2,j}(x),\\
 g_i(x)&= f_i(x)+\sqrt{\epsilon_i}\,v(x,f_i(x)).
\end{align*}
With $s$ fixed when differentiating, $\Hess_x v(x,f(x))$ has
positive three-traces on $D\cap Q$ and positive two-traces there
in the smaller intervals. Indeed positive two-traces imply positive
three-traces by adding the traces over pairs of basis vectors.

At a critical point of $g_i$ one has
$(1+\sqrt{\epsilon_i}\,v_s)df_i=-\sqrt{\epsilon_i}\,d_xv$.
Thus $df_i=O(\sqrt{\epsilon_i})$. The mixed terms containing
$\sqrt{\epsilon_i}\,df_i$ and the term with
$\sqrt{\epsilon_i}\,v_{ss}\,df_i\otimes df_i$ are $O(\epsilon_i)$
uniformly at such critical points in $Q$. Consequently
$$
 \Hess g_i=(1+\sqrt{\epsilon_i}\,v_s)\Hess f_i
                +\sqrt{\epsilon_i}\Hess_x v+O(\epsilon_i).
$$
All three-traces at these points are positive for large $i$, as
are all two-traces when $f$ lies in the smaller intervals.
Otherwise pass to a convergent subsequence of points and offending
planes. The corresponding traces of $\Hess f_i$ have nonpositive
upper limit. In the three-dimensional case the three pair traces in
an orthonormal basis sum to twice the three-trace. The least pair
trace is thus at most $\frac{2}{3}$ of the three-trace. Choose
that pair and pass to a further subsequence.
By \eqref{balance:limit} the limiting point belongs to $D$. But
the original traces of $\Hess f_i$ are bounded below by
$-\frac{3}{2}\epsilon_i$,
and the corresponding traces of $\Hess_x v$ have a strictly positive
limit. This contradicts the displayed formula.

Fix $i$ large and make a sufficiently small $C^2$ perturbation
to a Morse function $g$, preserving the critical point inequalities
on these closed sets by compactness. We can achieve any prescribed
uniform accuracy relative to $f$. For each $j$ choose two regular
values $a_j<a'_j$ of $g$ and a number $c_j$ between them so that
$$
 \{g\le a_j\}\subset\{f<c_j\}
                     \subset\{g<a'_j\}.
$$
Here and below sublevels of $g$ are taken in $Q$.
More explicitly, first mark three numbers $a_j<c_j<a'_j$
strictly inside each smaller interval. Also mark $a_*$ above
$\max f$ on the contraction image and below $\min_{\partial Q}f$.
Take the uniform error and subsequent adjustments of $a_j,a'_j,a_*$
for regularity each less than a quarter of the least of the
reserved gaps, including the distances to the interval endpoints.
It follows that $\{a_j\le g\le a'_j\}$ lies in the smaller
$f$ interval. The sublevel at $a_*$ contains the contraction
and all these sublevels avoid $\partial Q$.

The strict critical point inequalities give handles of index at most
two up to $a_*$, and at most one between $a_j$ and $a'_j$, by
Morse theory \cite{Milnor}. In particular
$H_2(\{g\le a_j\})\to H_2(\{g\le a_*\})$ is injective by the
relative cells and is zero by the contraction. Let $T_j$ be the
component at $a_j$ containing $p$. These components are nested,
have $H_2(T_j)=0$ and satisfy the stated inclusions by uniform
approximation. For a relative decomposition between two of them
first build any other lower components belonging to the larger
one by their absolute decompositions, then use the intervening
handles. Reversing the absolute handles shows that each boundary
is connected and surjects on the fundamental group.

Since $M$ is contractible, Lemma~\ref{height:loops} makes each
component of $\{f<c_j\}$ simply connected. Thus every loop in
$T_j$ contracts in $\{g<a'_j\}$. Yet between the two full sublevels
at $a_j$ and $a'_j$ only zero- and one-handles are attached. Each
old component therefore injects on fundamental groups by van Kampen.
Hence $\pi_1(T_j)=1$. Together with $H_2(T_j)=0$ and the
two-dimensional cell model this proves contractibility by the
Hurewicz and Whitehead theorems.
\end{proof}

\section{The boundary group and the smooth conclusion}\label{co:groups}

The domains of Proposition~\ref{height:domains} admit embeddings
in $S^4$ by Theorem~\ref{intro:embed}\textup{(ii)}, since a
contractible manifold cannot retract onto a closed surface.
To find such domains with boundary $S^3$ we return to the large
annuli of Section~\ref{en:scales}.
Under the contradiction hypothesis in Section~\ref{pre:start},
we have $V(R)=O(R^2)$ by Theorem~\ref{thm:comparison} and
Lemma~\ref{pre:graph}. Take $p=o$ and $b=\widehat b_p$. This
function has calibrated rays at every point and compact sublevel
sets by the proof of Theorem~\ref{intro:spherical}.
Take a sequence of scales $R_i\to\infty$ with a
one-dimensional limit if one exists. It is a line or a half-line
by \cite[Theorem~1.1]{KL} since it contains a ray. Otherwise take
a subsequence converging to a sector by Proposition~\ref{end:sector}.

At each scale apply Proposition~\ref{height:domains} at three
nonexceptional heights within distance one of the respective radii
$R_i,\frac{3}{2}R_i,2R_i$, possible by Lemma~\ref{height:null}.
Choose $\delta=\delta_i<1$ sufficiently small for these three
heights at this scale.
Write $T_i\subset L_i\subset U_i$ for the resulting domains and set
$$
 W_i=U_i\setminus\operatorname{int}T_i,\qquad
 Y_i=\partial T_i,\qquad P_i=\partial L_i.
$$
Use $R_i$ as unit of length, and write $r$ for rescaled distance
from $p$. For some $\sigma_i\downarrow0$, each domain $B$ at
the corresponding radius $a=1,\frac{3}{2},2$ satisfies
$$
           \{r\le a-\sigma_i\}\subset\operatorname{int} B
                 \subset B\subset\{r<a+\sigma_i\}.
$$
In fact $b\le d_p$ gives the inner inclusion for $\sigma_i R_i>2$,
by connectedness of the ball. For the outer one take
$\eta_i=\sup_{d_p\ge R_i}|1-\frac{b}{d_p}|$. This tends to zero by
Theorem~\ref{intro:spherical} applied with the global quadratic bound.
On $B$ where $r\ge1$ one has $(1-\eta_i)r<a+\frac{2}{R_i}$.
Thus the same $\sigma_i$ works for all three radii, for instance
a decreasing majorant of $8(\eta_i+\frac{1}{R_i})$ for large $i$.
All three boundaries are connected integral homology spheres by
duality. Both $W_i$ and
$W_i'=L_i\setminus\operatorname{int}T_i$ are connected. Indeed
the relative handles, read backwards, build them from their connected
outer boundaries with handles of index at least two.

\subsection{Passing to the intermediate boundary}

Write $G_P$ for the image of $\pi_1(P_i)$ in $\pi_1(W_i)$.
The reversed handles for $W_i'$ give
$\pi_1(P_i)\twoheadrightarrow\pi_1(W_i')$. Since $Y_i$ lies in
$W_i'$, the image of $\pi_1(Y_i)$ in $\pi_1(W_i)$ is contained
in $G_P$ up to change of base point.
We prove that $G_P$ is virtually solvable for all large $i$.

For a one-dimensional limit the connected hypersurface $P_i$
has ambient diameter $o(1)$. Indeed any subsequential Hausdorff
limit is a connected subset of the sphere of radius $\frac{3}{2}$
in a line or half-line. A fixed radius ball centered on $P_i$
is contained in $W_i$ by the displayed inclusions. Hence $G_P$
is virtually nilpotent by \cite[Theorem~1]{KW}, since $P_i$
is contained in the corresponding small ball.

\subsection{Groups along an arc in a sector}

Consider now a limiting sector. Use the circular arc $I$ of radius
$\frac{3}{2}$ in the sector and a thin rectangular neighborhood of it,
with the two short sides on the walls. We use continuous approximations
into the convex sector as in Section~\ref{pre:paths}. Shortest joins
converge to the straight segments between the limiting endpoints.
The images of $P_i$ lie in any such fixed neighborhood for large $i$.

Take an open region in $\operatorname{int}W_i$ containing the preimages
of a slightly smaller closed rectangle and
of the additional disks used below. Choose the cutoff of
Lemma~\ref{pre:covers} equal to one on a slightly larger working region.
A fine net with short joins puts all the indicated preimages in one
component of its positive set. On that component take the complete
metric of the lemma and the normal cover defined by the kernel of
inclusion into $\pi_1(W_i)$. The metric is unchanged on the working
region and nowhere smaller. The deck group identifies with the image
in $\pi_1(W_i)$. We take the convention
that a loop lifting from $\tilde c_i$ to $g\tilde c_i$, followed by one
representing $k$, has lift ending at $gk\tilde c_i$.

We use this one cover along the entire arc, including both ends.
Upstairs use the complete conformal metric. Projection into the original
manifold is $1$-Lipschitz, and the paths below stay a fixed distance
inside the region where the metric is unchanged. If $\lambda$ runs
from $c_i$ to $d_i$, choose $\tilde d_i$ by lifting $\lambda$ from
$\tilde c_i$. A loop $a$ at $c_i$ and $\lambda^{-1}a\lambda$ at
$d_i$ then give the same deck transformation.

First consider a fixed interior point $c$ with approximating base
points $c_i$ and chosen lifts $\tilde c_i$. Denote by $H_i(c)$ the
image of all based loops in a small fixed ball about $c_i$.
Take a fixed compact convex neighborhood of $c$ in the interior
of the working region, with a uniform margin for extending radial
segments at both ends. Any based loop over this neighborhood also
has image in $H_i(c)$ for large $i$. To prove this, use piecewise smooth loops
and split them into triangles $c_i\to x_i\to y_i\to c_i$ with middle
edge of length at most $\frac{1}{i}$ and common minimizing radial
segments. Consider any sequence of such triangles and pass to a common
limit $v$ of $x_i,y_i$. The first two sides and the direct radius to
$y_i$ have lifts from $\tilde c_i$ whose endpoints approach one another,
by the extension at $c$ and Lemma~\ref{pre:covers}. Compare the two
return lifts along the reversed radius from $y_i$ to $c_i$.
The extension at $v$ gives terminal distance tending to zero.
When $v=c$ the same conclusion follows from the lengths alone.
Thus each triangular element $g$ satisfies
$d(\tilde c_i,g\tilde c_i)=o(1)$ uniformly over the family of triangles,
since otherwise a violating sequence would contradict this argument.
Projecting short connections represents these elements in the small ball.

Applying this decomposition to the small ball itself gives generators
of $H_i(c)$ with uniformly vanishing displacements at $\tilde c_i$.
In particular, for every fixed $r>0$ smaller than the radius in
the definition of $H_i(c)$, we have
$$
 H_i(c)=\operatorname{im}\big(\pi_1(B_r(c_i),c_i)\to
                                \pi_1(W_i,c_i)\big)
$$
for all sufficiently large $i$. Indeed short paths from $\tilde c_i$
to its translates project to representatives of all the generators
inside $B_r(c_i)$. The reverse inclusion follows from nesting.

Use a small fixed $\rho>0$ as length unit in the original
complete manifold. Choose it so that $B_{4\rho}(c_i)$ lies in
the working region, the limiting ball is interior to the sector
and $\epsilon\rho$ is smaller than the defining radius above,
where $\epsilon$ is the constant of \cite[Theorem~1]{KW}.
Then $H_i(c)$ is a quotient of the image of
$\pi_1(B_{\epsilon\rho}(c_i))$ in $\pi_1(B_{\rho}(c_i))$.
It is therefore finitely generated and virtually nilpotent.
This is all we will need.

In fact $H_i(c)$ is virtually abelian of rank at most two.
The rescaled two-balls converge to the Euclidean two-ball in $\R^2$
and have compact closure in the four-balls. Apply
\cite[Theorem~2.27]{NZ} with $r=\epsilon_0\rho$, reducing $\rho$
if necessary before taking $i$ large. The image of $\pi_1(B_r(c_i))$
in $\pi_1(B_{2\rho}(c_i))$ has a finite index nilpotent subgroup
of length at most $4-2=2$. By \cite[Definitions~2.21 and~2.23]{NZ}
this subgroup has a central cyclic subgroup with cyclic quotient.
It is abelian and generated by at most two elements. Its image
has finite index in $H_i(c)$.

Return to the generators of $H_i(c)$ obtained from the triangular
decomposition. Along any fixed interior segment starting at $c$,
their displacements at the terminal lift still tend uniformly
to zero by Lemma~\ref{pre:covers}. Projecting short joins gives inclusion
in the terminal small ball group after base point change. The same
segment traversed backwards gives the reverse inclusion. Thus these
groups are identified along any fixed finite chain of chosen interior
segments.

At one end of the arc use flat coordinates with the sector locally
above the horizontal wall. Write $w=(0,0)$ and $c=(0,h)$ with $h>0$
fixed so small that the half-disk of radius $20h$ has room in the
working region. Set $H_i=H_i(c)$ using radius $\frac{h}{10}$, and
lift a shortest path $c_i\to w_i$ from $\tilde c_i$ to $\tilde w_i$.
We first show that
\begin{equation}\label{co:cosetdistance}
 g_i\notin H_i\quad\Longrightarrow\quad
 \liminf_i d(\tilde c_i,g_i\tilde c_i)\ge 2h .
\end{equation}
Otherwise a path of length less than $2h-\eta$ for some fixed $\eta>0$
would project to a loop contained within $h-\frac{\eta}{2}$ of $c_i$.
Its image lies in a fixed interior convex disk with room for the
preceding argument, which puts $g_i$ in $H_i$.

For any $\varepsilon_i\downarrow0$ let $S_i$ be the set of all deck
elements moving $\tilde w_i$ by at most $\varepsilon_i$. We claim
\begin{equation}\label{co:index}
 [\langle H_i,S_i\rangle:H_i]\le2
\end{equation}
eventually. The generators of $H_i$ from the triangles and their inverses
move $\tilde w_i$ by uniformly vanishing distances, since the normal segment
to $w$ extends backwards at $c$.

Suppose the index is at least three along a subsequence. Join the left
cosets $gH_i$ by edges for left multiplication by these generators
and $S_i$. This graph is connected, so at least three cosets can be
reached from $H_i$ in at most two steps.
Choose representatives $g_0,g_1,g_2$ given by these short words.
All $g_j\tilde w_i$ approach the same point. For $j\ne k$,
$g_j^{-1}g_k\notin H_i$, so \eqref{co:cosetdistance} and the paths via
$g_j\tilde w_i,g_k\tilde w_i$ show that the distances between the
$g_j\tilde c_i$ tend to $2h$. In a pointed limit of the covers we get
three points pairwise at distance $2h$, all at distance $h$ from a
common point. Fix a segment from the first point to the common point
and continue it separately to the other two points. Both continuations
minimize, contradicting nonbranching of the limit as in the proof of Lemma~\ref{pre:covers}.
This proves \eqref{co:index} before any use of normality of $H_i$.

We next choose one sequence $\varepsilon_i$ that works for every loop
based at $c_i$ in the half-disk of radius $2h$ about $w$.
In the radial decomposition consider a sequence of factors $g_i\notin H_i$.
The short middle edges must limit, after passage to a subsequence,
to a wall point $w'=(x,0)$ by the interior argument.
Let $\tilde z_i'$ be the lift of the second endpoint $y_i$ along the
direct radius from $\tilde c_i$. Lifting the first two sides gives
$g_i\tilde z_i'$ by the choice of the return side. The segment
$c\to w'$ extends backwards at $c$ even for oblique incidence,
so $d(g_i\tilde z_i',\tilde z_i')\to0$. From $\tilde z_i'$ lift a
shortest path from $y_i$ to $w_i$, ending at $\tilde z_i''$.
The limiting segment runs along the wall and thus extends backwards
along it, or has zero length. It follows that
$d(g_i\tilde z_i'',\tilde z_i'')\to0$.

To compare $\tilde z_i''$ with the original choice $\tilde w_i$ we
show that there are $k_i\in H_i$ with
\begin{equation}\label{co:relift}
 d(\tilde z_i'',k_i\tilde w_i)\to0 .
\end{equation}
For fixed $0<\delta<h$ approximate the triangle
$c\to(x,\delta)\to(0,\delta)\to c$ by minimizing segments.
The triangle lies in the interior of the convex rectangle
$[-3h,3h]\times[\frac{\delta}{2},2h]$. For fixed $\delta$ this
rectangle has positive distance from the wall, and every nonconstant
radial segment from $c$ to a point of the rectangle admits short
extensions at both ends in the working region. The radial
decomposition above thus places the triangle element in $H_i$
for large $i$.
Let $\delta$ decrease to zero sufficiently slowly to retain this
property, and write $k_i$ for these elements. The first lifted side
ends close to $\tilde z_i'$ by backward extension at $c$.
The second ends close to $\tilde z_i''$ by extension along the wall.
The last side read backwards from $\tilde c_i$ ends close to
$\tilde w_i$, again by extension at $c$. Its $k_i$-translate ends at
the endpoint of the first two sides, proving \eqref{co:relift}.
By the triangle inequality and deck invariance,
$$
 d(\tilde w_i,k_i^{-1}g_i k_i\tilde w_i)
 \le 2d(\tilde z_i'',k_i\tilde w_i)
       +d(\tilde z_i'',g_i\tilde z_i'')=o(1).
$$

Taking the supremum over all these factors outside $H_i$ of
$\inf_{k\in H_i}d(\tilde w_i,k^{-1}gk\tilde w_i)$ gives a quantity
tending to zero, with empty supremum taken as zero. Otherwise one
could select a violating sequence in the preceding argument.
Choose $\varepsilon_i\downarrow0$ strictly larger than this quantity.
All the factors now belong to the same group $\langle H_i,S_i\rangle$,
which contains $H_i$ as a normal subgroup of index at most two by
\eqref{co:index}.

Cover a narrower rectangle along $I$ by a chain of strips, with just
consecutive strips overlapping. Choose the end strips in the two
half-disks above, each meeting the adjacent interior strip near the
corresponding $c$. Cover the intervening compact subarc by finitely
many strips in slightly larger interior convex disks. This is done by
first subdividing the arc, then reducing the width, so the overlaps
lie in small balls with room in both adjacent larger disks.
Choose a point in each overlap and a path along the chain joining
successive points by interior segments, approximated by minimizing
joins. At each end join $c_i$ to the neighboring overlap point
along an interior segment in the larger half-disk. Use these paths
for the base point changes. Choose the lifts of all marked points
by lifting this tree of paths from a single root. The interior
groups are then one group $H_i$ in the deck group of the chosen
cover, and each end gives an extension $J_i^\pm$
of $H_i$ of index at most two.

Fix $p_i^*\in P_i$ and a strip containing its label. In the
corresponding larger disk join $p_i^*$ to a marked point of the
chain, using this same path for all loops. For any loop in $P_i$
based at $p_i^*$ subdivide its continuous label according to the
strips, starting and ending in the chosen strip. At each change of strip
insert a path to the chosen overlap point and its reverse.
The path can be chosen by a short minimizing join in the common part
of the two larger disks, by the margin on the overlap. This uses no
connectedness assertion for the inverse image of the overlap.
Close the resulting pieces by the fixed paths along the chain.
The connecting paths cancel along a tree, so every loop, with a fixed
change from its base point to the chain, represents an element of
$J_i=\langle J_i^-,J_i^+\rangle$. Each end normalizes $H_i$ and
contributes at most one involution to $J_i/H_i$. In particular the
conclusion holds for the image of the fundamental group of the connected
separating hypersurface $P_i$, which lies over this narrower rectangle.

Dropping the subscript, the group $J/H$ is a
quotient of the infinite dihedral group. In particular $J$ is virtually
solvable. To see this, take a nilpotent subgroup of finite index in $H$.
Intersect all subgroups of $H$ of that index.
There are finitely many since $H$ is finitely generated. The resulting
subgroup $L$ is characteristic in $H$, hence normal in $J$. The
product of the two involutions in $J/H$ generates a cyclic subgroup
of index at most two, allowing either involution to be trivial.
Adjoining a lift of this product to $L$ gives a finite index subgroup
of $J$ whose commutator subgroup lies in the nilpotent group $L$.
This finite index subgroup is therefore solvable.

This proves the assertion for $G_P$ in both cases.

\subsection{Identifying the boundary}

Let $(Z,A)$ be a finite connected CW pair with $A$ connected,
all relative cells of dimension at most two and $H_2(Z,A)=0$.
The cellular Gerstenhaber--Rothaus theorem
\cite[Theorem~6.8]{AY}, based on \cite[Theorem~1]{GR}, extends
every finite-dimensional unitary representation of $\pi_1(A)$
to $\pi_1(Z)$. If $\pi_1(A)$ is residually finite, each nonidentity
element survives in a finite quotient. Composing the quotient map
with the regular unitary representation and extending shows that
the element remains nontrivial in $\pi_1(Z)$. Thus inclusion is
injective on fundamental groups.

Apply this to the relative handle model of $(W_i,Y_i)$.
This model is taken relative to $Y_i$, so it preserves the inclusion
homomorphism. The handles from $Y_i$ to $\partial U_i$ have indices at most
two, and $H_2(W_i,Y_i)\cong H_2(U_i,T_i)=0$ by excision and
contractibility. The group $\pi_1(Y_i)$ is residually finite by
\cite[(C.28)--(C.29)]{AFW}. Thus it embeds in $\pi_1(W_i)$
and is virtually solvable by the preceding argument.

Write $Y=Y_i$ and $T=T_i$. For smooth classification we use
\cite[Section~1.1]{AFW}. If $\pi_1(Y)$ is infinite, $Y$ is a
closed orientable nonspherical three-manifold. By
\cite[Theorem~1.11.1]{AFW} its virtually solvable fundamental group
is then solvable. A nontrivial solvable group cannot be perfect,
contrary to $H_1(Y)=0$. In the finite case $Y$ is spherical. By
\cite[Section~1.7]{AFW} the only nontrivial perfect group on
the list is the binary icosahedral group. Indeed the other
nonsolvable groups on the list have a nontrivial cyclic direct
factor. Thus $Y$ is $S^3$ or the Poincar\'e sphere with one of
its two orientations. Since $T$ is contractible it is spin and
has signature zero. The Rokhlin congruence
$\operatorname{sign}(T)\equiv8\mu(Y)\pmod{16}$
excludes both orientations of the Poincar\'e sphere, for which
$\mu(Y)=1$ \cite[Theorem~6.11]{AY}.

Thus $\partial T_i$ is diffeomorphic to $S^3$ for all large $i$.

\subsection{Alternating the two gluings}\label{co:spherical}

\begin{proof}[Completion of the proof of Theorem~\ref{intro:main}]
Choose $B=T_i$ so large that it contains in its interior the compact
set of Lemma~\ref{pre:graph}. A real plane bundle over a closed
surface retracts onto that surface, which has nonzero second
homology modulo two. Thus Theorem~\ref{ob:general} applies to $M$
and embeds $B$ smoothly in the standard $S^4$.
We adapt the alternating gluing argument in the proof of
\cite[Proposition~2.2]{Gompf}, specifying the identifications of
both pairs of sphere boundaries.

Let $C$ be the closed complement of the embedded $B$, and take
parametrized interior closed balls $b\subset B$, $c\subset C$.
Put $D=B\setminus\operatorname{int}b$ and
$E=C\setminus\operatorname{int}c$. Write $\alpha$ for the original
identification from $\partial B$ to $\partial C$. Then $D\cup_\alpha E$ is a standard
annulus, since it is the standard $S^4$ with the interiors of two
disjoint parametrized balls removed. Such balls can be shrunk and
moved to disjoint small round balls by Lemma~\ref{weak:balls},
choosing the target frames with the prescribed orientations.

There is also an identification $\beta$ of the two small ball boundaries
such that $E\cup_\beta D$ is a standard annulus. Attach standard caps
$b_*,c_*$ separately to the original boundaries of $B,C$, obtaining
closed manifolds $\widehat B,\widehat C$. Removing the interiors of the
caps and gluing by $\alpha$ gives $S^4$. Within the two closed manifolds
move the cap balls by ambient isotopies to $b,c$ respectively.
If the final maps are $F_B,F_C$, set
$\beta=F_C\alpha F_B^{-1}$ on $\partial b$. It follows that
$$
 (\widehat B\setminus\operatorname{int}b)\cup_\beta
 (\widehat C\setminus\operatorname{int}c)\cong S^4.
$$
The original locations of $b_*,c_*$ are two disjoint parametrized balls
in this new gluing. Removing their interiors leaves $E\cup_\beta D$,
as asserted.

Now glue the infinite sequence $B,E,D,E,D,\ldots$ using $\alpha$ at
the original boundaries and $\beta$ at the small ball boundaries.
Grouping the terms after $B$ into copies of $E\cup_\beta D$ gives $B$
with an infinite product collar, diffeomorphic to $\operatorname{int}B$.
The initial $B\cup_\alpha E$ is a standard ball, and grouping the remaining
terms into copies of $D\cup_\alpha E$ gives $\R^4$. In either grouping
one extends the parametrization already chosen at the incoming boundary
across each product using collars and carries the resulting parametrization
to the next piece. By uniqueness of collars the maps can be
made product maps near each gluing sphere without changing their
boundary values. Every compact subset involves only finitely many
pieces. This proves $\operatorname{int}B\cong\R^4$ for every embedded
$B$ of this kind.

This gives a ball chart containing the compact set, a contradiction.
\end{proof}

\section{Curvature of the transverse factor of a split limit}\label{sp:start}

We conclude with a result for general limits, independent of the
contradiction hypothesis. After a line splits off, the two-plane trace comparison
on the approximating manifolds implies ordinary triangle comparison
on the other factor. The difficulty is that the radial Hessians can
concentrate. We will keep the flux on the two sides of the cut locus.

Write $\Gamma(f,g)=\langle\nabla f,\nabla g\rangle$ and
$\Gamma(g)=\Gamma(g,g)$. For locally Lipschitz $F$ use the expression
\begin{equation}\label{sp:dist}
 \mathcal H_F(h;g)=
 -\int\Gamma(F,g)\diver(h\nabla g)\,dm
 -\frac{1}{2}\int h\,\Gamma(F,\Gamma(g))\,dm.
\end{equation}
Initially $g$ is a compactly supported Lipschitz test function with
bounded Laplacian in $W^{1,2}$, and $h$ is nonnegative, Lipschitz and
compactly supported. In the smooth setting this pairs the distributional
Hessian with $h\nabla g\otimes\nabla g$.

\subsection{Control at the cut locus}

First take a pointed measured Gromov--Hausdorff limit $\R\times N$
of complete four-manifolds with $K_2\ge0$, using normalized volumes.
We use the product measure $dt\,dm_N$ given by splitting along the
specified line \cite[Theorems~6.8 and~7.4]{Gigli}. Indeed the
Busemann coordinate for that line is $t$ up to sign. Thus the
isometry between the two splittings has the form
$(t,y)\mapsto(\pm t,\phi_t(y))$. Comparing the images of
$(t,y)$ and $(s,y)$ gives $d(\phi_t(y),\phi_s(y))=0$.
The same isometry of the transverse factors therefore identifies
all slices. Fix $z\in N$ and centers
$p_i\to(0,z)$. Suppress $i$ on the approximating manifolds and work on
fixed bounded regions with normalized volume $m$. Put
$$
 r=d_{p_i},\quad F=\frac{r^2}{2},\quad X=\nabla F,\quad
 A=\Hess_{\rm ac}F-I,\quad D=-\tr A .
$$
At regular points $A(X,\cdot)=0$, and on every two-plane in $X^\perp$
the trace of $A$ is nonpositive by the index form with linear fields
and $K_2\ge0$. If the transverse eigenvalues are $a\ge b\ge c$ then
$a+b\le0$, so $D\ge-c\ge a$. Hence $|A|_{\rm op}\le D$.

By \cite[Theorem~2.10 and Corollary~2.11]{MMU} and the chain rule,
$X$ is locally of special bounded variation. The singular Hessian is
$-\nu\otimes\nu\,D_s$ with $D_s=J\,dA_m$ on the jump set, where $dA_m$
is area in the volume normalization and $[X]=X^+-X^-=-J\nu$.
The equality of the two lengths gives $X^\pm\cdot\nu=\mp\frac{J}{2}$.
The positive measures $\mathcal D=Dm+D_s=4m-\Delta F$ have bounded
mass on interior compact sets by testing against cutoffs.

Choose harmonic $u=u_i$ converging to the first coordinate $t$ with
$u_i(p_i)=0$, as in Lemma~\ref{pre:analysis}. Set
$v=\nabla u$ and $e=\langle X,v\rangle-u$. Then $e$ is bounded and
tends to zero in local $L^2$. Indeed squared distances converge strongly
in local $H^{1,2}$ by uniform convergence and convergence of the gradient
norms, using the unit gradient of distance. In the absolutely continuous
part, $\langle X,\nabla e\rangle=\Hess u(X,X)$. For a nonnegative
interior cutoff $\xi$, the jump contribution to the divergence
of $\xi e^2 X$ per unit area is
$$
 \xi\langle (e^+)^2 X^+-(e^-)^2 X^-,\nu\rangle
      =-\xi\frac{(e^+)^2+(e^-)^2}{2}J .
$$
Using $\diver_{\rm ac} X=4-D$ and integrating gives
\begin{align}
 \int\xi e^2D\,dm+\int\xi\frac{(e^+)^2+(e^-)^2}{2}\,dD_s
  &=\int\left(4\xi e^2+2\xi e\Hess u(X,X)
        +e^2\langle\nabla\xi,X\rangle\right)dm \notag\\
  &=o(1).\label{sp:flux}
\end{align}
In particular the error is small even on the concentrating part of
the radial Hessian.

\subsection{The transverse trace}

Put $F_z=\frac{d_z^2}{2}$ on $N$. For $g$ as in \eqref{sp:dist} on $N$,
multiply its pullback by a compactly supported cutoff in $t$, equal to
one on a neighborhood of the working cylinder. Use
Lemma~\ref{pre:analysis} to approximate this product by smooth $g_i$
with strong convergence of Laplacians and gradients and bounded gradients,
applying the resolvent to bounded approximations of the function minus
its Laplacian. Bochner gives local $L^2$ bounds for $\nabla w$, where
$w=\nabla g_i$. On the cylinder $b_0=\langle v,w\rangle\to0$ in $L^2$
and $\nabla b_0$ is bounded in $L^2$. Testing $\mathcal D$ by the
squares below times a cutoff, and using that these tests tend to zero
in $W^{1,1}$, gives
\begin{equation}\label{sp:charged}
       \int_{\rm inner}\left(b_0^2+(|v|^2-1)^2\right)d\mathcal D=o(1).
\end{equation}

Suppose first $h$ is supported away from $z$. Take
$\psi=\chi_\delta(t)h$, where $\chi_\delta$ is smooth, nonnegative,
supported in $(-\delta,\delta)$ and of integral one. Approximate $\psi$
uniformly and strongly in $H^{1,2}$ by nonnegative uniformly Lipschitz
functions $\psi_i$ supported in a slightly larger cylinder with
$r\ge r_0>0$ and $|u|\le2\delta$. Here $\delta$ is fixed. One can use
heat smoothing of uniformly Lipschitz extensions in a common ambient
space at times tending slowly to zero. At each fixed positive time the heat evolutions converge
strongly in $L^2$ by \cite[Theorem~6.11]{GMS}, with locally strong
gradient convergence by Lemma~\ref{pre:analysis}\textup{(iii)}
and the spectral bound on the Laplacians. The uniform Lipschitz
bound follows from heat gradient contraction. The time can thus
tend to zero by a diagonal choice, using strong continuity in
$H^{1,2}$ on the limit. Multiply by a cutoff outside the support
and truncate at zero. On the working region put
$$
          c_w=|w|^2-\frac{\langle X,w\rangle^2}{r^2}.
$$
Apply the transverse trace bound to the orthogonal projections of $v,w$
onto $X^\perp$, multiplying by the squared area of their parallelogram.
The coefficients of $A(w,w),A(v,v),A(v,w)$ are respectively
$$
 |v|^2-\frac{\langle X,v\rangle^2}{r^2},\qquad
 c_w,\qquad
 -2\left(b_0-\frac{\langle X,v\rangle\langle X,w\rangle}{r^2}\right).
$$
The inequality remains valid for dependent projections. Thus
\begin{equation}\label{sp:two}
 A(w,w)+c_w A(v,v)
  \le C\left(\big||v|^2-1\big|+|b_0|+\frac{|u|+|e|}{r_0}\right)D .
\end{equation}
We integrate against $\psi_i$, taking $i\to\infty$ at fixed
$\delta$. The terms involving $|v|^2-1,b_0,e$ on the right tend to
zero by \eqref{sp:flux}, \eqref{sp:charged} and Cauchy--Schwarz.
Here $\|\psi_i\|_\infty$ may depend on $\delta$. For the term
involving $u$ we instead use $|u|\le2\delta$ and the limit of
$\int\psi_i\,d\mathcal D$. In fact
$$
 \int\psi_i\,d\mathcal D=\int(4\psi_i+\Gamma(F,\psi_i))\,dm .
$$
Both gradients on the right converge strongly on the working
region. Thus by product calculus \cite[Theorem~3.4]{APS} and
$\int t\chi_\delta'=-1$,
$$
  \lim_i\int\psi_i\,d\mathcal D=
        \int_N(3h+\Gamma(F_z,h))\,dm_N,
$$
independently of $\delta$. This gives the upper limit $C\delta$
for the integrated right hand side of \eqref{sp:two}, with $C$
independent of small $\delta$ since $r_0$ can be fixed.

To remove the second term on the left of \eqref{sp:two}, we claim that
$$
                \liminf_i\int\psi_i c_w A(v,v)\,dm\ge0 .
$$
In the absolutely continuous part
$A(v,v)=\partial_v e-\langle X,\nabla_vv\rangle$.
Integrate the divergence of $\psi_i c_w e v$. In its absolutely
continuous part only $\psi_i c_w\partial_v e$ matters up to $o(1)$
in integral, since $|\nabla c_w|\le C(1+D+|\nabla w|)$ there and
\eqref{sp:flux} applies. The jump flux is
$$
 \psi_i\langle v,\nu\rangle[c_w e]
  =-\psi_i\overline c_w J\langle v,\nu\rangle^2
       +\psi_i\langle v,\nu\rangle\overline e[c_w],
$$
where bars denote averages of the two traces. The first term is
nonpositive. The second has integral tending to zero since
$|[c_w]|\le CJ$ and \eqref{sp:flux} controls both traces of $e$.
The claim follows because the total divergence integrates to zero.

Adding the nonpositive singular Hessian to \eqref{sp:two} thus yields
$$
 \limsup_i\left(\mathcal H_F(\psi_i;g_i)
                  -\int\psi_i|w|^2\,dm\right)\le C\delta .
$$
In \eqref{sp:dist}, $\diver(\psi_i w)$ converges strongly in $L^2$,
while $|w|^2$ converges strongly in $L^2$ with weakly convergent
gradients. For the last pairing apply \cite[Theorem~4.6(2)]{AH} to
$F$ and $|w|^2$. The local uniform bound on $|\nabla F|$ gives a
local $L^2$ bound for the pairing, so the strongly convergent
multipliers $\psi_i$ are allowed. In the limit $F=\frac{t^2}{2}+F_z$ and $g$ is independent
of $t$ here. Integration in $t$ followed by $\delta\downarrow0$ gives
\begin{equation}\label{sp:upper}
               \mathcal H_{F_z}(h;g)\le\int_N h\Gamma(g)\,dm_N .
\end{equation}
A cutoff removing $B_\rho(z)$ and equal to one outside $B_{2\rho}(z)$
handles general $h$. Its derivative is multiplied by $|\nabla F_z|\le
2\rho$ on the transition, and $m_N$ has no atoms when $N$ is nontrivial.

\subsection{From the distributional bound to all geodesics}

For completeness we give the passage to individual geodesics.
The issue is that the distance function in \eqref{sp:upper} need not
have a Sobolev Hessian. See also \cite[Remark~3.4]{BG} for the distinction
between notions of convexity. For a variable bound along every
geodesic see \cite[Theorem~1.1]{WeakHess}. We adapt the change of
measure, resolvent estimate and passage to interior subsegments
from that proof. Here the bound is constant and our initial
tests require in addition that $\Delta g$ be bounded. We give the
argument to justify the approximation with this test class.

\begin{lemma}\label{sp:drift}
On an $\RCD(0,d)$ space with $1<d<\infty$, suppose $V$ is bounded
Lipschitz and constant off a compact set. If
$\mathcal H_V(h;g)\ge k\int h\Gamma(g)\,dm$ for the tests of
\eqref{sp:dist}, then $V$ is $k$-convex along every geodesic.
\end{lemma}

\begin{proof}
Put $m'=e^{-V}m$. The measures are uniformly equivalent, so the
Sobolev spaces and weak upper gradients agree by bounded compression of
test plans in both directions. Integration by parts shows that the
generator $L$ for $m'$ has domain $D(\Delta)$, with equivalent graph
norm, and $Lf=\Delta f-\Gamma(V,f)$.

If $h\in D(L)$ with $h,Lh$ bounded, then $|\nabla h|$ is bounded.
Indeed for large $\lambda$ iterate from zero the equation
$$
   f=(\lambda-\Delta)^{-1}(\lambda h-Lh-\Gamma(V,f)).
$$
In both $L^\infty$ and $L^2$, the gradient of the resolvent has operator
bound $C\lambda^{-\frac{1}{2}}$, by the heat estimate and the spectral
theorem respectively. Thus successive gradient differences contract
in both norms and the functions converge in both norms as well.
Uniqueness for $\lambda-L$ identifies the limit with $h$.

Let $h\ge0$ be as above and $\psi=he^{-V}$. For bounded $g\in D(\Delta)$
with bounded gradient, the original weak Bochner inequality gives
$$
 -\frac{1}{2}\int\Gamma(\psi,\Gamma(g))\,dm
    +\int\Delta g\,\diver(\psi\nabla g)\,dm
       \ge\frac{1}{d}\int\psi(\Delta g)^2\,dm .
$$
We justify this form of the inequality and extend the hypothesis
on $\mathcal H_V$ to the same pair $\psi,g$. Use the global
averages
$$
 g_\epsilon=\frac{1}{\epsilon}
               \int_\epsilon^{2\epsilon} P_sg\,ds,\qquad
 \Delta g_\epsilon=\frac{P_{2\epsilon}g-P_\epsilon g}{\epsilon}.
$$
These functions converge to $g$ in the graph norm of $\Delta$.
Their gradients are uniformly bounded by heat contraction, and for
each $\epsilon>0$ the displayed Laplacian is in
$L^\infty\cap W^{1,2}$. Thus $g_\epsilon$ is a test function
in the sense of \cite[Section~3.1]{Hessian}, and
$\Gamma(g_\epsilon)\in W^{1,2}$ by Proposition~3.1.3 there. We have
$$
 \|\nabla\Gamma(g_\epsilon)\|_2
 \le2\|\nabla g_\epsilon\|_\infty\|\Hess g_\epsilon\|_2
 \le2\|\nabla g_\epsilon\|_\infty\|\Delta g\|_2 .
$$
Here we use \cite[Proposition~3.3.22, (3.3.33)]{Hessian}
and the integrated Hessian estimate from
\cite[(3.3.18) and the proof of Corollary~3.3.9]{Hessian}.
Hence $\Gamma(g_\epsilon)\to\Gamma(g)$ strongly in $L^2$ and
weakly in $W^{1,2}$.

First take a compactly supported nonnegative Lipschitz weight
$\psi$. In the Hessian hypothesis multiply $g_\epsilon$ by
a test cutoff equal to one near $\supp\psi$ with bounded
Laplacian \cite[Remark~3.3.25]{Hessian}. By
\cite[(3.1.8)]{Hessian} the product is a test function, and the
product rule gives boundedness of its Laplacian. In Bochner's
inequality approximate $\psi$ by its nonnegative heat averages,
which converge in $W^{1,2}$ and uniformly. We may therefore test
both forms with $\psi,g_\epsilon$ and pass to the limit as
$\epsilon\downarrow0$ by the preceding convergences. Finally
multiply $he^{-V}$ by Lipschitz cutoffs tending to one with
gradients tending uniformly to zero. The resulting weights are
uniformly bounded and converge strongly in $W^{1,2}$. This gives
both inequalities for $\psi=he^{-V}$ by dominated convergence
for terms with undifferentiated weights and $L^2$ duality for
the other terms.

Add the bound for $\mathcal H_V(\psi;g)$ and use
$\diver(\psi\nabla g)=e^{-V}(hLg+\Gamma(h,g))$. The result is
$$
 \int\left(\frac{1}{2}Lh\,\Gamma(g)+Lg\,(hLg+\Gamma(h,g))\right)dm'
 \ge\int h\left(k\Gamma(g)+\frac{(\Delta g)^2}{d}\right)dm' .
$$
For $d'>d$ we have
$$
 \frac{(\Delta g)^2}{d}\ge\frac{(Lg)^2}{d'}
       -\frac{\Lip(V)^2}{d'-d}\Gamma(g).
$$
Approximate any $g\in D(L)$ in graph norm by applying the original
resolvent to bounded approximations of $g-\Delta g$ in $L^2$.
The boundedness of $h,Lh,\nabla h$ gives continuity of the integrated
inequality in this topology. When $Lg\in W^{1,2}$ integration by parts
backwards gives $\BE(k-\frac{\Lip(V)^2}{d'-d},d')$.

The length structure, full support, Gaussian integrability and the
Sobolev-to-Lipschitz property are unchanged. Thus
\cite[Assumption~4.2 and Theorems~6--7]{EKS} gives the curvature-dimension
bound for $m'$. Apply this argument to $aV$ with $d'=d+a^3$ for $a>0$.
The curvature lower bound is $ak-\frac{\Lip(V)^2}{a}$.
Between two compactly supported probabilities with bounded
densities choose a Wasserstein geodesic $(\mu_s)$ of finite
$m$-entropy throughout, using the original curvature bound.
For each $a$ the finite entropy domain is the same, since $V$
is bounded and
$$
 \operatorname{Ent}_{e^{-aV}m}(\mu)=\operatorname{Ent}_m(\mu)+a\int V\,d\mu .
$$
Thus strong entropy convexity for each weighted measure applies
along this same geodesic. In particular the weighted entropy is
$\big(ak-\frac{\Lip(V)^2}{a}\big)$-convex along it by
\cite[Lemma~2.12, Definition~3.1 and Remark~3.18]{EKS}.
Dividing this inequality by $a$ and letting $a\to\infty$ gives
$$
 \int V\,d\mu_s\le(1-s)\int V\,d\mu_0+s\int V\,d\mu_1
              -\frac{k}{2}s(1-s)W_2(\mu_0,\mu_1)^2 .
$$

Trim a positive length from both ends of a given minimizing segment.
The remaining segment is the unique minimizer between its endpoints
since any other could be spliced into the original, violating
nonbranching \cite[Theorem~1.3]{Deng}. Use normalized measures on small
balls at these endpoints. By properness all joining minimizing segments
converge to the prescribed segment as the radii decrease to zero.
The integral inequality therefore gives the desired pointwise inequality.
Let the trimmed lengths tend to zero.
\end{proof}

\begin{proposition}\label{sp:cbb}
If a pointed Gromov--Hausdorff limit of complete smooth $n$-manifolds
without boundary, $n\ge4$, with $K_2\ge0$ splits isometrically as
$\R\times N$, then $N$ has Alexandrov curvature at least zero. In the
measured splitting its Hausdorff dimension agrees with its essential
dimension.
\end{proposition}

\begin{proof}
Normalize volumes and take a measured subsequence. In dimension $n\ge4$
the sums of pairs in $v^\perp$ imply $\Ric\ge0$. Splitting along the given
line gives the product measure and $\RCD(0,n-1)$ on the factor. The point
case is immediate. The proof of \eqref{sp:upper} applies verbatim with
$D=n-\Delta_{\rm ac}F$ and $n-1$ in place of $3$ in the slice integral.
Indeed in transverse dimension at least three the sum of all eigenvalues
except the smallest is nonpositive, so $|A|_{\rm op}\le D$. The harmonic
and heat estimates in Lemma~\ref{pre:analysis} use only a fixed dimension
bound. No volume growth hypothesis entered this calculation.

Take a smooth nondecreasing concave $\chi$ with $0\le\chi'\le1$,
equal to the identity on a long initial interval and eventually constant.
Testing \eqref{sp:upper} with $h\chi'(F_z)$ gives
$$
 \mathcal H_{\chi(F_z)}(h;g)
 =\mathcal H_{F_z}(h\chi'(F_z);g)+\int h\chi''(F_z)\Gamma(F_z,g)^2\,dm_N
 \le\int h\Gamma(g)\,dm_N .
$$
Apply Lemma~\ref{sp:drift} to $-\chi(F_z)$ with $k=-1$. Enlarging the
initial interval gives $1$-semiconcavity of $\frac{d_z^2}{2}$ on every
segment. Thus for every constant speed minimizing segment $\gamma$,
$$
 d_z^2(\gamma_s)\ge (1-s)d_z^2(\gamma_0)+s d_z^2(\gamma_1)
                   -s(1-s)d^2(\gamma_0,\gamma_1).
$$
This is the Alexandrov comparison with zero lower bound.
The factor has finite Hausdorff dimension by doubling. Its metric tangent
at an essentially regular point is Euclidean of the essential dimension.
Metric tangent cones of a finite dimensional Alexandrov space have the
dimension of the space \cite[Theorem~7.8.1 and Corollary~7.11]{BGP},
which proves the last assertion.
\end{proof}

\begin{samepage}
\smallskip
\noindent\textbf{AI Assistance Statement.}
ChatGPT was used interactively in developing and checking the mathematical
arguments and in the preparation and revision of this manuscript.
The authors take full responsibility for the mathematical statements,
proofs, and exposition.

\end{samepage}

\bigskip
\begingroup
\small
\noindent\textsc{Hongyu Chen}\quad
\href{mailto:hongyu.chern@gmail.com}{\texttt{hongyu.chern@gmail.com}}\par
\medskip
\noindent\textsc{Li Ma} (corresponding author)\quad
\href{mailto:nuslma@126.com}{\texttt{nuslma@126.com}}\par
\noindent School of Mathematics and Physics,\\
University of Science and Technology Beijing, Beijing~100083, China\par
\endgroup

\end{document}